\documentclass[a4paper,11pt]{amsart}

\usepackage{amssymb,amsmath,amsthm}
\usepackage[T1]{fontenc}
\usepackage{geometry}
\usepackage{hyperref}
\hypersetup{
    colorlinks=true,
    citecolor=blue,
    filecolor=black,
    linkcolor=blue,
    urlcolor=blue,
    pdftitle={Intercalate matrices and the Hopf-Stiefel function},
    pdfauthor={Chi Zhang and Haoran Zhu},
    pdfkeywords={intercalate matrices, Hopf-Stiefel function, sums of squares, flat
    bilinear forms}
}
\allowdisplaybreaks[4]

\newcommand{\C}{\mathbb{C}}
\newcommand{\F}{\mathbb{F}}
\newcommand{\R}{\mathbb{R}}
\newcommand{\Z}{\mathbb{Z}}
\newcommand{\CC}{\mathcal{C}}
\newcommand{\HH}{\mathcal{H}}
\newcommand{\one}{\mathbf{1}}
\newcommand{\ind}[1]{\mathbf{1}_{\{#1\}}}
\newcommand{\ip}[2]{\left\langle #1,\,#2\right\rangle}
\newcommand{\ceil}[1]{\lceil #1\rceil}

\DeclareMathOperator{\Span}{span}
\DeclareMathOperator{\rk}{rank}
\DeclareMathOperator{\im}{im}
\DeclareMathOperator{\tr}{tr}
\DeclareMathOperator{\Tr}{Tr}

\DeclareMathOperator{\dist}{dist}

\newtheorem{theorem}{Theorem}[section]
\newtheorem{lemma}[theorem]{Lemma}
\newtheorem{proposition}[theorem]{Proposition}
\newtheorem{corollary}[theorem]{Corollary}
\theoremstyle{definition}
\newtheorem{definition}[theorem]{Definition}
\newtheorem{example}[theorem]{Example}
\newtheorem{remark}[theorem]{Remark}

\numberwithin{equation}{section}

\begin{document}

\title{Intercalate matrices and the Hopf--Stiefel function}


\author{Chi Zhang}
\address{College of Sciences, Northeastern University, Shenyang, Liaoning 110004, China}

\author{Haoran Zhu}
\address{Division of Mathematical Sciences, Nanyang Technological University, 637371,
Singapore}

\date{}

\begin{abstract}
This paper is mainly concerned with intercalate matrices, which arise naturally from
the Hurwitz problem on sums of squares with integer coefficients. We show that any
$r\times s$ intercalate matrix has at least $r\circ s$ distinct entries, where $r\circ
s$ is the Hopf--Stiefel function. This confirms a conjecture of Yuzvinsky. Our proof
relies on flat bilinear forms, in which the crux is a decomposition theorem. It is
shown that any flat bilinear form is a sum of flat ones with values in mutually
orthogonal subspaces, and the sum of the row and column ranks of each summand is at most
the dimension of the corresponding subspace plus two. As an
application, we provide a lower bound for the ranks of the extreme rays of the cone of
real positive semidefinite matrices invariant under partial transposition.
\end{abstract}

\maketitle

\section{Introduction}

In 1898, Hurwitz~\cite{Hurwitz} addressed the famous problem: determine all the sums
of squares identities
\begin{equation}\label{eq:sos}
 (x_1^2+\cdots+x_r^2)(y_1^2+\cdots+y_s^2)=z_1^2+\cdots+z_n^2,
\end{equation}
where $\mathbf{x}=(x_1,\ldots,x_r)$ and $\mathbf{y}=(y_1,\ldots,y_s)$ are systems of
indeterminates and each $z_k$ is a bilinear form in $\mathbf{x}$ and $\mathbf{y}$ with
real coefficients. Such an identity is called a \textit{sum-of-squares formula of type
$[r,s,n]$}. If there does exist such an identity, we call $[r,s,n]$ an
\textit{admissible triple}. This century-old problem has close connection to algebra,
combinatorics and topology, and
remains widely open, see~\cite{Shapiro} for a full overview and also~\cite{Zhang}.
Hurwitz settled the case $r=s=n$ and the result is his well-known ``$1,2,4,8$
Theorem'', which states that $[n,n,n]$ is admissible if and only if $n=1,2,4$ or $8$.
A more general series of admissible triples of form $[r,n,n]$ was settled
independently by Hurwitz~\cite{Hurwitz23} and by Radon~\cite{Radon} in the celebrated
Hurwitz--Radon theorem.

In the early 1940s, Hopf~\cite{Hopf} and Stiefel~\cite{Stiefel} applied topological
method to show that if $[r,s,n]$ is admissible, then $n\ge r\circ s$, where $r\circ s$
is the \textit{Hopf--Stiefel function} defined as the least positive integer $N$ such
that
\[
 (u+v)^N=0\quad\text{in}\quad\F_2[u,v]/(u^r,v^s).
\]

If one requires that the $z_k$ have integer coefficients, then the Hurwitz problem can
be boiled down to a purely combinatorial one, see for instance~\cite{Yiu87,Yiu90,SY}.
In this case, each product $x_iy_j$ occurs in exactly one $z_k$ and its coefficient is
$\pm1$. Let $M$ be the $r\times s$ matrix with $(i,j)$-entry this index $k$, and call
its entries \textit{colors}. Clearly $M$ has at most $n$ colors. It is not hard to see
$M$ is an intercalate matrix, see Section~\ref{sec:minimal}. We recall the key
notion of intercalate matrices as follows.

\begin{definition}
An $r\times s$ matrix $M$ of colors is called an \textit{intercalate matrix}
if the entries in each row and in each column are distinct and every $2\times2$
submatrix contains either two or four colors.
\end{definition}

However, not all intercalate matrices arise in this way. For example, the addition table
of $\F_2^4$ can not be obtained from such an identity. So it is tempting to extend the
beautiful theorem of Hopf
and Stiefel to arbitrary $r\times s$ intercalate matrices, or in plain words, to ask
whether they still have at least $r\circ s$ colors. Let $f(r,s)$ denote the least
number of colors in an $r\times s$ intercalate matrix. In the early 1980s,
Yuzvinsky~\cite{Yuzvinsky} considered the so-called \textit{dyadic} matrices, i.e.,
the submatrices of the addition tables of vector spaces over $\F_2$, which are
intercalate. He showed that the least number of colors in a dyadic $r\times s$ matrix
is $r\circ s$. In particular, it follows that $f(r,s)\le r\circ s$. He also conjectured
that the equality always holds, see~\cite{Shapiro,GRZ}.

Some special cases of this conjecture have been confirmed in literatures. Among which, a
remarkable result of Lam~\cite{Lam} says that the conjecture is true whenever
$r,s\le2^j<r+s$ for some integer $j\ge0$, in particular for all square matrices. It is
shown in~\cite{GRZ} that the pairs $(r,s)$ with this property are asymptotically $2/3$
of all the pairs with $r,s\le2^k$, and moreover, the conjecture is confirmed therein for
asymptotically
$5/6$ of all the pairs. The case $r,s\le16$ is confirmed in~\cite{Yiu90}, the case
$r,s\le32$ in~\cite{CGZ} and the case $r\le8$ with arbitrary $s$ in~\cite{GRZ}, see
also~\cite{Zaragoza} for $r\le5$. However, to the best of our knowledge, so far the
general case has stayed conjectural.

In this paper, we are mainly concerned about arbitrary intercalate matrices and the
aim is to confirm Yuzvinsky's conjecture.

\begin{theorem}[Yuzvinsky's conjecture]\label{thm:main}
Let $r$ and $s$ be positive integers. Then
\[
 f(r,s)=r\circ s.
\]
\end{theorem}
\noindent Due to a formula of Plagne~\cite[Theorem~2]{Plagne}, we have the following
explicit expression
\[
 f(r,s)=\min_{j\ge0}2^j
 \left(\left\lceil\frac{r}{2^j}\right\rceil+
       \left\lceil\frac{s}{2^j}\right\rceil-1\right).
\]

As the conjecture is true for dyadic matrices, a natural idea is to make an arbitrary
matrix dyadic by identifying some colors. This works in some special
cases~\cite{BNW}, but is not applicable to the general situation, see
Section~\ref{sec:minimal}. Our main idea is to consider vectors instead of colors,
as vectors can be projected onto subspaces. Specifically, for an $r\times s$
intercalate matrix $M$ with colors $1,\ldots,n$, consider the bilinear form
$F\colon\R^r\times\R^r\to\R^n$ defined by
$F(\mathbf{e}_i,\mathbf{e}_j)=\mathbf{e}_{M_{ij}}$, where the $\mathbf{e}_i$ are the
standard basis vectors. Note that $M_{ij}=M_{kl}$ if and only if $M_{il}=M_{kj}$. With
this one can easily show that $F$ is flat in the sense of the following definition.

\begin{definition}
Let $X,Y$ be finite-dimensional real vector spaces and $Z$ a finite-dimensional
real inner product space. A bilinear form $C\colon X\times Y\to Z$ is called
\textit{flat} if
\begin{equation}\label{eq:flat}
 \ip{C(\mathbf{x},\mathbf{y})}{C(\mathbf{u},\mathbf{v})}
 =\ip{C(\mathbf{x},\mathbf{v})}{C(\mathbf{u},\mathbf{y})}
 \qquad(\mathbf{x},\mathbf{u}\in X,\ \mathbf{y},\mathbf{v}\in Y).
\end{equation}
The \textit{row rank} $R(C)$ (resp. \textit{column rank} $S(C)$) is the rank of
the linear map $\mathbf{x}\mapsto C(\mathbf{x},-)$ (resp.
$\mathbf{y}\mapsto C(-,\mathbf{y})$).
\end{definition}

The notion of flat bilinear forms arises naturally from differential geometry,
see~\cite{Moore,DJ} and~\cite[Section~4.1]{DT}. If $X=Y$ and $C$ is symmetric,
then~\eqref{eq:flat} is nothing other than Cartan's condition of exterior
orthogonality~\cite[Section~18]{Cartan}. It turns out that any flat bilinear form
admits a nice decomposition. This is the crux of our proof.

\begin{theorem}\label{thm:decomp}
Let $C\colon X\times Y\to Z$ be a flat bilinear form whose values span $Z\ne0$.
Then $Z$ is an orthogonal direct sum of nonzero subspaces such that, for the
orthogonal projection $P$ onto each summand, $PC$ is flat and
\[
 R(PC)+S(PC)\le\rk P+2.
\]
\end{theorem}
\noindent As a matter of fact, the summands are given by a complete set of orthogonal
idempotents in a commutative algebra of self-adjoint linear mappings on $Z$, see
Theorem~\ref{thm:flat}. This algebra plays the role of center of a higher degree form.
The notion of centers was introduced in the 1970s by Harrison in his seminal
work~\cite{Harrison}, see also~\cite{HLYZ}. Our proof of Theorem~\ref{thm:decomp} is
elementary and based mainly on linear algebra.

The strategy of our proof for Theorem~\ref{thm:main} is to assume the contrary and apply
Theorem~\ref{thm:decomp} to the form $F$ of an $r\times s$ intercalate matrix $M$ with
$n<r\circ s$ colors such that $r+s$ is as small as possible. In this case one has
$n=r+s-2$. After projection onto the hyperplane of $\R^n$
orthogonal to $(1,\ldots,1)$, the form $F$ is still flat with row rank $r$ and column
rank $s$. As $r+s>(n-1)+2$, the decomposition theorem imposes very strong restriction,
namely at least two summands, on this form. In order to compare these summands, we
apply the procedure of \textit{hiding a color} introduced by Lam and Yiu for sums of
squares, see~\cite{LY87,LY,Yiu87} and also~\cite{GRZ} for intercalate matrices. By
hiding suitable colors, we eventually arrive at a matrix with fewer colors in which each
row contains all
the remaining colors. Its rows can be viewed as permutations of these colors and
generate an
elementary abelian $2$-group. With a help of the characters of this group, we come up
with a contradiction.

Interestingly enough, the decomposition theorem can also be applied to quantum
information theory. The real positive semidefinite matrices of size $rs\times rs$
which are invariant under partial transposition, i.e., the transposition of the second
factor of $M_r(\R)\otimes M_s(\R)$, are exactly Gram matrices of flat bilinear forms on
$\R^r\times\R^s$, and the two ranks of the form are the so-called local ranks
of the matrix. We show that the rank of an extreme ray of the cone of these matrices
is at least the sum of its local ranks minus two, see Corollary~\ref{cor:rank}. This
confirms some special case, namely that of real matrices invariant under partial
transposition, of a conjecture of Leinaas, Myrheim and
Sollid~\cite{LMS}. Moreover, this bound is attained for any two local
ranks which are at least three, consequently the constant two in
Theorem~\ref{thm:decomp} is optimal, see Section~\ref{sec:faces}.

The paper is organized as follows. In Section~\ref{sec:minimal} we recall some basic
facts about intercalate matrices. The decomposition theorem is presented in
Section~\ref{sec:flat} and proved in Section~\ref{sec:proofflat}. Then we apply it to
prove Theorem~\ref{thm:main} in Sections~\ref{sec:critical}--\ref{sec:shared}. We
conclude the paper with an application to partial transposition in
Section~\ref{sec:faces}. Throughout of this paper, vector spaces are finite-dimensional
and over $\R$ unless otherwise specified.

\section{Intercalate matrices}\label{sec:minimal}

In this section, we recall some basic facts of intercalate matrices and the
Hopf--Stiefel function which will be applied in later sections.

\subsection{Sum-of-squares formulas and signs}\label{sec:signs}

Let $z_1,\ldots,z_n$ be real bilinear forms in $\mathbf{x}$ and $\mathbf{y}$. If
we write
\[
 (z_1,\ldots,z_n)=\sum_{i=1}^r\sum_{j=1}^s
 x_i y_j\mathbf{v}_{ij},\qquad \mathbf{v}_{ij}\in\R^n,
\]
then by comparing the coefficients we see that the identity~\eqref{eq:sos} holds
if and only if the vectors in each row and in each column of the matrix
$(\mathbf{v}_{ij})$ are orthonormal and
\begin{equation}\label{eq:signed}
 \ip{\mathbf{v}_{ij}}{\mathbf{v}_{kl}}
 +\ip{\mathbf{v}_{il}}{\mathbf{v}_{kj}}=0
 \qquad(i\ne k,\ j\ne l),
\end{equation}
see also~\cite[equation~(2.2)]{ZH} and~\cite[Proposition~2.1]{ZZ}.

Now suppose that~\eqref{eq:sos} holds and the forms $z_k$ have integer
coefficients. Then each $\mathbf{v}_{ij}$ is an integral vector of length one, and
therefore $\mathbf{v}_{ij}=\varepsilon_{ij}\mathbf{e}_{M_{ij}}$ for some
$\varepsilon_{ij}=\pm1$ and $1\le M_{ij}\le n$. The resulted matrix $M=(M_{ij})$ is just
the matrix of colors mentioned in the introduction, and its entries in
each row and in each column are distinct due to the orthogonality of the
corresponding vectors.

In the following, by a \textit{rectangle} of a matrix it is meant a $2\times2$
submatrix. Assume that $M_{ij}=M_{kl}$ for some $i\ne k$ and $j\ne l$. Then the
first inner product in~\eqref{eq:signed} is $\pm1$ and the second one must be its
opposite, which implies that $M_{il}=M_{kj}$ and
\[
 \varepsilon_{ij}\varepsilon_{kl}\varepsilon_{il}\varepsilon_{kj}=-1.
\]
Hence every rectangle of $M$ contains either two or four colors, that is, $M$ is
an intercalate matrix. Note that a matrix $M$ with distinct entries in each row
and in each column is intercalate if and only if
\begin{equation}\label{eq:intercalate}
 M_{ij}=M_{kl}\quad\Longrightarrow\quad M_{il}=M_{kj}
 \qquad\text{for all }i,k\text{ and }j,l.
\end{equation}

Conversely, let $M$ be an $r\times s$ intercalate matrix with colors $1,\ldots,n$.
If there are signs $\varepsilon_{ij}=\pm1$ such that the product of the four signs in
each rectangle with exactly two colors is $-1$, then the vectors
$\varepsilon\mathbf{e}_{M_{ij}}$ satisfy the previous conditions and give rise to a
sum-of-squares formula of type $[r,s,n]$, see~\cite[p.~319]{Yiu87},
\cite[p.~481]{SY} and~\cite[Lemma~13.4]{Shapiro}. However, such signs do not always
exist. For example, such signs for the addition table of $\F_2^4$ will lead to a formula
of type $[16,16,16]$, which contradicts the $1,2,4,8$ Theorem,
see~\cite[p.~273]{Shapiro}.

\subsection{The Hopf--Stiefel function}

Recall that $r\circ s$ is the least positive integer $N$ such that the polynomial
$(u+v)^N$ is in the ideal $(u^r,v^s)$ of $\F_2[u,v]$. It is obvious $r\circ s$ is
nondecreasing in each argument. The following are some useful facts
about this function obtained by Yuzvinsky~\cite{Yuzvinsky}, see also
Shapiro~\cite[Theorem~13.A.1 and p.~274]{Shapiro} and~\cite[pp.~2--3]{GRZ}.

\begin{lemma}\label{lem:binary}
Let $r$ and $s$ be positive integers.
\begin{itemize}
\item[(1)] If $A$ and $B$ are subsets of a vector space over $\F_2$ with $|A|=r$
and $|B|=s$, then $|A+B|\ge r\circ s$.
\item[(2)] There exist such subsets $A$ and $B$ with $|A+B|=r\circ s$.
\end{itemize}
\end{lemma}

\begin{remark}
A simple proof of the item (1) of Lemma~\ref{lem:binary} via polynomials can be found
in~\cite{EK}, see also~\cite[Theorem~3.1.3]{Zaragoza}. This item was also generalized
to vector spaces over $\F_p$ for any prime number $p$ in~\cite{EK} and to finite
abelian groups by Eliahou, Kervaire and Plagne~\cite{EKP}.
\end{remark}

\subsection{Dyadic matrices}\label{sec:dyadic}

Let $A$ and $B$ be nonempty finite subsets of a vector space over $\F_2$, then clearly
the matrix $(a+b)_{a\in A,\,b\in B}$ is intercalate. An intercalate matrix
is called \textit{dyadic} if it can be written in this form after a reordering of the
rows and columns and a relabeling of the colors, see~\cite{CGM} for some criteria.
According to Lemma~\ref{lem:binary}, the least number of colors in a dyadic
$r\times s$ matrix is $r\circ s$, and so we have $f(r,s)\le r\circ s$.

An edge-coloring of the complete bipartite graph $K_{r,s}$ can be regarded as an
$r\times s$ matrix of colors. It is called a \textit{strong parity edge-coloring} if
every walk is closed whenever each color occurs in it an even number of times,
see~\cite{BMWW}. It was shown by Bradshaw, Norin and West~\cite[Theorem~1.5]{BNW}
that the matrix of such a coloring always becomes dyadic after identifying some of
its colors, and hence it has at least $r\circ s$ colors by Lemma~\ref{lem:binary},
see also~\cite[Theorem~1.9]{BNW}, however this argument does not work for arbitrary
intercalate matrices. This can be seen from the following example.

\begin{example}\label{ex:nondyadic}
Consider the matrix
\[
 \begin{pmatrix}
  1&2&5&6&9\\
  10&3&4&7&8\\
  5&6&1&2&11\\
  12&7&8&3&4
 \end{pmatrix}.
\]
It is easy to verify that this matrix is intercalate since only rows $1,3$ and
rows $2,4$ have common colors. Its first four columns are essentially the first
nondyadic example in~\cite[p.~3]{GRZ}. Assume that the matrix becomes dyadic after
identifying some of its colors. Then its entries can be written as $a_i+b_i$ in a vector
space over $\F_2$. Compare the sums of the entries $1,2$ in rows $1,3$ and the sums of
the entries $3,4$ in rows $2,4$, we have
\[
 b_1+b_2=b_3+b_4,\qquad b_2+b_3=b_4+b_5.
\]
It follows that $b_1=b_5$, which is impossible since the $b_j$ are distinct.
\end{example}

\section{Decomposition of flat bilinear forms}\label{sec:flat}

In this section, we consider the decomposition of flat bilinear forms. The main
aim is to present a slightly stronger version of Theorem~\ref{thm:decomp}, in
which the summands are given by a complete set of orthogonal idempotents of commutative
algebra of self-adjoint operators.

\subsection{The main theorem}

Let $C\colon X\times Y\to Z$ be a flat bilinear form whose values span $Z$. Take a
basis $(\mathbf{x}_i)$ of $X$ and a basis $(\mathbf{y}_j)$ of $Y$, and consider
the associated matrix $(C(\mathbf{x}_i,\mathbf{y}_j))$ with entries in $Z$. Then
$R(C)$ (resp. $S(C)$) is the dimension of the space spanned by its rows (resp.
columns), and the flatness of $C$ means that for each rectangle, i.e., each
$2\times2$ submatrix, the inner products of the vectors on the two diagonals are
equal. By applying (4.5) of Dajczer and Tojeiro~\cite[Proposition~4.6]{DT} to $C$
and its transpose, one can show that both $R(C)$ and $S(C)$ are at most $\dim Z$,
see also the proof of Lemma~4.10 therein. For brevity we denote
\[
 \delta(C)=R(C)+S(C)-\dim Z.
\]
For an orthogonal projection $P$ on $Z$, we always view $PC$ as bilinear form with
target $\im P$, so $\delta(PC)=R(PC)+S(PC)-\rk P$ and the inequality in
Theorem~\ref{thm:decomp} becomes $\delta(PC)\le2$.

Let $\HH(C)$ denote the space of self-adjoint operators $B$ on $Z$ such that
\begin{equation}\label{eq:HC}
 \ip{BC(\mathbf{x},\mathbf{y})}{C(\mathbf{u},\mathbf{v})}
 =\ip{BC(\mathbf{x},\mathbf{v})}{C(\mathbf{u},\mathbf{y})}
 \qquad(\mathbf{x},\mathbf{u}\in X,\ \mathbf{y},\mathbf{v}\in Y).
\end{equation}
Similar to the flatness of $C$, we only need to consider the vectors in some bases of
$X$ and $Y$, see for example Section~\ref{sec:critical} for the case of intercalate
matrices. Obviously
$I\in\HH(C)$ as $C$ is flat, and an orthogonal projection $P$ on $Z$ is in
$\HH(C)$ if and only if $PC$ is flat, due to the fact that
$\ip{P\mathbf{z}}{\mathbf{z}'}=\ip{P\mathbf{z}}{P\mathbf{z}'}$ for
$\mathbf{z},\mathbf{z}'\in Z$. If this is the case, we extend trivially the operators on
$\im P$ to $Z$, namely by zero on $(\im P)^\perp$, and then we have
\begin{equation}\label{eq:HP}
 \HH(PC)=\{B\in\HH(C):PBP=B\},
\end{equation}
since $\ip{BP\mathbf{z}}{P\mathbf{z}'}=\ip{B\mathbf{z}}{\mathbf{z}'}$ if $PBP=B$.

For later applications, we also need to add new rows and columns into a flat bilinear
form.

\begin{definition}
We say that a linear map $\alpha\colon X\to Z$ \textit{can be adjoined to $C$ as a
column}, if
\begin{equation}\label{eq:add}
 \ip{\alpha(\mathbf{x})}{C(\mathbf{u},\mathbf{y})}
 =\ip{\alpha(\mathbf{u})}{C(\mathbf{x},\mathbf{y})}
 \qquad(\mathbf{x},\mathbf{u}\in X,\ \mathbf{y}\in Y).
\end{equation}
Similarly, a linear map $\alpha\colon Y\to Z$ \textit{can be adjoined to $C$ as a
row}, if it can be adjoined to the transpose $(\mathbf{y},\mathbf{x})\mapsto
C(\mathbf{x},\mathbf{y})$ of $C$ as a column. In both cases, we simply say that
$\alpha$ \textit{can be adjoined to $C$}.
\end{definition}

In other words, the matrix $(C(\mathbf{x}_i,\mathbf{y}_j))$ still defines a flat
bilinear form after we add the column $(\alpha(\mathbf{x}_i))_i$ (resp. the row
$(\alpha(\mathbf{y}_j))_i$). The space $\HH(C)$ can also be described in terms of
such linear maps.

\begin{lemma}\label{lem:adjoin}
Let $C$ be a flat bilinear form whose values span $Z$. Then a linear operator $B$
on $Z$ is in $\HH(C)$ if and only if the linear maps $BC(\mathbf{x},-)$ and
$BC(-,\mathbf{y})$ can be adjoined to $C$ for all $\mathbf{x}\in X$ and
$\mathbf{y}\in Y$.
\end{lemma}
\begin{proof}
By definition, the latter condition is equivalent to saying that
\[
 \ip{BC(\mathbf{x},\mathbf{y})}{C(\mathbf{u},\mathbf{v})}
 =\ip{BC(\mathbf{x},\mathbf{v})}{C(\mathbf{u},\mathbf{y})}
 =\ip{BC(\mathbf{u},\mathbf{v})}{C(\mathbf{x},\mathbf{y})}
\]
for all $\mathbf{x},\mathbf{u}\in X$ and $\mathbf{y},\mathbf{v}\in Y$, where the
first equality is exactly~\eqref{eq:HC}. Since the values of $C$ span $Z$, the
first and the last inner products are always equal if and only if $B$ is
self-adjoint, and the lemma follows.
\end{proof}

For the decomposition of $C$, we need the following definition.

\begin{definition}
Let $\mathcal{A}(C)$ be the set of all linear operators $A$ on $Z$ such that
$A\alpha$ can be adjoined to $C$ whenever a linear map $\alpha$ can be adjoined to
$C$.
\end{definition}

We call nonzero orthogonal projections $P_1,\ldots,P_b$ on $Z$ a \textit{complete
set of orthogonal idempotents}, if $P_gP_h=0$ for $g\ne h$ and $P_1+\cdots+P_b=I$.

\begin{proposition}\label{prop:algebra}
Suppose that $C$ is a flat bilinear form whose values span $Z\ne0$. Then
\begin{itemize}
\item[(1)] $AB=BA\in\HH(C)$ for all $A\in\mathcal{A}(C)$ and $B\in\HH(C)$. In
particular, $\mathcal{A}(C)$ is a commutative algebra of self-adjoint operators
which contains $I$.
\item[(2)] There is a complete set of orthogonal idempotents $P_1,\ldots,P_b$ of
$\mathcal{A}(C)$ such that
\[
 \mathcal{A}(C)=\R P_1\oplus\cdots\oplus\R P_b.
\]
\item[(3)] For each $g$, the form $P_gC$ is flat and $\mathcal{A}(P_gC)=\R P_g$.
\end{itemize}
\end{proposition}
\begin{proof}
(1) Let $A\in\mathcal{A}(C)$ and $B\in\HH(C)$. By Lemma~\ref{lem:adjoin} and the
definition of $\mathcal{A}(C)$, the linear maps $ABC(\mathbf{x},-)$ and
$ABC(-,\mathbf{y})$ can be adjoined to $C$ for all $\mathbf{x}\in X$ and
$\mathbf{y}\in Y$, and hence $AB\in\HH(C)$ again by Lemma~\ref{lem:adjoin}. Take $B=I$,
then we get $A\in\HH(C)$. Therefore, $A$, $B$ and $AB$ are all self-adjoint,
which implies that $AB=BA$. It is obvious that $\mathcal{A}(C)$ contains $I$ and is
closed under the linear combinations and products, so it is a commutative algebra
of self-adjoint operators.

(2) Let $P_1,\ldots,P_n$ be the orthogonal projections onto the common eigenspaces of
$\mathcal{A}(C)$. By item (1), they are a complete set of orthogonal idempotents,
and it is well known that they make a basis of $\mathcal{A}(C)$.

(3) The form $P_gC$ is flat due to $P_g\in\mathcal{A}(C)\subseteq\HH(C)$. Note
that by~\eqref{eq:add} a linear map with values in $\im P_g$ can be adjoined to
$P_gC$ if and only if it can be adjoined to $C$. Now let $A\in\mathcal{A}(P_gC)$.
If $\alpha$ can be adjoined to $C$, then $P_g\alpha$ can be adjoined to $C$ by the
definition of $\mathcal{A}(C)$. Hence $AP_g\alpha=A\alpha$ can also be adjoined to
$C$. This implies that $A\in\mathcal{A}(C)$. Then $A=AP_g$ is a multiple of $P_g$ by
item (2), and therefore $\mathcal{A}(P_gC)=\R P_g$ since $P_g$ is identity on $\im P_g$.
\end{proof}

Now we are in the position to state the main result of this section.

\begin{theorem}\label{thm:flat}
Let $C\colon X\times Y\to Z$ be a flat bilinear form whose values span $Z\ne0$,
and let $P_1,\ldots,P_b$ be a complete set of orthogonal idempotents as in item
(2) of Proposition~\ref{prop:algebra}. Then $Z$ is the orthogonal direct sum of
the nonzero subspaces $\im P_1,\ldots,\im P_b$, where for each $g$ the form $P_gC$
is flat and the following hold.
\begin{itemize}
\item[(1)] $\delta(P_gC)\le2$.
\item[(2)] $P_gB=BP_g\in\HH(C)$ for all $B\in\HH(C)$.
\item[(3)] If $\delta(P_gC)=2$, then every $B\in\HH(C)$ acts as a scalar on $\im
P_g$.
\item[(4)] If a linear map $\alpha$ can be adjoined to $C$, then so can
$P_g\alpha$.
\end{itemize}
\end{theorem}

Theorem~\ref{thm:decomp} is a direct consequence of item (1), while the other
items will be applied in Section~\ref{sec:critical}. Thanks to item (3) of
Proposition~\ref{prop:algebra}, it is enough to prove the following proposition.

\begin{proposition}\label{prop:central}
Assume that $C$ is a flat bilinear form whose values span $Z\ne0$ and
$\mathcal{A}(C)=\R I$. Then $\delta(C)\le2$. Moreover, if $\delta(C)=2$, then
$\HH(C)=\R I$.
\end{proposition}

With the help of this proposition, we can prove Theorem~\ref{thm:flat} as follows.

\begin{proof}[Proof of Theorem~\ref{thm:flat}]
As $P_g\in\mathcal{A}(C)$, items (2) and (4) are direct from item (1) of
Proposition~\ref{prop:algebra} and the definition of $\mathcal{A}(C)$
respectively. By item (2) of Proposition~\ref{prop:algebra}, $P_gC$ is flat and
$\mathcal{A}(P_gC)=\R P_g$. Then item (1) is a direct consequence of
Proposition~\ref{prop:central}. Now assume that $\delta(P_gC)=2$. Again by
Proposition~\ref{prop:central}, we have $\HH(P_gC)=\R P_g$. Note that
$P_gB\in\HH(P_gC)$ for all $B\in\HH(C)$ by item (2) and~\eqref{eq:HP}, and hence
$P_gB$ is a multiple of $P_g$. This proves item (3) and completes the proof.
\end{proof}

\begin{remark}
Theorem~\ref{thm:flat} is similar to a result in Harrison's theory of centers,
which says that there is one-to-one correspondence between direct sum decompositions of
a nondegenerate higher degree form and complete sets of
orthogonal idempotents of its center, see~\cite{Harrison,HLYZ}. In addition, the
constant two in item (1) is optimal, see Section~\ref{sec:faces}.
\end{remark}

It remains to prove Proposition~\ref{prop:central}. The procedure we adopt goes as the
following. Let $V=X\oplus Y$. For a general vector $\mathbf{p}\in V$ we construct a
subspace $K\subseteq V$ with $\dim K\ge\delta(C)$ and commuting self-adjoint
operators $T_{\mathbf{q}}$ which depend linearly on $\mathbf{q}\in K$, so their
eigenvalues on the common eigenspaces give finitely many points $\lambda_i$ in the
dual space $K^*$. These points span $K^*$ and lie in the hyperplane
$\lambda(\mathbf{p})=1$, which does not contain the origin. If they are collinear,
then $\dim K<2$ and so $\delta(C)\le2$. In order to prove that the points
$\lambda_i$ are collinear, we define a graph with these points as vertices. It turns
out that every connected component of this graph gives rise to an idempotent of
$\mathcal{A}(C)$, hence the graph is connected if $\mathcal{A}(C)=\R I$. The crux is
to show that every line containing an edge contains at least four of the points
$\lambda_i$. To exclude the case of three points, we compute the commutators of some
self-adjoint and skew-adjoint operators. Finally, one can show that the points
$\lambda_i$ are collinear by an argument similar to Kelly's proof of the
Sylvester--Gallai theorem, which says that finitely many points in a Euclidean space
are collinear if every line through two of them contains a third one. The rest of
this section is devoted to the operators $T_{\mathbf{q}}$, and the proof will be
given in Section~\ref{sec:proofflat}.

\subsection{Commuting self-adjoint operators}\label{sec:common}

From now on, let $C\colon X\times Y\to Z$ be a flat bilinear form whose values
span $Z\ne0$. First of all, there is no harm to assume that $C$ is
\textit{nondegenerate}, that is, the kernels $X_0$ and $Y_0$ of the linear maps
$\mathbf{x}\mapsto C(\mathbf{x},-)$ and $\mathbf{y}\mapsto C(-,\mathbf{y})$ are
zero. For an arbitrary $C$, there is an induced flat bilinear form on $X/X_0\times
Y/Y_0$ with the same values and the same ranks, so $\HH(C)$ and $\delta(C)$ do not
change. If $\alpha\colon X\to Z$ can be adjoined to $C$, then it is clear
by~\eqref{eq:add} that $\alpha(\mathbf{x})$ is orthogonal to all the values of $C$
whenever $\mathbf{x}\in X_0$, and so $\alpha(\mathbf{x})=0$. It follows that the
same columns can be adjoined to the two forms. Similarly, one can show that the same
rows can be adjoined to them, and hence $\mathcal{A}(C)$ does not change either.
Therefore, we can reduce Proposition~\ref{prop:central} to the nondegenerate case,
that is, in the following we assume $C$ is nondegenerate.

Let $V=X\oplus Y$ and consider the alternating bilinear map $\omega\colon V\times
V\to Z$ defined by
\[
 \omega\big((\mathbf{x},\mathbf{y}),(\mathbf{u},\mathbf{v})\big)
 =C(\mathbf{x},\mathbf{v})-C(\mathbf{u},\mathbf{y}).
\]
We have $\dim V=R(C)+S(C)$ since $C$ is nondegenerate, and the values of $\omega$ also
spans $Z$. Moreover, a self-adjoint operator $B$ on $Z$ is in $\HH(C)$ if and
only if
\begin{equation}\label{eq:bianchi}
 \ip{B\omega(\mathbf{a},\mathbf{b})}{\omega(\mathbf{c},\mathbf{d})}
 +\ip{B\omega(\mathbf{a},\mathbf{c})}{\omega(\mathbf{d},\mathbf{b})}
 +\ip{B\omega(\mathbf{a},\mathbf{d})}{\omega(\mathbf{b},\mathbf{c})}=0
\end{equation}
for all $\mathbf{a},\mathbf{b},\mathbf{c},\mathbf{d}\in V$. Indeed, the left hand
side is multilinear and alternating in the four vectors, so it is enough to
consider the vectors in $X$ or in $Y$. The only nontrivial case is
$\mathbf{a},\mathbf{b}\in X$ and $\mathbf{b},\mathbf{d}\in Y$, in
which~\eqref{eq:bianchi} is exactly~\eqref{eq:HC}. In particular,
\eqref{eq:bianchi} holds for $B=I$.

Similarly, if we extend a linear map $\alpha\colon X\to Z$ or $\alpha\colon Y\to
Z$ by zero to $V$, then it is direct to verify that $\alpha$ can be adjoined to $C$
if and only if
\begin{equation}\label{eq:oneform}
 \ip{\alpha(\mathbf{a})}{\omega(\mathbf{b},\mathbf{c})}
 +\ip{\alpha(\mathbf{b})}{\omega(\mathbf{c},\mathbf{a})}
 +\ip{\alpha(\mathbf{c})}{\omega(\mathbf{a},\mathbf{b})}=0
 \qquad(\mathbf{a},\mathbf{b},\mathbf{c}\in V),
\end{equation}
where the left hand side is also multilinear and alternating.

For any $\mathbf{p}\in V$, denote by $\omega_{\mathbf{p}}\colon V\to Z$ the linear
map $\mathbf{v}\mapsto\omega(\mathbf{p},\mathbf{v})$. In the following, we only
consider the vectors $\mathbf{p}$ such that the rank of $\omega_{\mathbf{p}}$ is
maximal. It is well known that such vectors form a nonempty open subset of $V$. For
such a vector $\mathbf{p}$, let
\[
 K=\ker\omega_{\mathbf{p}},\qquad
 W=\im\omega_{\mathbf{p}},\qquad
 N=W^{\perp}\subseteq Z.
\]
Clearly $\mathbf{p}\in K$, and by comparing the dimensions we have
\begin{equation}\label{eq:delta}
 \delta(C)=\dim V-\dim Z=\dim K-\dim N.
\end{equation}
Fix an inner product on $V$ and let $L\colon W\to V$ be the inverse of the
bijection $K^\perp\to W$ given by $\omega_{\mathbf{p}}$, and we have
\[
 \omega_{\mathbf{p}}L=I_W,\qquad V=K\oplus LW.
\]
For any $\mathbf{q}\in K$, let $T_{\mathbf{q}}$ denote the linear map
$\omega_{\mathbf{q}}L\colon W\to Z$.

\begin{lemma}\label{lem:operators}
If the rank of $\omega_{\mathbf{p}}$ is maximal, then $\omega(K,K)=0$ and the
$T_{\mathbf{q}}$'s with $\mathbf{q}\in K$ are commuting self-adjoint operators on
$W$, where each $T_{\mathbf{q}}$ is uniquely determined by the equality
$\omega_{\mathbf{q}}=T_{\mathbf{q}}\omega_{\mathbf{p}}$.
\end{lemma}
\begin{proof}
Firstly we show that $\omega(K,V)\subseteq W$, see also~\cite[Proposition~4.6,
(4.4)]{DT}. Take bases of $V$ and $Z$ such that the matrix of
$\omega_{\mathbf{p}}$ is $\big(\begin{smallmatrix}I&0\\0&0\end{smallmatrix}\big)$.
For any $\mathbf{v}\in V$ and $\tau\in\R$, the rank of
$\omega_{\mathbf{p}}+\tau\omega_{\mathbf{v}}$ is at most that of
$\omega_{\mathbf{p}}$ by assumption. By comparing the coefficients of $\tau$ in
the minors of order $\rk\omega_{\mathbf{p}}+1$ which contain the block $I$, it is easy
to see the lower right block of the matrix of $\omega_{\mathbf{v}}$ is zero, i.e.,
$\omega(\mathbf{v},K)\subseteq W$. So each $T_{\mathbf{q}}$ is an
operator on $W$.

Next we show that $\omega(K,K)=0$. For $\mathbf{q},\mathbf{q}'\in K$ and
$\mathbf{v}\in V$, applying~\eqref{eq:bianchi} with $B=I$ to
$\mathbf{p},\mathbf{q},\mathbf{q}',\mathbf{v}$, we have
$\ip{\omega(\mathbf{p},\mathbf{v})}{\omega(\mathbf{q},\mathbf{q}')}=0$ since the first
two terms vanish obviously. So $\omega(\mathbf{q},\mathbf{q}')\in W$ is
orthogonal to $W$, which forces $\omega(\mathbf{q},\mathbf{q}')=0$. Note that,
$\mathbf{v}-L\omega_{\mathbf{p}}\mathbf{v}\in K$, and so we have
\[
 \omega_{\mathbf{q}}\mathbf{v}=\omega_{\mathbf{q}}L\omega_{\mathbf{p}}\mathbf{v}
 =T_{\mathbf{q}}\omega_{\mathbf{p}}\mathbf{v}.
\]
This determines $T_{\mathbf{q}}$ uniquely since $\omega_{\mathbf{p}}\colon V\to W$
is surjective.

Finally, we prove that the $T_{\mathbf{q}}$'s are self-adjoint and pairwise commute.
For any $\mathbf{q},\mathbf{q}'\in K$ and $\mathbf{u},\mathbf{v}\in W$,
applying~\eqref{eq:bianchi} with $B=I$ to
$\mathbf{q},\mathbf{q}',L\mathbf{u},L\mathbf{v}$, we have
\[
 \ip{T_{\mathbf{q}}\mathbf{u}}{T_{\mathbf{q}'}\mathbf{v}}
 =\ip{T_{\mathbf{q}}\mathbf{v}}{T_{\mathbf{q}'}\mathbf{u}}.
\]
When $\mathbf{q}=\mathbf{p}$, this says exactly that $T_{\mathbf{q}'}$ is
self-adjoint since $T_{\mathbf{p}}=I_W$, and then in general we get
$T_{\mathbf{q}'}T_{\mathbf{q}}=T_{\mathbf{q}}T_{\mathbf{q}'}$.
\end{proof}

According to this lemma, $W$ is the orthogonal direct sum of the common
eigenspaces $W_i\ne0$ of the operators $T_{\mathbf{q}}$, and we can write
$T_{\mathbf{q}}|_{W_i}=\lambda_i(\mathbf{q})I$ where the $\lambda_i$'s are distinct
linear functionals on $K$. In terms of $\omega$, we have
\begin{equation}\label{eq:action}
 \omega(\mathbf{q},\mathbf{q}')=0,\qquad
 \omega(\mathbf{q},L\mathbf{u})=\lambda_i(\mathbf{q})\mathbf{u}
 \qquad(\mathbf{q},\mathbf{q}'\in K,\ \mathbf{u}\in W_i).
\end{equation}
By $\Pi_i$ we denote the orthogonal projection of $Z$ onto $W_i$.

We regard the $\lambda_i$'s as points in the dual space $K^*$. They span $K^*$.
Indeed, if $\lambda_i(\mathbf{q})=0$ for all $i$, then
$\omega_{\mathbf{q}}=T_{\mathbf{q}}\omega_{\mathbf{p}}=0$, and hence $\mathbf{q}=0$
as $C$ is nondegenerate. Since $T_{\mathbf{p}}=I_W$, so all the points $\lambda_i$ lie
in the affine hyperplane $\lambda(\mathbf{p})=1$, which does not
contain the origin. Consequently, any two of the points are linearly independent,
while three of them are collinear if and only if they are linearly dependent. In
particular, if all the points $\lambda_i$ are collinear, then $\dim K\le2$ and so
$\delta(C)\le2$ by~\eqref{eq:delta}.

Next we choose suitable vectors $\mathbf{p}$ such that the common eigenspaces
depend continuously on $\mathbf{p}$.

\begin{lemma}\label{lem:eigen}
Let $O$ be the set of the vectors $\mathbf{p}$ such that the rank of
$\omega_{\mathbf{p}}$ is maximal and, among all such vectors, the number $d$ of
common eigenspaces is as large as possible. Then $O$ is open, and in a
neighborhood of any vector of $O$ the dimensions $\dim W_i$ are constant and the
projections $\Pi_i$ depend continuously on $\mathbf{p}$ after suitable reordering of
the $W_i$'s. Moreover, $\lambda_i(\mathbf{q})$ also depends continuously on
$\mathbf{p}$ whenever $\mathbf{q}\in K$ depends continuously on $\mathbf{p}$.
\end{lemma}
\begin{proof}
Let $\mathbf{p}_0\in O$ and extend the maps $L$ and $T_{\mathbf{q}}$ by zero on
$N=W^\perp$. As the rank of $\omega_{\mathbf{p}}$ is constant in a neighborhood
of $\mathbf{p}_0$, it is clear by the Cramer's rule that $L$ and the orthogonal
projections onto $K$ and $W$ depend continuously on $\mathbf{p}$. Since a finite union
of hyperplanes can not cover $K$, we may choose $\mathbf{q}\in K$ at
$\mathbf{p}_0$ such that the $d$ numbers $\lambda_i(\mathbf{q})$ are distinct, and
in this neighborhood we replace $\mathbf{q}$ by its orthogonal projection onto $K$.
Then $T_{\mathbf{q}}$ depends continuously on $\mathbf{p}$, and so do its
eigenvalues on $W$, see Kato~\cite[Chapter~II, Section~5.1]{Kato}. Thus
$T_{\mathbf{q}}$ has at least $d$ distinct eigenvalues on $W$ when $\mathbf{p}$ is
sufficiently close to $\mathbf{p}_0$.

On the other hand, each eigenspaces of $T_{\mathbf{q}}$ on $W$ is a sum of common
eigenspaces, and there are at most $d$ common eigenspaces as $d$ is as large as
possible. Therefore, $\mathbf{p}\in O$ and the eigenspaces of $T_{\mathbf{q}}$ on
$W$ are exactly the $d$ common eigenspaces. After suitable reordering, the
numbers $\lambda_i(\mathbf{q})$ depend continuously on $\mathbf{p}$, and then the
multiplicities $\dim W_i$ are constant. Note that $\Pi_i$ is zero on $N$. While on $W$
it is the product of the operators
$(T_{\mathbf{q}}-\lambda_k(\mathbf{q})I)/(\lambda_i(\mathbf{q})-\lambda_k(\mathbf{q}))$
with $k\ne i$. It follows that $\Pi_i$ depends continuously on $\mathbf{p}$, and
so does $\lambda_i(\mathbf{q}')=\tr(\Pi_iT_{\mathbf{q}})/\dim W_i$ if
$\mathbf{q}'\in K$ depends continuously on $\mathbf{p}$.
\end{proof}

In the following, we replace $O$ by a small neighborhood of one of its vectors as
in the lemma, and $\mathbf{p}$ denotes a vector in $O$ unless otherwise specified.
Moreover, for distinct indices $i,j,k$ we may assume that if the points
$\lambda_i,\lambda_j,\lambda_k$ are collinear for some $\mathbf{p}\in O$, then they
are collinear for all $\mathbf{p}\in O$. Indeed, three of the points are not
collinear if and only if they are linearly independent, and if this holds for some
$\mathbf{p}\in O$, then it also holds in a neighborhood of $\mathbf{p}$ by
Lemma~\ref{lem:eigen}. Therefore, we can take a vector in $O$ such that the number
of noncollinear triples is as large as possible, and replace $O$ by a sufficiently
small neighborhood of this vector.

For simplicity, we identify the point $\lambda_i$ with its index $i$, and write
$i\in\ell$ if $\lambda_i$ lies on a line $\ell$ in $K^*$. On each line through two
of the points, we fix an affine coordinate $t$ and denote the coordinate of $\lambda_i$
as $t_i$.

\subsection{A family of self-adjoint operators}\label{sec:operators}

In this subsection, we compare the operators $T_{\mathbf{q}}$ for a fixed vector
$\mathbf{q}$ and different vectors $\mathbf{p}$, it turns out that their inverses on
$\im T_{\mathbf{q}}$ depend linearly on $\mathbf{p}$.

\begin{lemma}\label{lem:pencil}
Let $\mathbf{q}\in V$, $K_1=\ker\omega_{\mathbf{q}}$ and
$Z_0=\im\omega_{\mathbf{q}}$, and let $L_0\colon Z_0\to V$ be a linear map such
that $\omega_{\mathbf{q}}L_0=I_{Z_0}$. For $\mathbf{w}\in K_1$, let
$D(\mathbf{w})=\Pi\omega_{\mathbf{w}}L_0$ where $\Pi$ is the orthogonal projection
of $Z$ onto $Z_0$. Then
\begin{itemize}
\item[(1)] $D(\mathbf{w})$ is self-adjoint operator on $Z_0$ which depends linearly on
$\mathbf{w}$.
\item[(2)] If $\mathbf{p}\in K_1$ and the rank of $\omega_{\mathbf{p}}$ is
maximal, then $\mathbf{q}\in K\subseteq K_1$, $Z_0=\im T_{\mathbf{q}}\subseteq W$
and $D(\mathbf{q}')=T_{\mathbf{q}'}D(\mathbf{p})$ for all $\mathbf{q}'\in K$. In
particular, $T_{\mathbf{q}}D(\mathbf{p})=I_{Z_0}$.
\end{itemize}
\end{lemma}
\begin{proof}
(1) It is clear that $D(\mathbf{w})$ depends linearly on $\mathbf{w}$. For any
$\mathbf{h},\mathbf{h}'\in Z_0$, applying~\eqref{eq:bianchi} with $B=I$ to
$\mathbf{q},\mathbf{w},L_0\mathbf{h},L_0\mathbf{h}'$, we have
\[
 \ip{\mathbf{h}}{D(\mathbf{w})\mathbf{h}'}
 =\ip{\mathbf{h}'}{D(\mathbf{w})\mathbf{h}},
\]
where we have used the fact that $\omega(\mathbf{q},\mathbf{w})=0$.

(2) Clearly $\mathbf{q}\in K$, and it follows by Lemma~\ref{lem:operators} that
$K\subseteq K_1$ and $\im T_{\mathbf{q}}=\im\omega_{\mathbf{q}}=Z_0$. Let
$\mathbf{q}'\in K$ and $\mathbf{h}\in Z_0$. Since $T_{\mathbf{q}}$ is self-adjoint and
commute with $T_{\mathbf{q}'}$, the space $W$ is the orthogonal direct sum of
$Z_0$ and $\ker T_{\mathbf{q}}$, and both of them are stable under
$T_{\mathbf{q}'}$. We have $\omega_{\mathbf{p}}L_0\mathbf{h}\in
D(\mathbf{p})\mathbf{h}+\ker T_{\mathbf{q}}$ by the definition of $D(\mathbf{p})$,
and applying $T_{\mathbf{q}'}$ to the both sides yields
\[
 \omega_{\mathbf{q}'}L_0\mathbf{h}=T_{\mathbf{q}'}\omega_{\mathbf{p}}L_0\mathbf{h}
 \in T_{\mathbf{q}'}D(\mathbf{p})\mathbf{h}+\ker T_{\mathbf{q}}.
\]
By comparing the components in $Z_0$, we get
$D(\mathbf{q}')\mathbf{h}=T_{\mathbf{q}'}D(\mathbf{p})\mathbf{h}$. For the last
assertion, just take $\mathbf{q}'=\mathbf{q}$ and note that
$D(\mathbf{q})=I_{Z_0}$.
\end{proof}

We apply this lemma as follows. Suppose that there are at least two points
$\lambda_i$, and let $j$ be an index. Since $\lambda_a(\mathbf{p})=1$ for all $a$,
neither $\lambda_a$ with $a\ne j$ nor $\lambda_a-\lambda_b$ with $a\ne b$ is a
multiple of $\lambda_j$. So there exists a vector $\mathbf{q}\in K$ such that
$\lambda_j(\mathbf{q})=0$ and the numbers $\lambda_a(\mathbf{q})$ are nonzero and
distinct. Then it is clear by~\eqref{eq:action} that
\[
 K_1=K\oplus LW_j,\qquad Z_0=\bigoplus_{a\ne j}W_a,
\]
and we can take $L_0\mathbf{h}=\lambda_a(\mathbf{q})^{-1}L\mathbf{h}$ for
$\mathbf{h}\in W_a$. It follows that
\begin{equation}\label{eq:familyweights}
 D(\mathbf{q}')\mathbf{h}
 =\frac{\lambda_a(\mathbf{q}')}{\lambda_a(\mathbf{q})}\mathbf{h},\qquad
 \Pi_kD(L\mathbf{v})\mathbf{h}
 =\frac{\Pi_k\omega(L\mathbf{v},L\mathbf{h})}{\lambda_a(\mathbf{q})},
\end{equation}
where $\mathbf{q}'\in K$, $\mathbf{v}\in W_j$ and $\mathbf{h}\in W_a$ with $a,k\ne
j$.

Let $\mathbf{v}\in W_j$ and consider the vectors $\mathbf{p}(\tau)=\mathbf{p}+\tau
L\mathbf{v}\in K_1$ for small $\tau$. By Lemma~\ref{lem:pencil}, the image of
$T_{\mathbf{q}}$ at $\mathbf{p}(\tau)$ is $Z_0$, whose dimension is $\dim W-\dim
W_j$, while the values of $\lambda_a(\mathbf{q})$ at $\mathbf{p}(\tau)$ with $a\ne
j$ are still nonzero and distinct by Lemma~\ref{lem:eigen}. By comparing the
dimensions, we see that $\lambda_j(\mathbf{q})$ is still zero and $Z_0$ is the
direct sum of the spaces $W_a$ at $\mathbf{p}(\tau)$ with $a\ne j$. Again by
Lemma~\ref{lem:pencil}, the operator
\[
 D(\mathbf{p}(\tau))=D(\mathbf{p})+\tau D(L\mathbf{v})
\]
acts on each of these spaces $W_a$ as a scalar $b_a(\tau)$, namely the reciprocal of
the value of $\lambda_a(\mathbf{q})$ at $\mathbf{p}(\tau)$. This is an eigenvalue of
multiplicity $\dim W_a$ and depends continuously on $\tau$. For brevity, write
$b_a=b_a(0)=1/\lambda_a(\mathbf{q})$. In order to give the expansion of $b_a(\tau)$
up to order two, we need the following.

\begin{lemma}\label{lem:second}
Let $A$ and $B$ be self-adjoint operators on the orthogonal direct sum $W'$ of
some nonzero subspaces $W_a$, and suppose that $A$ acts on each $W_a$ as a scalar
$b_a$ where the $b_a$'s are distinct. For an index $i$, assume that $A+\tau B$ has
an eigenvalue $b_i(\tau)$ of multiplicity $\dim W_i$ for small $\tau$, which
depends continuously on $\tau$ and satisfies $b_i(0)=b_i$. Let $B_k\colon W_i\to
W_k$ be the corresponding blocks of $B$. Then there exists real numbers $b_i'$ and
$b_i''$ such that $b_i(\tau)=b_i+b_i'\tau+b_i''\tau^2+o(\tau^2)$ when $\tau\to0$,
$B_i=b_i'I_{W_i}$ and
\begin{equation}\label{eq:second}
 b_i''I_{W_i}=\sum_{k\ne i}\frac{B_k^\top B_k}{b_i-b_k}.
\end{equation}
\end{lemma}
\begin{proof}
Let $B_*\colon W_i\to W_i^\perp$ be the linear map with components $B_k$ for
$k\ne i$, and let $G(\tau)$ denote the block of $A+\tau B-b_i(\tau)I$ on
$W_i^\perp$, which is invertible for small $\tau$ since $G(0)$ acts on each $W_k$
as the nonzero scalar $b_k-b_i$. By assumption, the rank of $A+\tau B-b_i(\tau)I$
is $\dim W_i^\perp$, hence the Schur complement of $G(\tau)$ is zero, that is,
\[
 (b_i-b_i(\tau))I_{W_i}+\tau B_i-\tau^2B_*G(\tau)^{-1}B_*=0.
\]
Dividing by $\tau$ and letting $\tau\to0$, we see that $B_i$ is a scalar operator
$b_i'I_{W_i}$. Then $B_*^\top G(\tau)^{-1}B_*$ is also a scalar operator when
$\tau\ne0$, and it tends to
\[
 B_*^\top G(0)^{-1}B_*=\sum_{k\ne i}\frac{B_k^\top B_k}{b_k-b_i}.
\]
Denote this scalar operator by $-b_i''I_{W_i}$, then the assertion follows.
\end{proof}

\section{Proof of the decomposition theorem}\label{sec:proofflat}

The aim of this section is to prove Proposition~\ref{prop:central}, and hence
Theorems~\ref{thm:decomp} and~\ref{thm:flat}. Keep the notations of
Section~\ref{sec:flat}.

\subsection{The graph and the idempotents}

Recall that $V=K\oplus\bigoplus_iLW_i$, and the values of $\omega$ on $K\times V$
are given by~\eqref{eq:action}. In the following we consider the values on $LW_i\times
LW_j$.

\begin{proposition}\label{prop:products}
Let $\mathbf{u}\in W_i$, $\mathbf{v}\in W_j$ and $\mathbf{w}\in W_k$.
\begin{itemize}
\item[(1)] If $B\in\HH(C)$, then $\ip{B\mathbf{u}}{\mathbf{v}}=0$ for $i\ne j$,
and
\begin{equation}\label{eq:three}
 \lambda_i\ip{B\mathbf{u}}{\omega(L\mathbf{v},L\mathbf{w})}
 +\lambda_j\ip{B\mathbf{v}}{\omega(L\mathbf{w},L\mathbf{u})}
 +\lambda_k\ip{B\mathbf{w}}{\omega(L\mathbf{u},L\mathbf{v})}=0.
\end{equation}
\item[(2)] $\Pi_k\omega(LW_i,LW_i)=0$ for all $k$, or equivalently,
$\omega(LW_i,LW_i)\subseteq W_i\oplus N$.
\item[(3)] Suppose $i,j,k$ are distinct. If $\lambda_i,\lambda_j,\lambda_k$ are
not collinear, then $\Pi_k\omega(LW_i,LW_j)=0$; otherwise, there is a trilinear
form $H_{ijk}$ on $W_i\times W_j\times W_k$ such that
\begin{equation}\label{eq:tensor}
 \ip{\mathbf{u}}{\omega(L\mathbf{v},L\mathbf{w})}
 =(t_j-t_k)H_{ijk}(\mathbf{u},\mathbf{v},\mathbf{w}),
\end{equation}
and $H_{ijk}$ is symmetric in the sense that it remains unchanged under any
simultaneous permutation of the indices and the arguments.
\item[(4)] If $i\ne j$, then $\omega(LW_i,LW_j)\subseteq W$, and there is a linear
functional $\mu_{ij}$ on $W_i$ such that
$\Pi_j\omega(L\mathbf{u},L\mathbf{v})=\mu_{ij}(\mathbf{u})\mathbf{v}$ for all
$\mathbf{u}\in W_i$ and $\mathbf{v}\in W_j$.
\end{itemize}
\end{proposition}
\begin{proof}
(1) For any $\mathbf{q}\in K$, applying~\eqref{eq:bianchi} to
$\mathbf{p},\mathbf{q},L\mathbf{u},L\mathbf{v}$, we have by~\eqref{eq:action}
that
\[
 \big(\lambda_i(\mathbf{q})-\lambda_j(\mathbf{q})\big)
 \ip{B\mathbf{u}}{\mathbf{v}}=0,
\]
and the first assertion is proved as $\lambda_i\ne\lambda_j$ for $i\ne j$.
Similarly, applying~\eqref{eq:bianchi} to
$\mathbf{q},L\mathbf{u},L\mathbf{v},L\mathbf{w}$, we see that the left hand side
of~\eqref{eq:three} is zero at every $\mathbf{q}\in K$, that is, \eqref{eq:three}
holds.

(2) In~\eqref{eq:three} with $B=I$ and $i=j\ne k$, the first two terms are multiple of
$\lambda_i$, while $\lambda_i$ and $\lambda_k$ are linearly independent, so the
last coefficient $\ip{\mathbf{w}}{\omega(L\mathbf{u},L\mathbf{v})}$ must be zero.

(3) Take $B=I$ in~\eqref{eq:three}. When the three points are not collinear, then they
are linearly independent and hence all the coefficients are zero. When they lie on
a line with affine coordinate $t$, we have
\begin{equation}\label{eq:relation}
 (t_j-t_k)\lambda_i+(t_k-t_i)\lambda_j+(t_i-t_j)\lambda_k=0,
\end{equation}
and every linear relation among the three points is a multiple of this one due to
the linear independence of any two of them. In particular, \eqref{eq:three} is the
product of~\eqref{eq:relation} and a scalar
$H_{ijk}(\mathbf{u},\mathbf{v},\mathbf{w})$, which is obviously trilinear,
and~\eqref{eq:tensor} follows by comparing the coefficients of $\lambda_i$. It is
easy to see that $H_{ijk}$ remains unchanged under the cyclic permutations, and the
same holds if we interchange $j$ with $k$ and $\mathbf{v}$ with $\mathbf{w}$, since
both the inner product and the factor $t_j-t_k$ in~\eqref{eq:tensor} change their
signs. Thus $H_{ijk}$ is symmetric.

(4) We apply the results of Subsection~\ref{sec:operators} to the index $i$
instead of $j$ and to $\mathbf{p}(\tau)=\mathbf{p}+\tau L\mathbf{u}$. By
Lemma~\ref{lem:second}, the block of $D(L\mathbf{u})$ on $W_j$ is a scalar
operator, and thus by~\eqref{eq:familyweights} we have
$\Pi_j\omega(L\mathbf{u},L\mathbf{v})=\mu_{ij}(\mathbf{u})\mathbf{v}$, where the number
$\mu_{ij}(\mathbf{u})$ is independent from $\mathbf{v}$ and linear in
$\mathbf{u}$. Next we show that $\omega(L\mathbf{u},L\mathbf{v})\in W$. For
sufficiently small $\tau\ne0$, the vector $\mathbf{v}\in Z_0$ is in the space $W$ at
$\mathbf{p}(\tau)$ by Lemma~\ref{lem:pencil}. Clearly
$\omega(\mathbf{p}(\tau),L\mathbf{v})
=\mathbf{v}+\tau\omega(L\mathbf{u},L\mathbf{v})$ is also in this space, and thus so is
$\omega(L\mathbf{u},L\mathbf{v})$. Since the orthogonal projection onto $W$ depends
continuously on $\mathbf{p}$, passing to the limit shows that
$\omega(L\mathbf{u},L\mathbf{v})$ is in the space $W$ at $\mathbf{p}$ as well.
\end{proof}

As $\omega$ is alternating, by item (5) of Proposition~\ref{prop:products} we have
\begin{equation}\label{eq:mixed}
 \omega(L\mathbf{u},L\mathbf{v})
 =\mu_{ij}(\mathbf{u})\mathbf{v}-\mu_{ji}(\mathbf{v})\mathbf{u}
 +\sum_{k\ne i,j}\Pi_k\omega(L\mathbf{u},L\mathbf{v})
\end{equation}
for all $\mathbf{u}\in W_i$ and $\mathbf{v}\in W_j$ with $i\ne j$. In terms of the
last sum, we define a graph which gives rise to idempotents of $\mathcal{A}(C)$.

\begin{definition}
Let $\mathbf{p}\in O$. The \textit{graph} of $C$ at $\mathbf{p}$ is defined as
follows: the set of vertices is $\{\lambda_i\}$, and there is an edge between two
distinct vertices $i$ and $j$ if $\Pi_k\omega(L\mathbf{u},L\mathbf{v})\ne0$ for some
$k\ne i,j$ and some $\mathbf{u}\in W_i$, $\mathbf{v}\in W_j$. Two vertices are said to
be \textit{adjacent}, or \textit{neighbors}, if there is an edge between them.
\end{definition}

According to item (3) of Proposition~\ref{prop:products}, two vertices $i$ and $j$
are adjacent if and only if there is a third point $k$ on the line through them
such that $H_{ijk}\ne0$. In such case, $i,j,k$ are pairwise adjacent as $H_{ijk}$ is
symmetric. In particular, every line containing an edge contains at least three of
the points $\lambda_i$.

\begin{example}
Let $C$ be the coordinatewise product on $\R^k$ and take
$\mathbf{p}=(\mathbf{e},\mathbf{e})$ with $\mathbf{e}=(1,\ldots,1)$. Then it is
clear that $\omega_{\mathbf{p}}(\mathbf{u},\mathbf{v})=\mathbf{v}-\mathbf{u}$,
$K=\{(\mathbf{x},\mathbf{x}):\mathbf{x}\in\R^k\}$ and
$T_{(\mathbf{x},\mathbf{x})}\mathbf{z}=(x_1z_1,\ldots,x_nz_n)$. Thus the common
eigenspaces are the $k$ coordinate axes. Since their number is as large as possible and
the $k$ points $\lambda_i$ are linearly independent, we may take $O$ to be a small
neighborhood of $\mathbf{p}$. With respect to the standard inner product on $V$, one has
easily $\omega(LW,LW)=0$ by direct calculation. Therefore, the graph consists of $k$
isolated vertices, which are in bijection with the $k$ summands of $\R^k$.
\end{example}

In general, for each connected component $g$ of the graph, let $Z_g$ be the
subspace of $Z$ spanned by the spaces $W_i$ and $\omega(LW_i,LW_i)$ with $i\in
g$, and let $Q_g$ denote the orthogonal projection of $Z$ onto $Z_g$. When $i$ and
$j$ are in different components, they are not adjacent and hence the last sum
in~\eqref{eq:mixed} is zero, i.e.,
\begin{equation}\label{eq:separateblocks}
 \omega(L\mathbf{u},L\mathbf{v})
 =\mu_{ij}(\mathbf{u})\mathbf{v}-\mu_{ji}(\mathbf{v})\mathbf{u}
 \qquad(\mathbf{u}\in W_i,\ \mathbf{v}\in W_j).
\end{equation}

\begin{lemma}\label{lem:orthogonal}
Let $\mathbf{p}\in O$, then $Z$ is the orthogonal direct sum of the subspaces $Z_g$,
where $g$ runs through all connected components of the graph.
\end{lemma}
\begin{proof}
Recall that the values of $\omega$ span $Z$, while both $\omega(K,V)$ and
$\omega(LW_i,LW_j)$ with $i\ne j$ are contained in $W$ by~\eqref{eq:action} and
item (4) of Proposition~\ref{prop:products}. Thus $Z$ is the sum of the subspaces
$Z_g$.

To show that these subspaces are pairwise orthogonal, let $i$ and $j$ be in
different components, $\mathbf{u},\mathbf{u}'\in W_i$ and
$\mathbf{v},\mathbf{v}'\in W_j$. Then by~\eqref{eq:separateblocks} we have
\[
 \ip{\omega(L\mathbf{u},L\mathbf{v})}{\omega(L\mathbf{u}',L\mathbf{v}')}
 =\mu_{ij}(\mathbf{u})\mu_{ij}(\mathbf{u}')\ip{\mathbf{v}}{\mathbf{v}'}
 +\mu_{ji}(\mathbf{v})\mu_{ij}(\mathbf{v}')\ip{\mathbf{u}}{\mathbf{u}'}, \] which
 remains unchanged if we interchange $\mathbf{v}$ with $\mathbf{v}'$.
Therefore, by applying~\eqref{eq:bianchi} with $B=I$ to the vectors
$L\mathbf{u},L\mathbf{u}',L\mathbf{v},L\mathbf{v}'$, we can see that the last two
terms cancel and so the first one is zero, that is, $\omega(LW_i,LW_i)$ is orthogonal
to $\omega(LW_j,LW_j)$. In addition, $W_i$ is orthogonal to $W_j$ and to
$\omega(LW_j,LW_j)$ by item (2) of Proposition~\ref{prop:products}, then the lemma
follows.
\end{proof}

For a connected component $g$, we denote
\[
 U_g=\bigoplus_{i\in g}LW_i,\qquad E_g=K\oplus\bigoplus_{j\notin g}LW_j.
\]
Then $V=E_g\oplus U_g$, and for each $i\in g$ we extend $\lambda_i$ to a linear
functional $\lambda_i'$ on $E_g$ through setting
$\lambda_i'(L\mathbf{v})=\mu_{ji}(\mathbf{v})$ for $\mathbf{v}\in W_j$ with
$j\notin g$.

\begin{lemma}\label{lem:component}
Let $\mathbf{p}\in O$ and let $g$ be a connected component of the graph. Suppose
$\mathbf{e}\in E_g$ and $\mathbf{u}\in W_i$ with $i\in g$.
\begin{itemize}
\item[(1)] $Q_g\omega(E_g,E_g)=0$ and
$Q_g\omega(\mathbf{e},L\mathbf{u})=\lambda_i'(\mathbf{e})\mathbf{u}$.
\item[(2)] If a linear map $\alpha$ can be adjoined to $C$ and is extended by
zero to $V$ as in~\eqref{eq:oneform}, then
$\ip{\alpha(\mathbf{e})}{\mathbf{u}}
=\lambda_i'(\mathbf{e})\ip{\alpha(\mathbf{p})}{\mathbf{u}}$.
\end{itemize}
\end{lemma}
\begin{proof}
(1) For $j$ and $k$ in different components, $\omega(LW_j,LW_k)$ is contained in
$W_j\oplus W_k$ by~\eqref{eq:separateblocks}. Now let $j$ and $k$ be in the same
component $h$. If $j=k$, then $\omega(LW_j,LW_k)$ is contained in $Z_h$ by definition.
If $j\ne k$, then this is also the case by~\eqref{eq:mixed}, since the vertices which
give nonzero terms in the last sum are adjacent to $j$ and hence they are in $h$. Note
that the subspaces $Z_h$ are pairwise orthogonal by
Lemma~\ref{lem:orthogonal}. Therefore, (1) follows easily by~\eqref{eq:action}
and~\eqref{eq:separateblocks}.

(2) For any $\mathbf{q}\in K$, applying~\eqref{eq:oneform} to
$\mathbf{p},\mathbf{q},L\mathbf{u}$, we have $\ip{\alpha(\mathbf{q})}{\mathbf{u}}
=\lambda_i(\mathbf{q})\ip{\alpha(\mathbf{p})}{\mathbf{u}}$. Obviously this holds for
arbitrary index $i$, and in particular (2) is true for $\mathbf{e}\in K$. So
we only need to consider $\mathbf{e}=L\mathbf{v}$ with $\mathbf{v}\in W_j$ and
$j\notin g$. Since $\lambda_i$ and $\lambda_j$ are linearly independent, we can
choose $\mathbf{q}\in K$ such that $\lambda_i(\mathbf{q})=1$ and
$\lambda_j(\mathbf{q})=0$, and then
$\ip{\alpha(\mathbf{q})}{\mathbf{u}}=\ip{\alpha(\mathbf{p})}{\mathbf{u}}$ and
$\ip{\alpha(\mathbf{q})}{\mathbf{v}}=0$. Apply~\eqref{eq:oneform} to
$\mathbf{q},L\mathbf{u},L\mathbf{v}$, by~\eqref{eq:separateblocks} we obtain
$\ip{\alpha(L\mathbf{v})}{\mathbf{u}}
=\mu_{ji}(\mathbf{v})\ip{\alpha(\mathbf{p})}{\mathbf{u}}$, which is the desired
equality.
\end{proof}

\begin{proposition}\label{lem:blocks}
For any $\mathbf{p}\in O$, the projections $Q_g$, where $g$ runs through all
connected components of the graph, make a complete set of orthogonal idempotents of
$\mathcal{A}(C)$.
\end{proposition}
\begin{proof}
According to Lemma~\ref{lem:orthogonal}, it amounts to show that
$Q_g\in\mathcal{A}(C)$ for each $g$. Assume that a linear map $\alpha$ can be
adjoined to $C$ and is extended by zero to $V$ as before. Since the left hand side
of~\eqref{eq:oneform} is multilinear and alternating, we only need to verify this
equality for $Q_g\alpha$ and three vectors in $K$ or in the spaces $LW_i$. If all of
them are in $E_g$, then every term is zero as $Q_g\omega(E_g,E_g)=0$. If they are
$\mathbf{e},\mathbf{f}\in E_g$ and $L\mathbf{u}$ with $\mathbf{u}\in W_i$ and
$i\in g$, then by Lemma~\ref{lem:component} the left hand side is
\[
 \lambda_i'(\mathbf{f})\ip{\alpha(\mathbf{e})}{\mathbf{u}}
 -\lambda_i'(\mathbf{e})\ip{\alpha(\mathbf{f})}{\mathbf{u}}=0.
\]
Finally, suppose at least two of them are in $U_g$. Then at most one of them is in
$U_h$ for any $h\ne g$, and~\eqref{eq:oneform} holds for $Q_h\alpha$ by above argument.
As it also holds for $\alpha=\sum_hQ_h\alpha$, it must hold for
$Q_g\alpha$.
\end{proof}

\begin{corollary}\label{cor:connected}
If $\mathcal{A}(C)=\R I$, then the graph of $C$ at any $\mathbf{p}\in O$ is
connected.
\end{corollary}
\begin{proof}
This is direct consequence of Proposition~\ref{lem:blocks}, as $I$ is the only
nonzero idempotent of $\R I$.
\end{proof}

Now we return to the vector $\mathbf{q}$ and the operators in
Subsection~\ref{sec:operators}. For $\mathbf{v}\in W_j$ and $i\ne j$, we apply
Lemma~\ref{lem:second} to $W'=Z_0$, $A=D(\mathbf{p})$ and $B=D(L\mathbf{v})$, and
use the notations $b_i''$ and $B_k$ therein. By $\ell$ we denote the line through $i$
and $j$. By~\eqref{eq:familyweights} and item (3) of
Proposition~\ref{prop:products}, we have $B_k=0$ if $k\notin\ell$, and
\begin{equation}\label{eq:Bk}
 \ip{B_k\mathbf{u}}{\mathbf{w}}
 =\frac{t_j-t_i}{\lambda_i(\mathbf{q})}H_{ijk}(\mathbf{u},\mathbf{v},\mathbf{w})
 \qquad(\mathbf{u}\in W_i,\ \mathbf{w}\in W_k,\ k\in\ell\setminus\{i,j\}).
\end{equation}
In particular, if $i$ and $j$ are not adjacent, then $B_k=0$ for all $k\ne i$, and
thus $b_i''=0$ by~\eqref{eq:second}. On the other hand, we have the following
lemma, which is a key step to the proof for Proposition~\ref{prop:line}.

\begin{lemma}\label{lem:extreme}
Suppose that $i$ has a neighbor on a line $\ell$ through $i$, and let $t$ be any
affine coordinate on $\ell$. Take such a neighbor $j$ with $1/(t_j-t_i)$ as large as
possible. Then there exists $\mathbf{v}\in W_j$ such that
$H_{ijk}(-,\mathbf{v},-)\ne0$ for some $k\in\ell\setminus\{i,j\}$, and the
following hold for any such $\mathbf{v}$.
\begin{itemize}
\item[(1)] $b_i''\ne0$, where $b_i''$ is as above for this $j$ and $\mathbf{v}$.
\item[(2)] The space $W_i$ is spanned by the vectors
$\Pi_i\omega(L\mathbf{v},L\mathbf{w})$ with $\mathbf{w}\in W_k$ and
$k\in\ell\setminus\{i,j\}$.
\end{itemize}
\end{lemma}
\begin{proof}
The existence of $\mathbf{v}$ is clear as $i$ and $j$ are adjacent.

(1) By~\eqref{eq:Bk}, there is some $k\ne i$ such that $B_k\ne0$, and any such $k$ is
a neighbor of $i$ on $\ell$. Note that
$\lambda\mapsto\lambda(\mathbf{q})$ is an affine function on $\ell$ which is zero
at $j$ and nonzero at $i$, hence there exists some $c\ne0$ such that
$\lambda_a(\mathbf{q})=c(t_a-t_j)$ for $a\in\ell$. By direct calculation, we have
\[
 \frac{1}{b_i-b_k}
 =c(t_j-t_i)^2\left(\frac{1}{t_k-t_i}-\frac{1}{t_j-t_i}\right).
\]
If $B_k\ne0$, then $\tr(B_k^\top B_k)>0$ and the difference in the brackets is
negative by the choice of $j$. So all the nonzero terms on the right hand side
of~\eqref{eq:second} have trace of the same sign, which implies that $b_i''\ne0$.

(2) The left hand side of~\eqref{eq:second} is invertible by (1), so the images of
the maps $B_k^\top$ with $k\in\ell\setminus\{i,j\}$ span $W_i$. As $D(L\mathbf{v})$
is self-adjoint, it follows by~\eqref{eq:familyweights} that
\[
 B_k^\top\mathbf{w}=\Pi_iD(L\mathbf{v})\mathbf{w}
 =\frac{\Pi_i\omega(L\mathbf{v},L\mathbf{w})}{\lambda_k(\mathbf{q})}
\]
for all $\mathbf{w}\in W_k$. This completes the proof.
\end{proof}

\subsection{Lines with three points}\label{sec:three}

In this subsection, our mission is to compute the commutators of some self-adjoint and
skew-adjoint operators and show that every line containing an edge of the graph contains
at least
four of the points $\lambda_i$.

For each $\mathbf{b}=(\mathbf{x},\mathbf{y})\in V$, let
$\sigma\mathbf{b}=(\mathbf{x},-\mathbf{y})$. It is easy to see
\begin{equation}\label{eq:sigma}
 \omega(\sigma\mathbf{b},\mathbf{c})=-\omega(\mathbf{b},\sigma\mathbf{c}),
 \qquad
 \omega(\mathbf{b},\sigma\mathbf{c})=\omega(\mathbf{c},\sigma\mathbf{b})
 \qquad(\mathbf{b},\mathbf{c}\in V),
\end{equation}
and in particular $\omega(\sigma\mathbf{b},\sigma\mathbf{c})
=-\omega(\mathbf{b},\mathbf{c})$. Applying~\eqref{eq:bianchi} with $B=I$ to
$\mathbf{b},\mathbf{c},\sigma\mathbf{b},\sigma\mathbf{c}$ yields
\begin{equation}\label{eq:gauss}
 \|\omega(\mathbf{b},\mathbf{c})\|^2
 =\|\omega(\mathbf{b},\sigma\mathbf{c})\|^2
 -\ip{\omega(\mathbf{b},\sigma\mathbf{b})}{\omega(\mathbf{c},\sigma\mathbf{c})}
 \qquad(\mathbf{b},\mathbf{c}\in V).
\end{equation}

In the rest of this subsection, let $\mathbf{p}\in O$ and suppose that $\ell$ is a
line which contains an edge and exactly three of the points $\lambda_i$, say
$\lambda_1,\lambda_2,\lambda_3$. Obviously $H_{123}\ne0$. We always write
$\{i,j,k\}=\{1,2,3\}$, while $a$ denote an index with $a\notin\ell$. According
to~\eqref{eq:relation}, there are nonzero multiples $\xi_i$ of $\lambda_i$ such that
\[
 \xi_1+\xi_2+\xi_3=0,
\]
where $\xi_i=\xi_i(\mathbf{p})\lambda_i$ with $\xi_i(\mathbf{p})\ne0$ as
$\lambda_i(\mathbf{p})=1$, and every linear relation among the $\xi_i$ is a multiple of
this one. Let \[ K_\ell=K\oplus LW_1\oplus LW_2\oplus LW_2,\qquad
Z_\ell=\bigoplus_{a\notin\ell}W_a,
\]
and denote by $\Pi_\ell$ the orthogonal projection of $Z$ onto $Z_\ell$. Since
$\lambda_i,\lambda_j,\lambda_a$ are not collinear, it is clear by~\eqref{eq:action}
and Proposition~\ref{prop:products} that
\begin{equation}\label{eq:threeline}
 \Pi_\ell\omega(K_\ell,K_\ell)=0,\qquad
 \Pi_i\omega(K\oplus LZ_\ell,K\oplus LW_j)=0\quad(i\ne j).
\end{equation}

First we modify the map $L$ on the subspaces $W_1,W_2,W_3$.

\begin{lemma}\label{lem:normal}
There is a linear map $J\colon W_1\oplus W_2\oplus W_3\to K_\ell$ with the
following properties.
\begin{itemize}
\item[(1)] $\omega(\mathbf{q}',J\mathbf{u})=\xi_i(\mathbf{q}')\mathbf{u}$ and
$\omega(J\mathbf{u},J\mathbf{v})\in W_k$ for all $\mathbf{q}'\in K$,
$\mathbf{u}\in W_i$ and $\mathbf{v}\in W_j$.
\item[(2)] For each $\mathbf{v}\in W_j$ there exists some $\eta\ge0$ such that
$\omega(J\mathbf{v},J\omega(J\mathbf{v},J\mathbf{u}))=-\eta\mathbf{u}$ for all
$\mathbf{u}\in W_i$. Moreover, if $\omega(J\mathbf{v},JW_i)\ne0$, then $\eta$ is
positive.
\end{itemize}
\end{lemma}
\begin{proof}
(1) For each $i\in\ell$, as $\lambda_j$ and $\lambda_k$ are linearly independent, we
can take linear map $\kappa\colon W_i\to K$ such that
$\lambda_j(\kappa\mathbf{u})=-\mu_{ij}(\mathbf{u})$ and
$\lambda_k(\kappa\mathbf{u})=-\mu_{ik}(\mathbf{u})$ for all $\mathbf{u}\in W_i$.
Define $J\mathbf{u}=\xi_i(\mathbf{p})(L\mathbf{u}+\kappa\mathbf{u})$ for
$\mathbf{u}\in W_i$. Then the first claim is clear by~\eqref{eq:action}, while for
$\mathbf{u}\in W_i$ and $\mathbf{v}\in W_j$ we have by~\eqref{eq:action},
\eqref{eq:mixed} and~\eqref{eq:threeline} that
\[
 \omega(L\mathbf{u}+\kappa\mathbf{u},L\mathbf{v}+\kappa\mathbf{v})
 =\omega(L\mathbf{u},L\mathbf{v})-\mu_{ij}(\mathbf{u})\mathbf{v}
 +\mu_{ji}(\mathbf{v})\mathbf{u}
 =\Pi_k\omega(L\mathbf{u},L\mathbf{v}),
\]
which gives the second one.

(2) Let $\mathbf{v}\in W_j$ and consider the blocks of $D(L\mathbf{v})$ as
in~\eqref{eq:Bk}. Since $\ell$ contains only three of the points, $B_k\colon W_i\to
W_k$ is the only block in the right hand side of~\eqref{eq:second} which can be
nonzero, and hence $B_k^\top B_k$ is a scalar operator on $W_i$. Note that $B_k$ is a
nonzero multiple of the map $\mathbf{u}\mapsto\omega(J\mathbf{v},J\mathbf{u})$
by~\eqref{eq:familyweights} and the previous formula. Therefore, for some $\eta>0$ we have
\[
 \ip{\omega(J\mathbf{v},J\mathbf{u})}{\omega(J\mathbf{v},J\mathbf{u}')}
 =\eta\ip{\mathbf{u}}{\mathbf{u}'}
 \qquad(\mathbf{u},\mathbf{u}'\in W_i),
\]
and $\eta>0$ if and only if $\omega(J\mathbf{v},JW_i)\ne0$. On the other hand, for any
$\mathbf{u}'\in W_i$ and $\mathbf{w}\in W_k$, applying~\eqref{eq:bianchi} with $B=I$
to $\mathbf{q}',J\mathbf{u}',J\mathbf{v},J\mathbf{w}$ for all $\mathbf{q}'\in K$, we
have by (1) that
\[
 \xi_i\ip{\mathbf{u}'}{\omega(J\mathbf{v},J\mathbf{w})}
 +\xi_j\ip{\mathbf{v}}{\omega(J\mathbf{w},J\mathbf{u}')}
 +\xi_k\ip{\mathbf{w}}{\omega(J\mathbf{u}',J\mathbf{v})}=0.
\]
By the choice of the $\xi_i$, the three inner products are equal, and in particular
$\ip{\omega(J\mathbf{v},J\mathbf{w})}{\mathbf{u}'}
=-\ip{\mathbf{w}}{\omega(J\mathbf{v},J\mathbf{u}')}$. Take
$\mathbf{w}=\omega(J\mathbf{v},J\mathbf{u})$ with $\mathbf{u}\in W_i$, then the right
hand side is $-\eta\ip{\mathbf{u}}{\mathbf{u}'}$, and (2) follows.
\end{proof}

In order to apply~\eqref{eq:gauss} to $\mathbf{p}$ and $J\mathbf{u}$, we need following
lemma.

\begin{lemma}\label{lem:dzero}
With the above notations, $\omega(\mathbf{p},\sigma\mathbf{p})\in Z_\ell$ and
$\omega(\mathbf{p},\sigma J\mathbf{u})\in Z_\ell$ for all $\mathbf{u}\in W_i$ with
$i\in\ell$.
\end{lemma}
\begin{proof}
Let $\mathbf{d}=\omega(\mathbf{p},\sigma\mathbf{p})\in W$. First we show that
$\mathbf{d}\in Z_\ell$, that is, $\mathbf{d}_k=\Pi_k\mathbf{d}$ is zero for all
$k\in\ell$. For any $\mathbf{q}'\in K$, we have by~\eqref{eq:sigma} and
Lemma~\ref{lem:operators} that
\[
 \omega(\mathbf{p},\sigma\mathbf{q}')=\omega(\mathbf{q}',\sigma\mathbf{p})
 =T_{\mathbf{q}'}\mathbf{d},
\]
and thus $\sigma\mathbf{q}'-LT_{\mathbf{q}'}\mathbf{d}\in K$. Now choose $\mathbf{q}'$
with $\lambda_i(\mathbf{q}')=0$ and $\lambda_k(\mathbf{q}')=1$. Then in the same way,
for any $\mathbf{v}\in W_j$ one has
\[
 \Pi_i\omega(J\mathbf{v},\sigma\mathbf{q}')
 =\Pi_i\omega(\mathbf{q}',\sigma J\mathbf{v})
 =\lambda_i(\mathbf{q}')\Pi_i\omega(\mathbf{p},\sigma J\mathbf{v})=0.
\]
Since the components of $T_{\mathbf{q}'}\mathbf{d}$ in $W_i$ and $W_k$ are $0$ and
$\mathbf{d}_k$, respectively, it follows from~\eqref{eq:threeline} and item (2) of
Proposition~\ref{prop:products} that the left hand side is
$\Pi_i\omega(J\mathbf{v},L\mathbf{d}_k)$, which is a nonzero multiple of
$\omega(J\mathbf{v},J\mathbf{d}_k)$. Hence $\omega(J\mathbf{v},J\mathbf{d}_k)=0$ for
all $\mathbf{v}\in W_j$. As $H_{123}\ne0$, there is some $\mathbf{v}\in W_j$ with
$\omega(J\mathbf{v},JW_k)\ne0$, and then item (2) of Lemma~\ref{lem:normal} forces that
$\mathbf{d}_k=0$.

Next we consider the vector $\omega(\mathbf{p},\sigma
J\mathbf{u})=\omega(J\mathbf{u},\sigma\mathbf{p})$ for $\mathbf{u}\in W_i$, where
$\sigma\mathbf{p}\in L\mathbf{d}+K\subseteq K\oplus LZ_\ell$ by the above argument.
According to~\eqref{eq:action}, \eqref{eq:threeline} and item (4) of
Proposition~\ref{prop:products}, this vector is in $W_i\oplus Z_\ell$ and its
component in $W_i$ is a multiple of $\mathbf{u}$, where the factor is independent of
$\mathbf{u}$. As $\omega(\mathbf{p},J\mathbf{u})=\xi_i(\mathbf{p})\mathbf{u}$, there
is a number $\theta_i$ such that $\omega(\mathbf{p},\sigma
J\mathbf{u}-\theta_iJ\mathbf{u})\in Z_\ell$, or equivalently,
\[
 \sigma J\mathbf{u}-\theta_iJ\mathbf{u}\in K\oplus LZ_\ell
 \qquad(\mathbf{u}\in W_i).
\]
It remains to show that $\theta_i=0$ for all $i\in\ell$. Since $H_{123}\ne0$, we
can take $\mathbf{u}\in W_i$ and $\mathbf{v}\in W_j$ such that
$\omega(J\mathbf{u},J\mathbf{v})\ne0$. Then by~\eqref{eq:sigma}
and~\eqref{eq:threeline} one has \[ \theta_i\omega(J\mathbf{u},J\mathbf{v})
=\Pi_k\omega(\sigma J\mathbf{u},J\mathbf{v}) =-\Pi_j\omega(J\mathbf{u},\sigma
J\mathbf{v}) =-\theta_j\omega(J\mathbf{u},J\mathbf{v}),
\]
and hence $\theta_i=-\theta_j$. This holds for any two of the three index, so all the
$\theta_i$ are zero.
\end{proof}

Now we choose $\mathbf{q}\in K$ such that $\lambda_i(\mathbf{q})=0$ for $i\in\ell$ and
$\lambda_a(\mathbf{q})\ne0$ for $a\notin\ell$. This is possible by the fact $\lambda_a$
is not a linear combination of $\lambda_1,\lambda_2,\lambda_3$. When $\ell$ contains all
the
points $\lambda_i$, we have $\mathbf{q}=0$ and $Z_\ell=0$, and the following arguments
works as well. It is clear by~\eqref{eq:action} that
\[
 K_\ell=\ker\omega_{\mathbf{q}},\qquad Z_\ell=\im\omega_{\mathbf{q}},\qquad
 \omega_{\mathbf{q}}L_\ell=I_{Z_\ell},
\]
where $L_\ell\colon Z_\ell\to V$ is the linear map defined by
$L_\ell\mathbf{h}=\lambda_a(\mathbf{q})^{-1}L\mathbf{h}$ for $\mathbf{h}\in W_a$.
For $\mathbf{b}\in K_\ell$ and $\mathbf{w}\in Z$, define two operators
$\varphi(\mathbf{b})$ and $\rho(\mathbf{w})$ on $Z_\ell$ as follows:
\[
 \varphi(\mathbf{b})=\Pi_\ell\omega_{\mathbf{b}}L_\ell,\qquad
 \ip{\rho(\mathbf{w})\mathbf{h}}{\mathbf{h}'}
 =\ip{\mathbf{w}}{\omega(L_\ell\mathbf{h}',L_\ell\mathbf{h})}
 \qquad(\mathbf{h},\mathbf{h}'\in Z_\ell).
\]
Clearly $\rho(\mathbf{w})$ is skew-adjoint, and $\varphi(\mathbf{q}')$ with
$\mathbf{q}'\in K$ acts on each $W_a$ as scalar
$\lambda_a(\mathbf{q}')/\lambda_a(\mathbf{q})$.

\begin{lemma}\label{lem:rho}
Let $\mathbf{z}=\omega(\mathbf{q},\sigma\mathbf{q})\in Z_\ell$.
\begin{itemize}
\item[(1)] For any $\mathbf{b},\mathbf{c}\in K_\ell$, the operator
$\varphi(\mathbf{b})$ is self-adjoint and $\Pi_\ell\omega(\mathbf{b},\sigma\mathbf{c})
=\varphi(\mathbf{b})\varphi(\mathbf{c})\mathbf{z}
=\varphi(\mathbf{c})\varphi(\mathbf{b})\mathbf{z}$.
\item[(2)] For any $\mathbf{q}'\in K$, $\mathbf{u}\in W_i$ and $\mathbf{v}\in
W_j$, we have $\rho(\mathbf{u})\mathbf{z}=0$ and
\[
 [\varphi(\mathbf{q}'),\varphi(J\mathbf{u})]
 =\xi_i(\mathbf{q}')\rho(\mathbf{u}),\qquad
 [\varphi(J\mathbf{u}),\varphi(J\mathbf{v})]
 =\rho(\omega(J\mathbf{u},J\mathbf{v})),
\]
where $[A,B]=AB-BA$ as usual.
\end{itemize}
\end{lemma}
\begin{proof}
(1) The first claim is a direct consequence from item (1) of Lemma~\ref{lem:pencil}.
As $\sigma\mathbf{c}-L_\ell\omega(\mathbf{q},\sigma\mathbf{c})$ is in
$\ker\omega_{\mathbf{q}}=K_\ell$, it follows from~\eqref{eq:threeline} that
\[
 \Pi_\ell\omega(\mathbf{b},\sigma\mathbf{c})
 =\varphi(\mathbf{b})\omega(\mathbf{q},\sigma\mathbf{c}).
\]
Similarly, one has $\omega(\mathbf{q},\sigma\mathbf{c})
=\Pi_\ell\omega(\mathbf{c},\sigma\mathbf{q})=\varphi(\mathbf{c})\mathbf{z}$. This
gives the first equality, and the second one follows as
$\Pi_\ell\omega(\mathbf{b},\sigma\mathbf{c})$ is symmetric with respect to
$\mathbf{b}$ and $\mathbf{c}$ by~\eqref{eq:sigma}.

(2) Let $\mathbf{h},\mathbf{h}'\in Z_\ell$. It follows from~\eqref{eq:action},
\eqref{eq:threeline} and item (4) of Proposition~\ref{prop:products} that the vector
$\omega(\mathbf{q}',L_\ell\mathbf{h})-\varphi(\mathbf{q}')\mathbf{h}$ is zero, while
$\omega(J\mathbf{u},L_\ell\mathbf{h})-\varphi(J\mathbf{u})\mathbf{h}$ is a multiple of
$\mathbf{u}$. Let $(\mathbf{b},\mathbf{c})$ be $(\mathbf{q}',J\mathbf{u})$ or
$(J\mathbf{u},J\mathbf{v})$. Since $Z_\ell,W_i,W_j$ are pairwise orthogonal,
applying~\eqref{eq:bianchi} with $B=I$ to
$\mathbf{b},\mathbf{c},L_\ell\mathbf{h},L_\ell\mathbf{h}'$ we have
\[
 \ip{\omega(\mathbf{b},\mathbf{c})}{\omega(L_\ell\mathbf{h}',L_\ell\mathbf{h})}
 =\ip{\varphi(\mathbf{b})\mathbf{h}'}{\varphi(\mathbf{c})\mathbf{h}}
 -\ip{\varphi(\mathbf{b})\mathbf{h}}{\varphi(\mathbf{c})\mathbf{h}'}
 =\ip{[\varphi(\mathbf{b}),\varphi(\mathbf{c})]\mathbf{h}}{\mathbf{h}'}.
\]
That is, $[\varphi(\mathbf{b}),\varphi(\mathbf{c})]
=\rho(\omega(\mathbf{b},\mathbf{c})$, and the two formulas follow from item (1) of
Lemma~\ref{lem:normal}. In particular, we have
$\xi_i(\mathbf{p})\rho(\mathbf{u})\mathbf{z}
=[\varphi(\mathbf{p}),\varphi(J\mathbf{u})]\mathbf{z}=0$ by (1), and therefore
$\rho(\mathbf{u})\mathbf{z}=0$ as $\xi_i(\mathbf{p})\ne0$.
\end{proof}

Since the operators $\varphi(\mathbf{q}')$ with $\mathbf{q}'\in K$ are
simultaneously diagonalizable, every operator $A$ on $Z_\ell$ can be written uniquely as
sum of operators $A_\chi$ with $\chi\in K^*$, where
$[\varphi(\mathbf{q}'),A_\chi]=\chi(\mathbf{q}')A_\chi$ for all $\mathbf{q}'\in
K$, and $A_\chi$ is called the component of $A$ of weight $\chi$. For $\mathbf{u}\in
W_i$ and $r\in\R$, we write $\varphi(\mathbf{u})=\varphi(J\mathbf{u})$ for short, and
let $\varphi_r(\mathbf{u})$ denote its component of weight $r\xi_i$.

\begin{lemma}\label{lem:weights}
Let $\mathbf{u}\in W_i$, $\mathbf{v}\in W_j$ and
$\mathbf{w}=\omega(J\mathbf{v},J\mathbf{u})\in W_k$, and let $\mathbf{z}$ be as
Lemma~\ref{lem:rho}.
\begin{itemize}
\item[(1)] $\varphi(\mathbf{u})=\sum_r\varphi_r(\mathbf{u})$ and
$\rho(\mathbf{u})=\sum_rr\varphi_r(\mathbf{u})$, where only finitely many terms
are nonzero.
\item[(2)] $\rho(\mathbf{v})\varphi_r(\mathbf{u})\mathbf{z}
=-r^2\varphi_{-r}(\mathbf{w})\mathbf{z}$ for all $r\in\R$.
\end{itemize}
\end{lemma}
\begin{proof}
(1) For any $\chi\in K^*$, by comparing the components of weight $\chi$ of the first
formula in item (2) of Lemma~\ref{lem:rho}, we have
\[
 \chi(\mathbf{q}')\varphi(\mathbf{u})_\chi
 =\xi_i(\mathbf{q}')\rho(\mathbf{u})_\chi
 \qquad(\mathbf{q}'\in K).
\]
If $\varphi(\mathbf{u})_\chi=0$, then $\rho(\mathbf{u})_\chi=0$. Otherwise, $\chi$ is
zero on $\ker\xi_i$, that is, $\chi=r\xi_i$ for some $r\in\R$, and hence
$\rho(\mathbf{u})_\chi=r\varphi(\mathbf{u})_\chi=r\varphi_r(\mathbf{u})$, which gives
the two formulas.

(2) By (1) and item (2) of Lemma~\ref{lem:rho}, we have \[
\sum_{s,r}[\varphi_s(\mathbf{v}),\varphi_r(\mathbf{u})]
=[\varphi(\mathbf{v}),\varphi(\mathbf{u})] =\rho(\mathbf{w})=-r\varphi_{-r}(\mathbf{w}),
\]
where $[\varphi_s(\mathbf{v}),\varphi_r(\mathbf{u})]$ is of weight $s\xi_j+r\xi_i$,
while $\varphi_{-r}(\mathbf{w})$ is of weight $-r\xi_k=r\xi_j+r\xi_i$. Since $\xi_i$
and $\xi_j$ are linearly independent, by comparing the components we obtain
$[\varphi_s(\mathbf{v}),\varphi_r(\mathbf{u})]=0$ for $s\ne r$ and
$[\varphi_r(\mathbf{v}),\varphi_r(\mathbf{u})]=-r\varphi_{-r}(\mathbf{w})$. As
$\rho(\mathbf{v})\mathbf{z}=0$, it follows that
\[
 \rho(\mathbf{v})\varphi_r(\mathbf{u})\mathbf{z}
 =[\rho(\mathbf{v}),\varphi_r(\mathbf{u})]\mathbf{z}
 =r[\varphi_r(\mathbf{v}),\varphi_r(\mathbf{u})]\mathbf{z}
 =-r^2\varphi_{-r}(\mathbf{w})\mathbf{z}.
\]
\end{proof}

Now we are ready to prove the main result of this subsection.

\begin{proposition}\label{prop:fourpoints}
Let $\mathbf{p}\in O$. Then every line containing an edge of the graph of $C$ at
$\mathbf{p}$ contains at least four of the points $\lambda_i$.
\end{proposition}
\begin{proof}
Recall that such a line contains at least three of the points. Suppose there was such
a line $\ell$ containing exactly three of them. Keep the above notations and take a
nonzero vector $\mathbf{u}\in W_i$. As $H_{123}\ne0$, we can choose $\mathbf{v}\in
W_j$ with $\omega(J\mathbf{v},JW_i)\ne0$. By item (2) of Lemma~\ref{lem:normal}, after
rescaling $\mathbf{v}$ we may assume $\omega(J\mathbf{v},J\mathbf{w})=-\mathbf{u}$, where
$\mathbf{w}=\omega(J\mathbf{v},J\mathbf{u})$. Then item (2) of Lemma~\ref{lem:weights}
implies that
\[
 \rho(\mathbf{v})^2\varphi_r(\mathbf{u})\mathbf{z}
 =-r^2\rho(\mathbf{v})\varphi_{-r}(\mathbf{w})\mathbf{z}
 =-r^4\varphi_r(\mathbf{u})\mathbf{z}
 \qquad(r\in\R),
\]
here in the second equality the lemma is applied to $\mathbf{w}$ and $-r$ instead of
$\mathbf{u}$ and $r$. Since $\rho(\mathbf{v})$ is skew-adjoint, the operator
$-\rho(\mathbf{v})^2$ has a positive semidefinite square root $G$. The previous
equation says exactly that $-\rho(\mathbf{v})^2$ acts on the vector
$\varphi_r(\mathbf{u})\mathbf{z}$ as the scalar $r^4$. This implies that
$G\varphi_r(\mathbf{u})\mathbf{z}=r^2\varphi_r(\mathbf{u})\mathbf{z}$ for all
$r\in\R$.

Finally, applying~\eqref{eq:gauss} to $\mathbf{p}$ and $J\mathbf{u}$, we have by
Lemma~\ref{lem:dzero} and item (1) of Lemma~\ref{lem:rho} that
\[
 \begin{aligned}
 \xi_i(\mathbf{p})^2\|\mathbf{u}\|^2
 &=\|\varphi(\mathbf{p})\varphi(\mathbf{u})\mathbf{z}\|^2
 -\ip{\varphi(\mathbf{p})^2\mathbf{z}}{\varphi(\mathbf{u})^2\mathbf{z}}\\
 &=\ip{[\varphi(\mathbf{p}),\varphi(\mathbf{u})]\varphi(\mathbf{p})\mathbf{z}}
 {\varphi(\mathbf{u})\mathbf{z}}
 =\xi_i(\mathbf{p})
 \ip{\rho(\mathbf{u})\varphi(\mathbf{p})\mathbf{z}}{\varphi(\mathbf{u})\mathbf{z}},
 \end{aligned}
\]
where in the second equality we have used the fact that $\varphi(\mathbf{p})$ and
$\varphi(\mathbf{u})$ are self-adjoint and
$\varphi(\mathbf{p})\varphi(\mathbf{u})\mathbf{z}
=\varphi(\mathbf{u})\varphi(\mathbf{p})\mathbf{z}$. On the other hand, by
$\rho(\mathbf{u})\mathbf{z}=0$ and item (1) of Lemma~\ref{lem:weights} one has
\[
 \rho(\mathbf{u})\varphi(\mathbf{p})\mathbf{z}
 =-[\varphi(\mathbf{p}),\rho(\mathbf{u})]\mathbf{z}
 =-\xi_i(\mathbf{p})\sum_rr^2\varphi_r(\mathbf{u})\mathbf{z}
 =-\xi_i(\mathbf{p})G\varphi(\mathbf{u})\mathbf{z}.
\]
Therefore, $\|\mathbf{u}\|^2
=-\ip{G\varphi(\mathbf{u})\mathbf{z}}{\varphi(\mathbf{u})\mathbf{z}}\le0$, which
contradicts to the assumption $\mathbf{u}\ne0$.
\end{proof}

\subsection{\texorpdfstring{A proof of Theorem~\ref{thm:flat}}{A proof of the
theorem on flat bilinear forms}}

First we show that the points $\lambda_i$ are collinear when $\mathcal{A}(C)=\R
I$. This is an analogue of the Sylvester--Gallai theorem and the proof is given by
adjusting the Kelly's argument to our situation, see e.g. Borwein and
Moser~\cite[p.~113]{BM}. The following lemma is a part of his argument.

\begin{lemma}\label{lem:kelly}
Let $\ell$ be a line in a Euclidean space and $j$ a point which is not on $\ell$.
Then among any three distinct points of $\ell$ there exist two points $k$ and $k'$
such that
\[
 0<\dist(k,\ell')<\dist(j,\ell),
\]
where $\ell'$ is the line through $j$ and $k'$.
\end{lemma}
\begin{proof}
Denote by $f$ the foot of the perpendicular from $j$ to $\ell$. Two of the three
points, say $k$ and $k'$, lie on the same closed ray of $\ell$ starting from $f$, and
we may assume that $k$ is closer to $f$ than $k'$. It follows that
$|k-k'|\le|f-k'|<|j-k'|$. By computing the area of the triangle with vertices $j,k,k'$
by two ways, we get
\[
 \dist(k,\ell')=\dist(j,\ell)\frac{|k-k'|}{|j-k'|}<\dist(j,\ell).
\]
Moreover, $\dist(k,\ell')>0$ as $k$ is not on $\ell'$.
\end{proof}

Note that, Proposition~\ref{prop:fourpoints} is only available for the lines which
contain an edge, so we need one more lemma.

\begin{lemma}\label{lem:quadratic}
Let $\mathbf{p}\in O$ and $\mathbf{v}\in W_j$. Suppose that
$\lambda_i,\lambda_a,\lambda_c$ are distinct points on a line which does not contain
$\lambda_j$, and let $b_i'',b_a'',b_c''$ be the numbers given by
Lemma~\ref{lem:second} for $A=D(\mathbf{p})$ and $B=D(L\mathbf{v})$ as in
Subsection~\ref{sec:operators}. Then there exist nonzero numbers
$\gamma_i,\gamma_a,\gamma_c$ such that
\[
 \gamma_ib_i''+\gamma_ab_a''+\gamma_cb_c''=0.
\]
\end{lemma}
\begin{proof}
Since the three points are collinear and any two of them are linearly independent,
there exists nonzero numbers $\gamma_i,\gamma_a,\gamma_c$ such that
\begin{equation}\label{eq:gamma}
 \gamma_ib_i\lambda_i+\gamma_ab_a\lambda_a+\gamma_cb_c\lambda_c=0.
\end{equation}
Let $K_0=\{\mathbf{q}'\in K:\lambda_j(\mathbf{q}')=0\}$. By assumption, $\lambda_j$
is not a linear combination of the three points, hence every linear relation among
the restrictions of $b_i\lambda_i$, $b_a\lambda_a$ and $b_c\lambda_c$ to $K_0$ is a
multiple of~\eqref{eq:gamma}.

For small $\tau$, let $\lambda_i^\tau,\lambda_a^\tau,\lambda_c^\tau$ denote the
corresponding points at $\mathbf{p}(\tau)=\mathbf{p}+\tau L\mathbf{v}$. As
$K_0\subseteq\ker\omega_{\mathbf{p}(\tau)}$ by~\eqref{eq:action}, it follows from
Lemma~\ref{lem:pencil} that for each $\mathbf{q}'\in K_0$ the operator
$D(\mathbf{q}')$ acts on the space $W_a$ at $\mathbf{p}(\tau)$ as the scalar
$b_a(\tau)\lambda_a^\tau(\mathbf{q}')$. Note that this scalar is an eigenvalue of
$D(\mathbf{q}')$ and depends continuously on $\tau$, so it must be constant. Thus
$b_a(\tau)\lambda_a^\tau=b_a\lambda_a$ on $K_0$, and the same holds for $i$ and $c$.
By the choice of $O$, the points $\lambda_i^\tau,\lambda_a^\tau,\lambda_c^\tau$ are
still collinear, so there is a nontrivial linear relation among
$b_i(\tau)\lambda_i^\tau$, $b_a(\tau)\lambda_a^\tau$ and $b_a(\tau)\lambda_c^\tau$, and
we may assume that its coefficients are $\gamma_i,\gamma_a,\gamma_c$ by restricting it
to $K_0$. Since the three points take the value one at $\mathbf{p}(\tau)$, we obtain
\[
 \gamma_ib_i(\tau)+\gamma_ab_a(\tau)+\gamma_cb_c(\tau)=0,
\]
and by comparing the coefficients of $\tau^2$, the lemma follows.
\end{proof}

\begin{proposition}\label{prop:line}
If $\mathcal{A}(C)=\R I$, then the points $\lambda_i$ are collinear for all
$\mathbf{p}\in O$.
\end{proposition}
\begin{proof}
On the contrary, assume that the points $\lambda_i$ are not collinear for some
$\mathbf{p}\in O$. As the graph is connected by Corollary~\ref{cor:connected},
there must be two edges which have a common vertex and lie on distinct lines. In
other words, there are triples $(\ell,i,j)$ such that $\ell$ is a line containing an
edge, $i$ is an endpoint of this edge and $j$ is a neighbor of $i$ which is not on
$\ell$. Obviously there are only finitely many such triples. Choose a Euclidean metric
on the hyperplane $\lambda(\mathbf{p})=1$ of $K^*$ and take such $(\ell,i,j)$ with
$\dist(j,\ell)$ as small as possible.

Let $t$ be affine coordinate on the line through $i$ and $j$ with $t_i=0$ and
$t_j=1$. If $a$ is any neighbor of $i$ on this line, then $(\ell,i,a)$ is also such a
triple, and by the choice of $(\ell,i,j)$ we have
\[
 \dist(j,\ell)\le\dist(a,\ell)=|t_a|\dist(j,\ell).
\]
It follows that $|t_a|\ge1$ and $1/(t_a-t_i)\le1=1/(t_j-t_i)$, that is, $j$ is the
neighbor of $i$ taken in Lemma~\ref{lem:extreme} for this line. Hence $b_i''\ne0$ for
some $\mathbf{v}\in W_j$ by the item (1) of this lemma.

We claim that there is at most one point $\lambda_a$ on $\ell$ which is not a neighbor
of $j$. Otherwise, suppose there were two such points $a$ and $c$. Then $a,c\ne i$ and
$b_a''=b_c''=0$ as they are not adjacent to $j$, and thus $b_i''=0$ by
Lemma~\ref{lem:quadratic}, which is absurd. By Proposition~\ref{prop:fourpoints},
there are at least four of the points $\lambda_a$ on $\ell$, and hence at least three
of them are neighbors of $j$.

According to Lemma~\ref{lem:kelly}, there exist two neighbors $k$ and $k'$ of $j$ on
$\ell$ such that $0<\dist(k,\ell')<\dist(j,\ell)$, where $\ell'$ is the line through
$j$ and $k'$. Since $\ell'$ contains the edge between $j$ and $k'$, and $k$ is a
neighbor of $j$ which is not on $\ell'$, the triple $(\ell',j,k)$ is also of this
form, which contradicts the choice of $(\ell,i,j)$.
\end{proof}

In case $\delta(C)=2$, we also need the following simple fact.

\begin{lemma}\label{lem:transfer}
Let $\mathbf{p}\in O$ and $B\in\HH(C)$, and suppose $Z=W$. Then each $W_i$ is
stable under $B$. Moreover, if $\lambda_i,\lambda_j,\lambda_k$ are distinct and
collinear, then
\begin{equation}\label{eq:transfer}
 H_{ijk}(B\mathbf{u},\mathbf{v},\mathbf{w})
 =H_{ijk}(\mathbf{u},B\mathbf{v},\mathbf{w})
 =H_{ijk}(\mathbf{u},\mathbf{v},B\mathbf{w})
\end{equation}
for all $\mathbf{u}\in W_i$, $\mathbf{v}\in W_j$ and $\mathbf{w}\in W_k$.
\end{lemma}
\begin{proof}
The first claim follows from item (1) of Proposition~\ref{prop:products} as $Z$ is the
orthogonal direct sum of the $W_i$. According to~\eqref{eq:tensor}, the coefficients
in~\eqref{eq:three} is the products of the three numbers in~\eqref{eq:transfer} with
$t_j-t_k$, $t_k-t_i$ and $t_i-t_j$, respectively. These three numbers are equal as
every linear relation among $\lambda_i,\lambda_j,\lambda_k$ is a multiple
of~\eqref{eq:relation}.
\end{proof}

Now we are ready to prove Proposition~\ref{prop:central}, and consequently
Theorems~\ref{thm:flat} and~\ref{thm:decomp}.

\begin{proof}[Proof of Proposition~\ref{prop:central}]
Just as Subsection~\ref{sec:common}, we may assume without loss of generality that
$C$ is nondegenerate. Let $\mathbf{p}\in O$. By Proposition~\ref{prop:line}, the
points $\lambda_i$ are collinear, and hence $\dim K\le2$ and $\delta(C)=\dim K-\dim
N\le2$.

Now suppose $\delta(C)=2$, which implies that $\dim K=2$, $N=0$ and
$Z=W=\bigoplus_iW_i$. As the points $\lambda_i$ span $K^*$, there are at least two of
them, and all of them lie on one line. First we show that every $B\in\HH(C)$ acts on
each $W_i$ as a scalar. Since the graph is connected by
Corollary~\ref{cor:connected}, we can take the neighbor $j$ of $i$ as in
Lemma~\ref{lem:extreme}, and thus $H_{ijk}\ne0$ for some $k$. By
Lemma~\ref{lem:transfer}, the space $W_j$ is stable under $B$ and hence has a basis
which is consisting of eigenvectors of the self-adjoint operator $B$. Therefore, there
is an
eigenvector $\mathbf{v}\in W_j$ with $H_{ijk}(-,\mathbf{v},-)\ne0$, say
$B\mathbf{v}=\beta\mathbf{v}$. For any $\mathbf{u}\in W_i$ and $\mathbf{w}\in W_{k'}$
with $k'\ne i,j$, we have by~\eqref{eq:tensor} and~\eqref{eq:transfer} that \[
\ip{B\mathbf{u}}{\omega(L\mathbf{v},L\mathbf{w})}
=(t_j-t_k)H_{ijk'}(\mathbf{u},B\mathbf{v},\mathbf{w})
 =\beta\ip{\mathbf{u}}{\omega(L\mathbf{v},L\mathbf{w})}.
\]
Again by Lemma~\ref{lem:extreme}, the vectors $\Pi_i\omega(L\mathbf{v},L\mathbf{w})$
span $W_i$, which implies that $B\mathbf{u}=\beta\mathbf{u}$ for all $\mathbf{u}\in
W_i$.

At last, if $i$ and $j$ are adjacent, then $H_{ijk}\ne0$ for some $k$. It follows
by~\eqref{eq:transfer} that $B$ acts on $W_i$ and $W_j$ as the same scalar. As the
graph is connected, all these scalars are equal, i.e., $B$ is a scalar operator.
Therefore, $\HH(C)=\R I$ and we are done.
\end{proof}

\section{Flat bilinear forms of intercalate matrices}\label{sec:critical}

This section is devoted to the flat bilinear form $F$ of an intercalate matrix $M$ with
fewer colors than conjectured. Firstly we study the space $\HH(F)$ and the orthogonal
projections in it, and then we apply Theorem~\ref{thm:flat} to decompose the target
space of $F$.

\subsection{General setup}

To prove Theorem~\ref{thm:main}, it remains to show that $f(r,s)\ge r\circ s$ for all
$r$ and $s$. Assume the contrary. Then for some $r$ and $s$ there is an intercalate
matrix of size $r\times s$ with less than $r\circ s$ colors. Take such a matrix $M$ with
$r+s$ as small as possible. By taking the transpose if necessary, we may assume
$r\le s$. We fix this matrix in the rest of this section and in
Sections~\ref{sec:color} and~\ref{sec:shared}, denote by $\CC$ the set of its colors and
let $n=|\CC|$. By the choice of $M$, every intercalate matrix of size $r'\times s'$ with
$r'+s'<r+s$, in particular every proper submatrix of $M$, has at least $r'\circ s'$
colors. Now we summarize some useful properties of $M$.

\begin{proposition}\label{prop:critical}
Keep the above notations. Then
\begin{itemize}
\item[(1)] $n=(r\circ s)-1=r+s-2$,
\item[(2)] the monomial $u^{r-1}v^{s-1}$ occurs in the polynomial $(u+v)^n$ over $\F_2$,
\item[(3)] $r\ge9$.
\end{itemize}
\end{proposition}
\begin{proof}
Item (1) is due to Zaragoza Mart\'{\i}nez~\cite[p.~78]{Zaragoza}, see
also~\cite[Lemma~28]{GRZ}. Item (3) is a direct consequence of~\cite[Theorem~18]{GRZ},
which says that the conjecture is true for $r\le8$. For item (2), note that $(u+v)^n$ is
not in the ideal $(u^r,v^s)$ as $n<r\circ s$, while by (1) the only monomial of degree
$n$ which is not in this ideal is $u^{r-1}v^{s-1}$. Therefore, this monomial must occur
in $(u+v)^n$.
\end{proof}

Recall from the introduction that $M$ gives rise to the flat bilinear form
$F\colon\R^r\times\R^s\to\R^{\CC}$ defined by
$F(\mathbf{e}_i,\mathbf{e}_j)=\mathbf{e}_{M_{ij}}$, whose values span obviously
$\R^{\CC}$. The linear operators on $\R^{\CC}$ can be identified with the real matrices
indexed by $\CC$, and then by~\eqref{eq:HC} the space $\HH(F)$ consists of the real
symmetric matrices $B$ such that
\begin{equation}\label{eq:rect}
 B_{M_{ij},M_{kl}}=B_{M_{il},M_{kj}}
 \qquad\text{for all }i,k\text{ and }j,l.
\end{equation}

We need to fix some notations. Let $I$ denote the identity matrix, $\one\in\R^{\CC}$ the
vector with all entries $1$
and $J=\one\one^\top$ the matrix with all entries $1$. For a condition on the colors,
for example $a\sim b$, let $\ind{a\sim b}$ be $1$ if it holds and $0$ otherwise. For a
subset $S$ of $\CC$, let $S^c=\CC\setminus S$ and identify $\R^S$ with the subspace of
$\R^{\CC}$ spanned by the vectors $\mathbf{e}_a$ with $a\in S$. For a matrix $B$ indexed
by $\CC$ and $S,S'\subseteq\CC$, we denote by $B[S,S']$ the submatrix of $B$ with rows
in $S$ and columns in $S'$, and write $B[S]=B[S,S]$ for short.

It is clear $I$ and $J$ are in $\HH(F)$. Moreover, if we apply a real function to
every entry of a matrix $B\in\HH(F)$, then the resulting matrix is also in $\HH(F)$. For
example, the matrix with entries $\ind{B_{ab}=c}$ is in $\HH(F)$ for any $c\in\R$.

\subsection{The space \texorpdfstring{$\HH(F)$}{H(F)}}

The choice of $M$ imposes very strong restriction on the matrices in $\HH(F)$. We start
with the rectangles of $M$ with exactly two colors.

\begin{lemma}\label{lem:subset}
Let $S$ be a subset of $\CC$ such that for each rectangle of $M$ with exactly two colors
$a$ and $b$, we have $a\in S$ if and only if $b\in S$. Then $S=\varnothing$ or $S=\CC$.
\end{lemma}
\begin{proof}
Assume the contrary, we have $0<|S|<n$, and let $a_i$ (resp. $b_j$) denote the number
of colors of $S$ in row $i$ (resp. column $j$). Suppose $M_{ij}\notin S$. If there is a
color of $S$ which occurs both in row $i$ and in column $j$, then this color and $M_{ij}$
are the two colors of a rectangle by~\eqref{eq:intercalate}, which contradicts the
assumption on $S$. Thus $a_i+b_j\le|S|$, and by applying the similar argument to $S^c$
we have $(s-a_i)+(r-b_j)\le n-|S|$ when $M_{ij}\in S$. As $n=r+s-2$, it follows that
\[
 a_i+b_j\le|S|\quad\text{if }M_{ij}\notin S,\qquad
 a_i+b_j\ge|S|+2\quad\text{if }M_{ij}\in S.
\]
After a reordering of the rows and columns, we may assume $a_1\ge\cdots\ge a_r$ and
$b_1\ge\cdots\ge b_n$. If $M_{ij}\in S$, then $a_k+b_l\ge a_i+b_j>|S|$ for all $k\le i$
and $l\le j$, and so all the colors of the upper left $i\times j$ submatrix are in
$S$. Similarly, if $M_{ij}\notin S$, then all the colors of the lower right
$(r-i+1)\times(s-j+1)$ submatrix are in $S^c$.

By item (2) of Proposition~\ref{prop:critical}, the monomial $u^{r-1}v^{s-1}$ occurs in
$(u+v)^n=(u+v)^{|S|}(u+v)^{n-|S|}$ over $\F_2$. So there exist $i$ and $j$ such that
$u^{i-1}v^{j-1}$ occurs in $(u+v)^{|S|}$ and $u^{r-i}v^{s-j}$ occurs in $(u+v)^{n-|S|}$.
This implies that
\[
 |S|<i\circ j,\qquad n-|S|<(r-i+1)\circ(s-j+1)
\]
by the definition of the Hopf--Stiefel function. Therefore, if $M_{ij}\in S$, then the
above upper left submatrix has less than $i\circ j$ colors; if $M_{ij}\notin S$, then the
above lower right submatrix has less than $(r-i+1)\circ(s-j+1)$ colors. Since
$0<|S|<n$, in either case this is a proper submatrix of $M$, which contradicts with the
choice of $M$.
\end{proof}

\begin{lemma}\label{lem:diagonal}
All the diagonal entries of a matrix $B\in\HH(F)$ are equal.
\end{lemma}
\begin{proof}
Take a diagonal entry $c$ of $B$ and let $S$ be the nonempty set of the colors $a$ with
$B_{aa}=c$. For each rectangle of $M$ with exactly two colors $a$ and $b$, we have
$B_{aa}=B_{bb}$ by~\eqref{eq:rect}, and so $a\in S$ if and only if $b\in S$. Thus
$S=\CC$ by Lemma~\ref{lem:subset}.
\end{proof}

Given an equivalence relation $\sim$ on $\CC$, then each row $i$ of $M$ induces a
partition of the columns, where two columns $j$ and $l$ are in the same class if and
only if
$M_{ij}\sim M_{il}$, and similarly each column of $M$ induces a partition of the rows.
To study these partitions, we need the following simple fact about the Hopf--Stiefel
function.

\begin{lemma}\label{lem:product}
For all positive integer $a,b,c,d$, we have $(ac)\circ(bd)\le(a\circ b)(c\circ d)$.
\end{lemma}
\begin{proof}
Take subsets $A,B$ and $A',B'$ of two vector spaces over $\F_2$, respectively, with
$|A|=a$, $|B|=b$, $|A'|=c$ and $|B'|=d$ such that $|A+B|=a\circ b$ and
$|A'+B'|=c\circ d$. This is possible thanks to item (2) of Lemma~\ref{lem:binary}. By
applying item (1) of the same lemma to the direct sum of these two spaces, we have
\[
 (ac)\circ(bd)\le|(A\times A')+(B\times B')|=|(A+B)\times(A'+B')|,
\]
where the last number is $(a\circ b)(c\circ d)$.
\end{proof}

\begin{lemma}\label{lem:quotient}
Let $\sim$ be an equivalence relation on $\CC$ whose classes all have size $m$, and
suppose that the matrix with entries $\ind{a\sim b}$ is in $\HH(F)$. If all the rows of
$M$ induce the same partition of the columns and all the columns of $M$ induce the same
partition of the rows, then $m\in\{1,n\}$.
\end{lemma}
\begin{proof}
Assume to the contrary that $1<m<n$ and we will seek for a contradiction. Let $r'$ and
$s'$ be the numbers of classes in the common partitions of the rows and of the columns,
respectively. Note that $M_{ij}\sim M_{kj}\sim M_{kl}$ whenever the rows $i,k$ are in
the same class and the columns $j,l$ are in the same class. Hence $M$ can be divided
into $r's'$ blocks such that the colors in each block are equivalent, and by $M'$ we
denote the $r'\times s'$ matrix obtained from $M$ by replacing each block by the class
of
its colors. By definition, the entries in each row and in each column of $M'$ are
distinct. In addition, $M_{ij}\sim M_{kl}$ implies that $M_{il}\sim M_{kj}$ by
assumption and~\eqref{eq:rect}, hence $M'$ is an intercalate matrix
by~\eqref{eq:intercalate}, and it has $n/m$ colors. Since $m\ge2$ and $r\le s$, we have
\[
 s'\le\frac nm\le\frac{r+s-2}{2}<s.
\]
So $r'+s'<r+s$, and thus $r'\circ s'\le n/m$ by the choice of $M$.

Next let $a$ and $b$ be the sizes of the largest classes of the rows and of the columns,
respectively, and take the corresponding $a\times b$ block of $M$. It has at most $m$
colors and is a proper submatrix as $m<n$, thus $a\circ b\le m$ again by the choice of
$M$. Note that $r\le ar'$ and $s\le bs'$, and that Hopf--Stiefel function is
nondecreasing in each argument. Then by Lemma~\ref{lem:product} we have
\[
 r\circ s\le(ar')\circ(bs')\le(a\circ b)(r'\circ s')
 \le m\cdot\frac nm=n.
\]
This is absurd as $n<r\circ s$.
\end{proof}

\subsection{The projections in \texorpdfstring{$\HH(F)$}{H(F)}}

An orthogonal projection $P$ on $\R^{\CC}$ is a symmetric matrix with $P^2=P$, hence
$\ip{P\mathbf{e}_a}{P\mathbf{e}_c}=P_{ac}$ for all $a,c\in\CC$, i.e., $P$ is the Gram
matrix of the vectors $P\mathbf{e}_a$. We recall some elementary facts of its principal
submatrices.

\begin{proposition}\label{lem:principal}
Suppose $P$ is an orthogonal projection on $\R^{\CC}$ and $S\subseteq\CC$.
\begin{itemize}
\item[(1)] All the eigenvalues of $P[S]$ are in $[0,1]$. In particular,
$\rk P[S]\ge\tr P[S]$.
\item[(2)] The eigenspace of $P[S]$ for eigenvalue one is $\im P\cap\R^S$.
\item[(3)] The orthogonal complement of $P\R^S$ in $\im P$ is $\im P\cap\R^{S^c}$.
Moreover,
\[
 \rk P[S]=\dim P\R^S=\rk P-\dim(\im P\cap\R^{S^c}).
\]
\end{itemize}
\end{proposition}
\begin{proof}
Take any $\mathbf{y}\in\R^S$, then we have
\[
 \mathbf{y}^\top P[S]\mathbf{y}=\|P\mathbf{y}\|^2
 =\|\mathbf{y}\|^2-\|(I-P)\mathbf{y}\|^2.
\]
Then it is easy to see that (1) and (2) hold. For (3), note that
$\ip{\mathbf{z}}{P\mathbf{y}}=\ip{\mathbf{z}}{\mathbf{y}}$ for all $\mathbf{z}\in\im P$
and $\mathbf{y}\in\R^S$, and so a vector $\mathbf{z}\in\im P$ is orthogonal to $P\R^S$
if and only if it is orthogonal to $\R^S$, that is, $\mathbf{z}\in\R^{S^c}$. Finally,
$P[S]$ is the Gram matrix of the vectors $P\mathbf{e}_a$, which span $P\R^S$, hence $\rk
P[S]=\dim P\R^S$.
\end{proof}

Let $L$ be an intercalate matrix with colors in $\CC$, and let $(P\mathbf{e}_{L_{ij}})$
denote the matrix obtained from $L$ by replacing each color $a$ by the vector
$P\mathbf{e}_a$. The spaces spanned by the rows and columns of this matrix are called
its \textit{row space} and \textit{column space}, and their dimensions are denoted by
$R_P(L)$ and $S_P(L)$, respectively. Let $S$ and $S'$ be the sets of the colors in some
column and in some row of $L$, respectively. By taking the entries in this column, we
have a surjective linear map from the row space to $P\R^S$. Similarly, we have a
surjective linear map from the column space to $P\R^S$. It follows from
Proposition~\ref{lem:principal} that
\begin{equation}\label{eq:oneline}
 R_P(L)\ge\rk P[S]\ge\tr P[S],\qquad
 S_P(L)\ge\rk P[S']\ge\tr P[S'].
\end{equation}

Now suppose that $P\in\HH(F)$ is nonzero. Then the form $PF$ is flat, see
Section~\ref{sec:flat}, and it is given by the matrix $(P\mathbf{e}_{M_{ij}})$. Thus
\[
 R(PF)=R_P(M),\qquad S(PF)=S_P(M),\qquad
 \delta(PF)=R(PF)+S(PF)-\rk P.
\]
The following are some useful facts about such projections.

\begin{proposition}\label{prop:projection}
Let $P\in\HH(F)$ be a nonzero orthogonal projection and let $p=\rk(P)/n$.
\begin{itemize}
\item[(1)] Every diagonal entry of $P$ is $p$. Moreover, $|P_{ac}|\le p$ for all
$a,c\in\CC$, and $P_{ac}=\pm p$ if and only if $P\mathbf{e}_a=\pm P\mathbf{e}_c$.
\item[(2)] $R(PF)\ge rp$, $S(PF)\ge sp$ and $\delta(PF)\ge2p>0$.
\item[(3)] If $\delta(PF)=1$, then a linear combination of the rows (resp. columns) of
the matrix $(P\mathbf{e}_{M_{ij}})$ is zero whenever it is zero in one column (resp.
row).
\end{itemize}
\end{proposition}
\begin{proof}
(1) By Lemma~\ref{lem:diagonal}, all the diagonal entries of $P$ are equal, and they are
$p$ since their sum is $\tr P=\rk P=np$. This implies that
\[
 \|P\mathbf{e}_a\pm P\mathbf{e}_c\|^2=2(p\pm P_{ac})
\]
for all $a,c\in\CC$, and the rest of (1) follows.

(2) Each column of $M$ has $r$ distinct colors and each row has $s$ distinct colors, so
the first two inequalities follow from (1) and~\eqref{eq:oneline}, and thus
$\delta(PF)\ge rp+sp-np=2p$ as $n=r+s-2$.

(3) Suppose $\delta(PF)=1$, then by (2) we have
\[
 R(PF)=1+np-S(PF)\le1+np-sp=rp+1-2p<rp+1.
\]
Let $S$ be the set of the colors in some column of $M$, and consider the above
surjective linear map from the row space to $P\R^S$. Note that
$\dim P\R^S=\rk P[S]\ge\tr P[S]=rp>R(PF)-1$. By comparing the dimensions, this
surjective map is indeed an isomorphism, and (3) holds for the rows. Similar to the case
of rows, (3) also holds for the columns.
\end{proof}

For example, the orthogonal projection $P_0=J/n$ onto $\R\one$ is in $\HH(F)$, and
$\delta(P_0F)=1+1-1=1$ as all the entries of the matrix $(P_0\mathbf{e}_{M_{ij}})$ are
equal to $\one/n$.

Combining Proposition~\ref{prop:projection} and Lemma~\ref{lem:quotient}, we have the
following.

\begin{lemma}\label{lem:distinct}
Let $P\in\HH(F)$ be a nonzero orthogonal projection with $\delta(PF)=1$, and write
$a\approx c$, if $P\mathbf{e}_a=P\mathbf{e}_c$. If the classes of $\approx$ all have the
same size, then this size is $1$ or $n$.
\end{lemma}
\begin{proof}
According to item (1) of Proposition~\ref{prop:projection}, the matrix with entries
$\ind{a\approx c}=\ind{P_{ac}=p}$ are in $\HH(F)$, where $p=\rk(P)/n$. If
$M_{ij}\approx M_{il}$, then by item (3) of the same proposition the columns $j$ and $l$
of the matrix $(P\mathbf{e}_{M_{ij}})$ are equal. It follows that all the rows of $M$
induce the same partition of the columns, and similarly all the columns induce the same
partition of the rows, hence Lemma~\ref{lem:quotient} applies.
\end{proof}

In order to remove the assumption on the partitions in Lemma~\ref{lem:quotient}, we need
the following technical lemma.

\begin{lemma}\label{lem:average}
Let $\sim$ be an equivalence relation on $\CC$ whose classes all have size $m$ with
$1<m<n$, and let $Q$ be the orthogonal projection onto the space of the vectors in
$\R^{\CC}$ which are constant on each class. If $Q\in\HH(F)$, then $P_0=J/n$ is one of
the projections in the decomposition given by Theorem~\ref{thm:flat} for the form $QF$.
\end{lemma}
\begin{proof}
For any matrix $B$ indexed by $\CC$, the entries of $QBQ$ are the averages of $B$ over
the products of two classes. Hence by~\eqref{eq:HP} the space $\HH(QF)$ consists of the
matrices in $\HH(F)$ which are constant on each product of two classes, and in
particular it contains $P_0$. As all the projections in the decomposition commute with
$P_0$ by item (2) of Theorem~\ref{thm:flat}, each of them maps $\one$ either to $\one$
or to zero. Since their sum is $Q$ and $Q\one=\one$, there is a unique projection $P$
among them such that $P\one=\one$. We need to show that $P=P_0$.

Note that $P=PQ\in\HH(QF)\subseteq\HH(F)$ and $P(QF)=PF$, so $\delta(PF)$ is either one
or two by item (2) of Proposition~\ref{prop:projection} and item (1) of
Theorem~\ref{thm:flat}. If $\delta(PF)$ was two, then by item (3) of the same theorem
$P_0$ acts as a scalar on $\im P$, and this scalar must be one as $\one\in\im P$.
This forces $P=P_0$, which contradicts to $\delta(P_0F)=1$. Therefore, $\delta(PF)=1$.

Let $\approx$ be the equivalence relation in Lemma~\ref{lem:distinct} for this
projection $P$, and let $B$ be the matrix with entries
$B_{ac}=\ind{a\approx c}=\ind{P_{ac}=p}$, where $p=\rk(P)/n$. As $P=PQ$, each class of
$\approx$ is union of classes of $\sim$. So $B\in\HH(F)$ is constant on each product
of two classes of $\sim$, i.e., $B\in\HH(QF)$, and we have $PB\in\HH(QF)\subseteq\HH(F)$
by item (2) of Theorem~\ref{thm:flat}. Then by Lemma~\ref{lem:diagonal} the number
\[
 (PB)_{aa}=\sum_{a\in\CC}P_{ac}B_{ca}=p\,|\{c\in\CC:c\approx a\}|
\]
is independent of $a$, that is, the classes of $\approx$ all have the same size. This
size is at least $m>1$, so it must be $n$ by Lemma~\ref{lem:distinct}. Consequently, all
the columns of $P$ are equal, and so $P=P_0$ by $P\one=\one$.
\end{proof}

After these preparations, now we are able to prove the main result of this subsection.

\begin{proposition}\label{prop:uniform}
Let $\sim$ be an equivalence relation on $\CC$ whose classes all have size $m$. If the
matrix $E$ with entries $E_{ac}=\ind{a\sim c}$ is in $\HH(F)$, then $m\in\{1,n\}$.
\end{proposition}
\begin{proof}
On the contrary, assume that $1<m<n$ and let $Q=E/m\in\HH(F)$, which is the orthogonal
projection in
Lemma~\ref{lem:average}. For any two columns $j$ and $j'$ of $M$, define a linear map
$\alpha\colon\R^r\to\im Q$ by $\alpha(\mathbf{e}_i)=Q\mathbf{e}_{M_{ij}}$ if
$M_{ij}\sim M_{ij'}$, and $\alpha(\mathbf{e}_i)=0$ otherwise. Since
$\ip{Q\mathbf{e}_a}{Q\mathbf{e}_c}=\ind{a\sim c}/m$, the inner product
$\ip{\alpha(\mathbf{e}_i)}{Q\mathbf{e}_{M_{kl}}}$ is $1/m$ if
$M_{ij}\sim M_{ij'}\sim M_{kl}$, and zero otherwise. In the first case, we have
$M_{kj}\sim M_{il}\sim M_{kj'}$ as $E\in\HH(F)$. So this inner product is symmetric with
respect to $i$ and $k$, i.e., $\alpha$ can be adjoined to $QF$ as a column. Then
$P_0\alpha$ can also be adjoined to $QF$ as a column by Lemma~\ref{lem:average} and item
(4) of Theorem~\ref{thm:flat}. By direct computation, we have
\[
 \ip{P_0\alpha(\mathbf{e}_i)}{Q\mathbf{e}_{M_{kl}}}
 =\frac1n\ip{\alpha(\mathbf{e}_i)}{\one}
 =\frac1n\ind{M_{ij}\sim M_{ij'}}
\]
as $\ip{Q\mathbf{e}_a}{\one}=1$ for all $c\in\CC$. This number is also symmetric with
respect to $i$ and $k$. It follows that $M_{ij}\sim M_{ij'}$ holds for all $i$ whenever it
holds for some $i$, that is, all the rows of $M$ induce the same partition of the
columns. By a similar manner, all the columns induce the same partition of the rows, and
thus $m\in\{1,n\}$ by Lemma~\ref{lem:quotient}. This is absurd as we assume $1<m<n$.
\end{proof}

\subsection{Decomposition of \texorpdfstring{$\R^{\CC}$}{the target space}}

Now we are ready to decompose the space $\R^{\CC}$. The form $\bar F=(I-P_0)F$ is flat
as $I-P_0\in\HH(F)$, and its matrix can be obtained from $M$ by replacing each color $a$
by $\mathbf{e}_a-\one/n$. These $n$ vectors span $\one^\perp$ and any $n-1$ of them are
linearly independent. Since $r\le s<n$, so the entries in each row and in each column
are linearly independent, and hence so are the columns and the rows. It follows that
\[
 \delta(\bar F)=r+s-(n-1)=3.
\]
According to item (1) of Theorem~\ref{thm:flat}, there are at least two summands in the
decomposition of $\one^\perp$ with respect to form $\bar F$. By extending the
corresponding projections trivially to $\R^{\CC}$, namely by zero on $\R\one$, we obtain
the following decomposition of $I$ into pairwise orthogonal projections
\begin{equation}\label{eq:decomposition}
 I=P_0+P_1+\cdots+P_b,\qquad P_0=J/n,\quad b\ge2.
\end{equation}
We fix this decomposition in the rest of this section and in Sections~\ref{sec:color}
and~\ref{sec:shared}. For $0\le g\le b$, denote
\[
 p_g=\rk(P_g)/n\qquad\text{and}\qquad\delta_g=\delta(P_gF).
\]
Then $\delta_0=1$, while for $g>0$ we have $P_g\one=0$, $P_gF=P_g\bar F$ and
$P_g\in\HH(\bar F)\subseteq\HH(F)$ thanks to~\eqref{eq:HP}, so $\delta_g$ is either one
or two by item (2) of Proposition~\ref{prop:projection} and item (1) of
Theorem~\ref{thm:flat}.

Next we turn to study the entries of the projections $P_g$ with $g>0$.

\begin{lemma}\label{lem:rowsum}
Let $1\le g\le b$ and let $B\in\HH(F)$ be a matrix whose row sums are all equal. Then
$BP_g=P_gB\in\HH(F)$. Moreover, if $\delta_g=2$, then $BP_g$ is a multiple of $P_g$.
\end{lemma}
\begin{proof}
Let $\varrho$ denote the common row sum of $B$ and we have $BP_0=P_0B=\varrho P_0$, and it
follows from~\eqref{eq:HP} that
\[
 B-\varrho P_0=(I-P_0)B(I-P_0)\in\HH(\bar F).
\]
By item (2) of Theorem~\ref{thm:flat} and $P_gP_0=P_0P_g=0$, we have
\[
 P_gB=P_g(B-\varrho P_0)=(B-P_0)P_g=BP_g\in\HH(\bar F)\subseteq\HH(F).
\]
If $\delta_g=2$, then $B-\varrho P_0$ acts as a scalar on $\im P_g$ by item (3) of the
same theorem, and hence $BP_g$ is a multiple of $P_g$.
\end{proof}

\begin{proposition}\label{prop:separate}
Let $1\le g\le b$.
\begin{itemize}
\item[(1)] The rows of $P_g$ are the same up to a permutation of the entries.
\item[(2)] $|(P_g)_{ac}|<p_g$ for all $a\ne c$ in $\CC$, or equivalently, any two of the
vectors $P_g\mathbf{e}_a$ are linearly independent.
\item[(3)] If $\delta_g=2$ and $B$ is obtained by applying a real function to every
entry of $P_g$, then $BP_g=P_gB$ is a multiple of $P_g$.
\end{itemize}
\end{proposition}
\begin{proof}
(1) We show by induction on $k>1$ that the sum of the $k$-th powers of the entries in
a row of $P_g$ is independent of the row. When $k=1$, the claim is trivial as
$P_g\one=0$. Now assume that it is true for some $k$, and let $B$ be the matrix with
entries $B_{ac}=((P_g)_{ac})^k$. Then $B\in\HH(F)$, and by the induction hypothesis its
row sums are all equal. So we have $P_gB\in\HH(F)$ by Lemma~\ref{lem:rowsum}. According
to Lemma~\ref{lem:diagonal}, the diagonal entries
\[
 (P_gB)_{aa}=\sum_{c\in\CC}((P_g)_{ac})^{k+1}
\]
are all equal, this proves the claim. It is well known that $n$ real numbers are
determined up to a permutation by the sums of their $k$-th power with $k\ge1$, so (1)
follows.

(2) Consider the equivalence relation $P_g\mathbf{e}_a=P_g\mathbf{e}_c$ on $\CC$. By
item (2) of Proposition~\ref{prop:projection}, the matrix with entries
$\ind{P_g\mathbf{e}_a=P_g\mathbf{e}_c}=\ind{(P_g)_{ac}=p_g}$ is in $\HH(F)$, and its row
sums are all equal by (1). Therefore, all the classes have the same size, which is $1$
or $n$ by Proposition~\ref{prop:uniform}. If this size is $n$, then all the entries of
$P_g$ are equal to $p_g>0$. This is impossible as $P_g\one=0$. Hence the vectors
$P_g\mathbf{e}_a$ are distinct. In the same way, the classes of the equivalence relation
$P_g\mathbf{e}_a=\pm P_g\mathbf{e}_c$ all have size $1$ or all have size $n$. As each
class has at most two elements and $n\ge16$, the size can only be $1$. Again by item (1)
of Proposition~\ref{prop:projection}, we have $|(P_g)_{ac}|<p_g$ for all $a\ne c$, which
is equivalent to the second assertion as all the vectors $P_g\mathbf{e}_a$ have same norm.

(3) Direct consequence of Lemma~\ref{lem:rowsum}, since $B\in\HH(F)$ and its
row sums are all equal by (1).
\end{proof}

\section{Hiding colors}\label{sec:color}

In this section, we study the procedure of hiding a color and then apply it to the
matrix $M$ fixed in Section~\ref{sec:critical}. The main result is
Theorem~\ref{prop:preserve}, which says that by hiding suitable colors of $M$
consecutively we are able to obtain a matrix with fewer colors in which each row
contains all the remaining colors. We keep the notations of Section~\ref{sec:critical}
and recall that $M$ has $r$ rows, $s$ columns and $n=r+s-2$ colors with $9\le r\le s$,
see Proposition~\ref{prop:critical}.

\subsection{Hiding a color}\label{sec:hiding}

The procedure of hiding a color was introduced by Lam and Yiu for sums of squares,
see~\cite{LY87}, \cite[p.~443]{LY} and~\cite[Theorem~2.1]{Yiu87}, and the following
definition for intercalate matrices can be found in Gitler,
Reyes and Zaragoza Mart\'{\i}nez~\cite[p.~4]{GRZ}.

\begin{definition}
Let $L$ be an intercalate matrix of size $r'\times s'$. The \textit{frequency} of a
color is the number of the entries of $L$ which are equal to it. If $a$ is a color of
frequency $t$, then after a reordering of the rows and columns we may assume
$L_{11}=\cdots=L_{tt}=a$ and write
\begin{equation}\label{eq:hiding}
 L=\begin{pmatrix}U&V\\ W&\ast\end{pmatrix},
 \qquad H_a(L)=\begin{pmatrix}U&V&W^{\top}\end{pmatrix},
\end{equation}
where $U$ is the upper left $t\times t$ submatrix, and we say that $H_a(L)$ is obtained
from $L$ by \textit{hiding} the color $a$.
\end{definition}

In other words, $H_a(L)$ is obtained from $L$ by deleting the rows which do not contain
$a$ and then adding the columns of $W^\top$. The color $a$ still occurs in $H_a(L)$,
while the colors which occur only in the block $\ast$ do not, and the latter are said to
be \textit{lost}. The matrix $H_a(L)$ has size $t\times(r'+s'-t)$, and the sum of the
number of rows and the number of columns remain unchanged. Note that $U$ is symmetric,
since $L_{ii}=L_{ll}=a$ implies $L_{il}=L_{li}$ for all $i,l\le t$
by~\eqref{eq:intercalate}.

\begin{example}
Let $L$ be the matrix in Example~\ref{ex:nondyadic}. The color $1$ occurs in rows $1,3$
and columns $1,3$, and by hiding this color we obtain
\[
 H_1(L)=\begin{pmatrix}
  1&5&2&6&9&10&12\\
  5&1&6&2&11&4&8
 \end{pmatrix}.
\]
In this case, the colors $3$ and $7$ are lost.
\end{example}

The following lemma says that the conditions~\eqref{eq:intercalate} and~\eqref{eq:rect}
are preserved under this procedure.

\begin{lemma}\label{lem:hide}
Let $a$ be a color of frequency $t$ in an intercalate matrix $L$ as
in~\eqref{eq:hiding}.
\begin{itemize}
\item[(1)] The matrix $H_a(L)$ is intercalate, and for $i\le t$ the colors in its $i$-th
row are exactly those which occur in the $i$-th row or in the $i$-th column of $L$.
\item[(2)] If a real symmetric matrix $B$, whose index set contains all the colors of
$L$, satisfies
\begin{equation}\label{eq:rectangle}
 B_{L_{ij},L_{kl}}=B_{L_{il},L_{kj}}
 \qquad\text{for all }i,k\text{ and }j,l,
\end{equation}
then same equalities hold for $H_a(L)$.
\end{itemize}
\end{lemma}
\begin{proof}
(1) A proof of the first assertion can be found in~\cite[Theorem~2]{GRZ}. For the second
one, note that $i$-th row of $H_a(L)$ consists of the $i$-th row of $L$ and the
entries $L_{ki}$ with $k>t$, while $L_{ki}=L_{ik}$ for $k\le t$.

(2) Consider the $j$-th column of $(U\ V)$ and the column of $W^\top$ which comes from
the $k$-th row of $L$ with $k>t$. With~\eqref{eq:rectangle} and the symmetry of $U$, for
all $i,i'\le t$ we have
\[
 B_{L_{ij},L_{ki'}}=B_{L_{ii'},L_{kj}}
 =B_{L_{i'i},L_{kj}}=B_{L_{i'j},L_{ki}}.
\]
The other cases, namely two columns of $(U\ V)$ or two columns of $W^\top$, are clear
by~\eqref{eq:rectangle}.
\end{proof}

Next we show that the sum $R_P(L)+S_P(L)$ does not increase under this procedure.

\begin{lemma}\label{lem:monotone}
Suppose $P$ is an orthogonal projection on $\R^{\CC}$ and $a$ is a color of an
intercalate matrix $L$ with colors in $\CC$. Then
\[
 R_P(H_a(L))+S_P(H_a(L))\le R_P(L)+S_P(L).
\]
\end{lemma}
\begin{proof}
We may assume $L$ is as in~\eqref{eq:hiding}. Denote by $X\subseteq(\im P)^{s'}$ and
$Y\subseteq(\im P)^{r'}$ the row space and the column space of the matrix
$(P\mathbf{e}_{L_{ij}})$, whose rows and columns are written as $\mathbf{r}_i$ and
$\mathbf{c}_j$, respectively. Consider the linear map
\[
 \Phi\colon X\oplus Y\longrightarrow(\im P)^t,\qquad
 (\mathbf{x},\mathbf{y})\longmapsto(\mathbf{x}_i-\mathbf{y}_i)_{i=1}^{s'},
\]
where $\mathbf{x}_i$ and $\mathbf{y}_i$ are the $i$-th entries of $\mathbf{x}$ and
$\mathbf{y}$, respectively. The columns of the matrix $(P\mathbf{e}_{H_a(L)_{ij}})$ are
$\Phi(0,-\mathbf{c}_j)$ with $1\le j\le s'$ and $\Phi(\mathbf{r}_k,0)$ with $k>t$, hence
its column space is contained in $\im\Phi$. On the other hand, it is easy to see that
$(\mathbf{r}_i,\mathbf{c}_i)\in\ker\Phi$ for $i\le t$ as $U$ is symmetric, and after
deleting the first $t$ entries of $\mathbf{c}_i$ this pair becomes the $i$-th row of the
matrix $(P\mathbf{e}_{H_a(L)_{ij}})$. Therefore, the row space of this matrix is image
of a subspace of $\ker\Phi$ under a linear map, and by comparing the dimensions we
have
\[
 R_P(H_a(L))+S_P(H_a(L))\le\dim\ker\Phi+\dim\im\Phi
 =\dim X+\dim Y=R_P(L)+S_P(L).
\]
\end{proof}

In the following we hide several colors consecutively.

\begin{definition}
An intercalate matrix is called \textit{full} if each of its rows contains all of its
colors. We say that a matrix $L$ is \textit{obtained from $M$ by hiding colors} if there
are matrices $M=L_0,L_1,\ldots,L_k=L$ with $k\ge0$ such that each $L_{i+1}$ is obtained
from $L_i$ by hiding a color which does not occur in all the rows of $L_i$.
\end{definition}

Suppose $L$ is obtained from $M$ by hiding colors. If $L$ is not full, then we hide a
color which does not occur in all its rows to obtain a matrix with fewer rows, and
repeat the same procedure, which will terminate eventually and give a full matrix.

It is obvious that the colors of $L$ are in $\CC$ and the sum of the number of its rows
and the number of its columns is $r+s=n+2$. According to~\eqref{eq:rect} and
Lemma~\ref{lem:hide}, $L$ is intercalate and satisfies~\eqref{eq:rectangle} for all
$B\in\HH(F)$. Moreover, for any nonzero orthogonal projection $P\in\HH(F)$, by
Lemma~\ref{lem:monotone} we have
\begin{equation}\label{eq:chain}
 R_P(L)+S_P(L)\le R(PF)+S(PF)=\rk P+\delta(PF).
\end{equation}
For a row $i$ of $L$, by $D_i\subseteq\CC$ we denote the set of the colors which do not
occur in this row. By~\eqref{eq:oneline} and item (3) of
Proposition~\ref{lem:principal}, we have
\[
 S_P(L)\ge\rk P[D_i^c]=\rk P-\dim(\im P\cap\R^{D_i}),
\]
and together with~\eqref{eq:chain} this implies that
\begin{equation}\label{eq:missing}
 R_P(L)\le\delta(PF)+\dim(\im P\cap\R^{D_i}).
\end{equation}

If $L$ is full, let $t$ denote the number of its rows, $A$ the set of its colors and
$D=\CC\setminus A$ the set of the lost colors. Each row of $L$ contains every color of
$A$ once, therefore $L$ has $|A|$ columns and $t+|A|=n+2$, or equivalently
\begin{equation}\label{eq:lost}
 |A|=n+2-t\qquad\text{and}\qquad|D|=t-2.
\end{equation}

\subsection{Full matrices}\label{sec:full}

In this subsection, let $L$ be a full matrix obtained from $M$ by hiding colors, and let
$t$, $A$ and $D$ be as above. We proceed to further investigation of the rank $R_P(L)$
with a help of the characters of a group acting on $A$.

If we index the columns of $L$ by the colors in its first row, then each row can be
viewed as a permutation $u$ of $A$ such that the entry in column $x$ is $u(x)$, and the
first row is the identity. Let $u$ and $v$ be two distinct rows, and let $x=uv^{-1}(y)$
for an arbitrary $y\in A$. In the columns $v^{-1}(y)$ and $v^{-1}(x)$, the rows $u$ and
$v$ have the entries
\[
 \begin{pmatrix}
  x&y\\
  y&x
 \end{pmatrix},
\]
where the upper right entry is $y$ by~\eqref{eq:intercalate}. It follows that
$uv^{-1}(x)=y$, and thus $(uv^{-1})^2=1$. In particular, $u^2=1$ for every row $u$, and
consequently $(uv)^2=(uv^{-1})^2=1$, that is, $uv=vu$ for any two rows.

Let $T$ denote the set of these $t$ permutations and $G$ the group generated by $T$,
which is an elementary abelian $2$-group. We write $G$ additively, so the first row of
$L$ is $0\in T$. Let $\Omega$ be an orbit of $G$ on $A$ and we take an arbitrary element
of $\Omega$ as the origin, also denoted by $0$, and identify $\Omega$ with the quotient
of
$G$ by the stabilizer of the origin via the map $u\mapsto u(0)$. In this way $\Omega$
becomes an elementary abelian $2$-group on which $G$ acts by translations, and
$q=|\Omega|$ is a power of two. The elements $u(0)$ with $u\in T$ are the entries in one
column of $L$, hence they are distinct and thus $q\ge t$.

By a \textit{character} of an elementary abelian $2$-group we mean a homomorphism from
the group to $\{1,-1\}$. Each character $\chi$ of $\Omega$ can be viewed as character of
$G$ by setting $\chi(u)=\chi(u(0))$ for $u\in G$. The characters of $G$ obtained through
this way are just those which are trivial on the stabilizer of the origin, and they are
said to \textit{factor through} $\Omega$. Note that $\chi(u(x))=\chi(u)\chi(x)$ for all
$u\in G$ and $x\in\Omega$. It is well known that the $q$ vectors
\[
 \mathbf{e}_{\Omega,\chi}
 =\frac{1}{\sqrt q}\big(\chi(x)\big)_{x\in\Omega}\in\R^\Omega,
\]
where $\chi$ runs over the characters of $\Omega$, constitute an orthonormal basis of
$\R^\Omega$.

Now let $P\in\HH(F)$ be a nonzero orthogonal projection. By
applying~\eqref{eq:rectangle} to the rows $0$ and $u\in T$, the equality
$P_{x,u(y)}=P_{u(x),y}$ holds for all $x,y\in A$. Since $u(u(y))=y$ and $T$ generates
$G$, it
follows that
\begin{equation}\label{eq:invariant}
 P_{u(x),u(y)}=P_{xy}\qquad(x,y\in A,\ u\in G).
\end{equation}
In particular, $P_{xy}=P_{0,x+y}$ for $x,y\in\Omega$. With this it is direct to verify
that $\mathbf{e}_{\Omega,\chi}$ is an eigenvector of $P[\Omega]$, and we denote the
corresponding eigenvalue by $w=w_P(\Omega,\chi)$. As $P$ is an orthogonal projection and
$w\mathbf{e}_{\Omega,\chi}$ is the component of $P\mathbf{e}_{\Omega,\chi}$ in
$\R^\Omega$, we have
\begin{equation}\label{eq:weightdef}
 \begin{aligned}
 w&=\ip{P\mathbf{e}_{\Omega,\chi}}{\mathbf{e}_{\Omega,\chi}}
   =\|P\mathbf{e}_{\Omega,\chi}\|^2,\\
 \|P\mathbf{e}_{\Omega,\chi}-w\mathbf{e}_{\Omega,\chi}\|^2&=w-w^2.
 \end{aligned}
\end{equation}
This implies that $0\le w\le1$, and that
$P\mathbf{e}_{\Omega,\chi}=w\mathbf{e}_{\Omega,\chi}$ when $w$ is zero or one.

For each character $\chi$ of $G$, let $\mathbf{v}_\chi=(\chi(u))_{u\in T}\in\R^T$, which
determines $\chi$ uniquely as $T$ generates $G$. Under the orthonormal basis consisting
of the eigenvectors $\mathbf{e}_{\Omega,\chi}$ of $P[\Omega]$, by direct computation one
has
\begin{equation}\label{eq:columnGram}
 \big(P_{u(x),v(x)}\big)_{u,v\in T}
 =\frac{1}{q}\sum_\chi w_P(\Omega,\chi)
                         \mathbf{v}_\chi\mathbf{v}_\chi
\end{equation}
for any $x\in\Omega$, where the sum is taken over the characters $\chi$ of $\Omega$. The
left hand side is the Gram matrix of the vectors $P\mathbf{e}_{u(x)}$ with $u\in T$,
hence
\begin{equation}\label{eq:columnnorm}
 \Big\|\sum_{u\in T}c_uP\mathbf{e}_{u(x)}\Big\|^2
 =\frac1q\sum_\chi w_P(\Omega,\chi)
                    \ip{\mathbf{c}}{\mathbf{v}_\chi}^{2}
\end{equation}
for all $\mathbf{c}=(c_u)_{u\in T}\in\R^T$. In view of this formula, we define
\[
 X_P=\Span\{\mathbf{v}_\chi:w_P(\Omega,\chi)>0
                       \text{ for some orbit }\Omega\}\subseteq\R^T
 \quad\text{and}\quad
 \Lambda_P=\im P\cap\R^D.
\]
Here and below, the notation $w_P(\Omega,\chi)$ is used only when $\chi$ factors through
$\Omega$. The dimensions of $X_P$ and $\Lambda_P$ is related to the rank $R_P(L)$ as
follows.

\begin{lemma}\label{lem:terminal}
Suppose $P\in\HH(F)$ is a nonzero orthogonal projection, and denote $p=\rk(P)/n$ and
$\ell_P=\dim\Lambda_P$. Then
\begin{itemize}
\item[(1)] $R_P(L)=\dim X_P\ge tp$ and $\ell_P\le|D|p$,
\item[(2)] $R_P(L)\le\ell_P+\delta(PF)$.
\end{itemize}
\end{lemma}
\begin{proof}
(1) The entries in column $x$ of the matrix $(P\mathbf{e}_{L_{ij}})$ are the vectors
$P\mathbf{e}_{u(x)}$ with $u\in T$. As all the terms in the right hand side
of~\eqref{eq:columnnorm} are nonnegative, the linear combination of the rows with
coefficients $c_u$ is zero if and only if the vector $\mathbf{c}=(c_u)_{u\in T}\in\R^T$
is orthogonal to $X_P$. Therefore $R_P(L)=\dim X_P$, and $R_P(L)\ge tp$
by~\eqref{eq:oneline} and item (1) of Proposition~\ref{prop:projection} as each column
of $L$ has $t$ distinct colors. Due to
Proposition~\ref{lem:principal}, all the eigenvalues of $P[D]$ are nonnegative and
$\ell_P$ is the multiplicity of the eigenvalue one, so $\ell_P\le\tr P[D]=|D|p$.

(2) This is just~\eqref{eq:missing}, where $D_i=D$ for each row $i$ of $L$.
\end{proof}

For the projections $P_g$ with $g>0$, we can say more about this rank.

\begin{lemma}\label{lem:signrank}
For any $1\le g\le b$ and each orbit $\Omega$, we have
\[
 \dim\Span\{\mathbf{v}_\chi:w_{P_g}(\Omega,\chi)>0\}
 \ge1+\ceil{\log_2 t}.
\]
In particular, $R_{P_g}(L)\ge1+\ceil{\log_2 t}$.
\end{lemma}
\begin{proof}
Consider the matrix whose columns are the vectors $\mathbf{v}_\chi$ with
$w_{P_g}(\Omega,\chi)>0$, and let $d$ be its rank. We have $d>0$ as the sum of the
eigenvalues of $P_g[\Omega]$ is $qp_g>0$. We claim the $t$ rows of this matrix are
distinct up to sign. Otherwise, there are distinct $u,v\in T$ and $\varepsilon=\pm1$
such that $\chi(u)=\varepsilon\chi(v)$ whenever $w_{P_g}(\Omega,\chi)>0$, and it follows
from~\eqref{eq:columnnorm} that $P_g\mathbf{e}_{u(x)}=\varepsilon P_g\mathbf{e}_{v(x)}$
for all $x\in\Omega$. This is impossible by item (2) of Proposition~\ref{prop:separate}
since $u(x)\ne v(x)$.

Now take $d$ linearly independent columns of this matrix, then each row is completely
determined by its entries $\pm1$ in these columns, and we have $t\le2^{d-1}$ by the
claim. This proves the first assertion, and the second one is a direct consequence of
item (2) of Lemma~\ref{lem:terminal}.
\end{proof}

\subsection{A full matrix with fewer colors}\label{sec:preserve}

The aim of this subsection is to show that some colors of $M$ will be lost if we hide
suitable colors. If $L$ is a full matrix obtained from $M$ by hiding colors and no color
is lost, then $t=2$ and $D=\varnothing$ by~\eqref{eq:lost}, and by
Lemmas~\ref{lem:terminal} and~\ref{lem:signrank} we have
\begin{equation}\label{eq:nolost}
 2\le R_{P_g}(L)\le\delta_g\le2\qquad(1\le g\le n).
\end{equation}
So in this situation $\delta_g=2$ for all $g>0$, and we first study the projections
$P_g$ with $\delta_g=2$.

For the convenience of later computations, we write $Q=P_g$ and $p=p_g$ for an index
$g>0$ with $\delta_g=2$. For
a nonzero real number $\gamma$, let $B$ be one of the two matrices with entries
\begin{equation}\label{eq:test}
 B_{ac}=\ind{Q_{ac}=\gamma}
 \qquad\text{or}\qquad
 B_{ac}=\frac{Q_{ac}}{\gamma}\ind{|Q_{ac}|=|\gamma|},
\end{equation}
which are called the first and the second matrix associated to $\gamma$, respectively.
The latter will be applied only in Section~\ref{sec:shared}. If $B\ne0$, then by items
(1) and (3) of Proposition~\ref{prop:separate} each row of $B$ has the same number $d>0$
of nonzero entries, and $BQ$ is a multiple of $Q$. Note that $B_{ac}Q_{ca}=\gamma$
whenever $B_{ac}\ne0$. By comparing the diagonal entries of $BQ$ and $Q$, we obtain
\begin{equation}\label{eq:scalar}
 BQ=\mu Q,\qquad \mu=\frac{d\gamma}{p}.
\end{equation}

For later applications, we need following fact about the sign of $\gamma$.

\begin{lemma}\label{lem:test}
Keep the above notations. Let $B\ne0$ be one of the matrices in~\eqref{eq:test} with
$|\gamma|<p$, let $S$ be a nonempty subset of $\CC$, and let $\bar d$ be the average
number of nonzero entries in a row of $B[S]$. Assume that $Q[S]$ has the eigenvalue one
and at least one eigenvalue in $(0,1)$, and that there exists an orthonormal basis of
$\R^S$ consisting of eigenvectors of $Q[S]$ such that $\mathbf{u}^\top
B[S]\mathbf{u}=\bar d$ for every basis vector $\mathbf{u}$ with eigenvalue in $(0,1)$.
Then $\gamma<0$.
\end{lemma}
\begin{proof}
Let $k>0$ be the multiplicity of the eigenvalue one. According to item (1) of
Proposition~\ref{lem:principal}, all the eigenvalues of $Q[S]$ are in $[0,1]$, so the
sum of those in $(0,1)$ is $\tr P[S]-k=|S|p-k>0$. If $\mathbf{y}\in\R^S$ is a basis
vector with eigenvalue one, then $Q\mathbf{y}=\mathbf{y}$ by item (2) of the same
proposition, hence $B\mathbf{y}=BQ\mathbf{y}=\mu Q\mathbf{y}=\mu\mathbf{y}$
by~\eqref{eq:scalar}, and thus $\mathbf{y}^\top B[S]\mathbf{y}=\mu$.

Now consider the trace of $B[S]Q[S]$, on the one hand we get $|S|\bar d\gamma$ as
$B_{ac}Q_{ca}=\gamma$ for each nonzero entry $B_{ac}$ of $B[S]$. On the other hand,
under the given basis this trace is the sum of $\lambda\,\mathbf{u}^\top
B[S]\mathbf{u}$ over all the basis vectors $\mathbf{u}$, where $\lambda$ is the
eigenvalue of $\mathbf{u}$. Thus we have
\begin{equation}\label{eq:testtrace}
 |S|\bar d\gamma=\mu k+\bar d(|S|p-k).
\end{equation}
If $\gamma>0$, then $\mu>0$, and so $\bar d>0$ by~\eqref{eq:testtrace}. Note that
$\mu\ge\bar d\gamma/p$ as $\bar d\le d$. Again by~\eqref{eq:testtrace}, we have
\[
 \bar d\,\frac{\gamma}{p}(|S|p-k)
 =|S|\bar d\gamma-\frac{\bar d\gamma}{p}k
 \ge\bar d(|S|p-k).
\]
This forces $\gamma\ge p$, which contradicts with the assumption $|\gamma|<p$.
\end{proof}

Next we consider the case when every full matrix obtained from $M$ by hiding colors has
$n$ colors. Apparently $M$ itself is not full as it has only $s<n$ columns.

\begin{lemma}\label{lem:frequency}
Suppose every full matrix obtained from $M$ by hiding colors has $n$ colors. Among the
matrices which are obtained from $M$ by hiding colors and are not full, take $L$ such
that the number $r'$ of its rows is as small as possible, and let $S\subseteq\CC$ be the
set of the colors which do not occur in all the rows of $L$. Then $|S|=r'\ge3$.
Moreover, each color in $S$ occurs in exactly two rows of $L$, and each row of $L$
contains all the colors in $S^c$ and exactly two colors in $S$.
\end{lemma}
\begin{proof}
By hiding more colors of $L$ we obtain a full matrix, which has $n$ colors by
assumption. As a lost color can not occur again, $L$ also has $n$ colors. For any $a\in
S$, the matrix $H_a(L)$ is full by the choice of $L$, so it has $n$ colors and hence two
rows by~\eqref{eq:lost}, i.e., the frequency of $a$ is two. Such color $a$ exists as $L$
is not full, and $r'\ge3$ since it does not occur in all the rows of $L$.

By simple counting of the entries in the $n+2-r'$ columns of $L$, we get
\[
 r'(n+2-r')=2|S|+r'(n-S),
\]
and thus $|S|=r'$ as $r'>2$. Therefore, each row of $L$ contains all the $n-r'$ colors
in $S^c$, and its other two colors are in $S$.
\end{proof}

For this matrix $L$, the lower bound in~\eqref{eq:nolost} can be improved as follows.

\begin{lemma}\label{lem:ranksum}
Keep the assumption and the notations of Lemma~\ref{lem:frequency}. Then for all $g>0$
and each row $i$ of $L$ we have
\begin{equation}\label{eq:ranksum}
 3\le R_{P_g}(L)\le2+\dim(\im P_g\cap\R^{D_i}),
\end{equation}
where $D_i\subseteq S$ is the set of the colors which do not occur in row $i$.
\end{lemma}
\begin{proof}
The second inequality follows by~\eqref{eq:missing}, where $\delta_g=2$ by the
assumption and~\eqref{eq:nolost}.

For the first one, assume to the contrary that $R_{P_g}(L)<3$ for some $g>0$. Since $L$
has $n+2-r'\ge s>4$ columns and each row contains only two colors in $S$, there is a
column whose second and third entries $y,z$ are not in $S$. If $x$ is its first entry,
then $x,y,z$ all occur in the first row as $y,z\in S^c$, and by~\eqref{eq:intercalate}
the entries of the corresponding three columns in the first three rows are
\[
 \begin{pmatrix}
  x&y&z\\
  y&x&w\\
  z&w&x
 \end{pmatrix}
\]
for some color $w$. According to item (2) of Proposition~\ref{prop:separate}, any two of
the vectors $P_g\mathbf{e}_x$, $P_g\mathbf{e}_y$ and $P_g\mathbf{e}_z$ are linearly
independent, hence so are the first two rows of the matrix $(P_g\mathbf{e}_{L_{ij}})$.
As $R_{P_g}(L)<3$, the third row is a linear combination of them with some coefficients
$c_1,c_2\in\R$, and by comparing the entries in these three columns we have
\[
 \begin{aligned}
 P_g\mathbf{e}_z&=c_1P_g\mathbf{e}_x+c_2P_g\mathbf{e}_y,\qquad
 P_g\mathbf{e}_w=c_1P_g\mathbf{e}_y+c_2P_g\mathbf{e}_x,\\
 P_g\mathbf{e}_x&=c_1P_g\mathbf{e}_z+c_2P_g\mathbf{e}_w
 =(c_1^2+c_2^2)P_g\mathbf{e}_x+2c_1c_2P_g\mathbf{e}_y.
 \end{aligned}
\]
It follows that $c_1c_2=0$ and $P_g\mathbf{e}_z$ is a multiple of $P_g\mathbf{e}_x$ or
of $P_g\mathbf{e}_y$, which is a desired contradiction.
\end{proof}

We also need the simple fact that, any two rows $i$ and $l$ of an intercalate matrix $N$
have an even number of common colors. Indeed, if $N_{ij}=N_{lj'}$, then $N_{ij'}=N_{lj}$
by~\eqref{eq:intercalate}, so the common colors occur in pairs.

\begin{lemma}\label{lem:twocolumns}
With the assumption and the notations of Lemma~\ref{lem:frequency}, the first two
columns of $L$ both consist of the colors in $S$ after a reordering of the columns.
\end{lemma}
\begin{proof}
Firstly we show that $r'\ge4$. By Lemma~\ref{lem:ranksum}, for each row $i$ of $L$ there
is a vector in $\im P_1\cap\R^{D_i}$, which has at least two nonzero coordinates
since $P_1\one=0$. Hence $r'-2=|D_i|\ge2$, i.e., $r'\ge4$.

Next we show that $r'$ is even. By assumption and~\eqref{eq:lost}, there is a full
matrix with $n$ colors and two rows, and thus $n$ is even by the above fact. Note that
any two rows of $L$ have all the $n-r'$ colors in $S^c$ in common, hence again by the
above fact, the number of their common colors in $S$, which is at most two, has the same
parity as $r'$. If $r'$ were odd, then this number would always be one. Each color in
$S$ occurs in two rows, so we would have $\binom{r'}{2}=r'$, which contradicts $r'\ge4$.

Therefore, any two rows of $L$ have either zero or two common colors in $S$, and the
rows are divided into pairs such that the two rows in each pair contain the same two
colors in $S$. Let $a,c\in S$ be two colors which occur in different pairs of rows. By
the choice of $L$, the matrix $H_a(L)$ is full and has $n$ colors, hence $c$ occurs in
both of its rows. However, $c$ does not occur in the two rows of $L$ which contain $a$,
so it must occur in the both columns of $L$ which contain $a$ by item (1) of
Lemma~\ref{lem:hide}. Since there are at least two pairs of rows, all the colors in $S$
occur in the same two columns, which contain no other colors as $|S|=r'$.
\end{proof}

With this, now we are able to determine the eigenvalues of $P_g[S]$ in $(0,1)$ for some
$g>0$.

\begin{lemma}\label{lem:onevalue}
Keep the assumption and the notations of Lemma~\ref{lem:frequency}. Then there exists an
index $g>0$ such that $P_g[S]$ has the eigenvalue one and exactly one eigenvalue in
$(0,1)$, counted with multiplicities. Moreover, the vector $\one_S=\sum_{a\in
S}\mathbf{e}_a$ is an eigenvector of $P_g[S]$ for the latter eigenvalue.
\end{lemma}
\begin{proof}
Thanks to Lemma~\ref{lem:twocolumns}, there is no harm to assume that the first two
columns of $L$
both consist of the colors in $S$, and we index each row of $L$ by its first entry. The
vector $\one_S$ is not a multiple of $\one$ as $|S|=r'<n$, so
by~\eqref{eq:decomposition} there is an index $g>0$ such that $Q\one_S\ne0$, where
$Q=P_g$. By applying~\eqref{eq:rectangle} to the rows $x,x'\in S$ and the columns $1,j$
of $L$, we get $Q_{x,L_{x'j}}=Q_{x',L_{xj}}$. According to Lemma~\ref{lem:frequency},
the entries of each row in the columns $j>2$ are just the colors in $S^c$, and by taking
the sum over all $j>2$ we have
\[
 \sum_{y\in S^c}Q_{xy}=\sum_{y\in S^c}Q_{x'y}\qquad(x,y\in S).
\]
As $Q\one=0$, the row sums of $Q[S]$ are all equal, that is, $\one_S$ is an eigenvector
of $Q[S]$ with some eigenvalue $\beta$. Moreover, $0<\beta<1$ since
\[
 0<r'\beta=\one_S^\top Q\one_S=\|Q\one_S\|^2<\|\one_S\|^2=r',
\]
where the last inequality follows from $\im Q\subseteq\one^\perp$ and
$\ip{\one_S}{\one}\ne0$.

Let $k=\dim(\im Q\cap\R^S)$, which is the multiplicity of the eigenvalue one of $Q[S]$
by item (2) of Proposition~\ref{lem:principal}. It remains to prove that $k\ge1$ and
$\rk Q[S]=k+1$, as all the eigenvalues of $Q[S]$ are in $[0,1]$. Obviously $D_x\subseteq
S\setminus\{x\}$ for any $x\in S$, and so $k\ge1$ by~\eqref{eq:ranksum}. Take a nonzero
vector $\mathbf{z}\in\im Q\cap\R^S$ and some $x\in S$ with $z_x\ne0$, then $\im
Q\cap\R^{D_x}$ is a proper subspace of $\im Q\cap\R^S$ as it does not contain
$\mathbf{z}$. Since the first column of $L$ consists of the colors in $S$, it follows
from~\eqref{eq:oneline} and~\eqref{eq:ranksum} that
\[
 k+1\le\rk Q[S]\le R_Q(L)\le2+(k-1)=k+1,
\]
where the first inequality is due to $0<\beta<1$. This forces $\rk Q[S]=k+1$, and the
proof is completed.
\end{proof}

Now we are ready to prove the main result of this section.

\begin{theorem}\label{prop:preserve}
There exists a full matrix obtained from $M$ by hiding colors which has less than $n$
colors.
\end{theorem}
\begin{proof}
Assume the contrary, that is, every full matrix obtained from $M$ by hiding colors has
$n$ colors. Let $L$ and $S$ be as Lemma~\ref{lem:frequency} and $g$ as in
Lemma~\ref{lem:onevalue}, and write $Q=P_g$ and $p=p_g$. Then $\delta_g=2$
by~\eqref{eq:nolost}.

As $b\ge2$, there is another index $h\ne g$ with $1\le h\le b$. The diagonal entries of
the matrix $p_hJ-P_h$ are zeros, while the others are positive by item (2) of
Proposition~\ref{prop:separate}. Since $Q(p_hJ-P_h)=0$, for any color $a$ we have
\[
 \sum_{c\ne a}Q_{ac}\big(p_h-(P_h)_{ac}\big)=0,
\]
where the entries $Q_{ac}$ with $c\ne a$ are not all zero since $Q\one=0$ and
$Q_{aa}=p>0$. Therefore, there must be some $c\ne a$ such that $\gamma=Q_{ac}>0$, and
$\gamma<p$ again by item (2) of Proposition~\ref{prop:separate}. Let $B$ be the first
matrix in~\eqref{eq:test}.

According to Lemma~\ref{lem:onevalue}, any orthonormal basis of $\R^S$ consisting of
eigenvectors of $Q[S]$ contains only one vector with eigenvalue in $(0,1)$, namely
$\mathbf{u}=\one_S/\sqrt{|S|}$ up to sign. By direct calculation we have
\[
 \mathbf{u}^\top B[S]\mathbf{u}
 =\frac{1}{|S|}\sum_{x,y\in S}B_{xy}=\bar d,
\]
where $\bar d$ is as in Lemma~\ref{lem:test}. Hence $\gamma<0$ by the same lemma. This
is absurd as $\gamma$ is positive.
\end{proof}

\section{Proof of Yuzvinsky's conjecture}\label{sec:shared}

The aim of this section is to complete the proof of Theorem~\ref{thm:main}. By
Theorem~\ref{prop:preserve}, there exists a full matrix $L$ obtained from $M$ by hiding
colors which has less than $n$ colors. We fix this matrix in the following of this section
and keep the notations of Subsection~\ref{sec:full}. The crux is to compare the
dimensions of the spaces $X_P$ and $\Lambda_P$ for the projections $P=P_g$
in~\eqref{eq:decomposition}. It turns out that each vector $\mathbf{v}_\chi$ which
corresponds to an eigenvalue of some $P_g[\Omega]$ in $(0,1)$ is contained in at least
two of the spaces $X_P$, and by counting such vectors we will come up with a
contradiction.

\subsection{An inequality between dimensions}

Recall that $A$ is the set of colors of $L$ and $D=\CC\setminus A$ is the set of lost
colors, while the $t$ rows of $L$ form the set $T$ of permutations of $A$ and generate the
elementary abelian $2$-group $G$. By $m$ we denote the number of lost colors, which is
equal to $t-2$ by~\eqref{eq:lost} and positive by the choice of $L$. For $0\le g\le b$,
let $X_g\subseteq\R^T$ and $\Lambda_g=\im P_g\cap\R^D$ be the spaces $X_P$ and
$\Lambda_P$ with $P=P_g$, and let $k_g$ and $\ell_g$ be their dimensions, respectively.
According to Lemma~\ref{lem:terminal}, we have
\begin{equation}\label{eq:kell}
 k_g\le\ell_g+\delta_g\qquad(0\le g\le b),
\end{equation}
where $\delta_g$ is either one or two.

First we consider the vectors which are contained in at least two of the spaces $X_g$. A
character $\chi$ of $G$ may factor through several orbits, but the vector
$\mathbf{v}_\chi=(\chi(u))_{u\in T}$ is independent from the choice of the orbit, and
$\mathbf{v}_\chi\ne\mathbf{v}_\psi$ whenever $\chi\ne\psi$. When $\chi$ factors through an
orbit $\Omega$, by~\eqref{eq:decomposition} and~\eqref{eq:weightdef} we have
\begin{equation}\label{eq:sumone}
 \sum_{g=0}^b w_{P_g}(\Omega,\chi)
 =\sum_{g=0}^b\|P_g\mathbf{e}_{\Omega,\chi}\|^2
 =\|\mathbf{e}_{\Omega,\chi}\|^2=1.
\end{equation}
For $0\le g\le b$, define
\[
 V_g=\Span\{\mathbf{v}_\chi:
  0<w_{P_g}(\Omega,\chi)<1\text{ for some orbit }\Omega\}\subseteq X_g,
 \qquad \rho_g=\dim V_g,
\]
and let $\mathcal{I}=\{g:\rho_g>0\}$. Note that the nonnegative numbers
$w_{P_g}(\Omega,\chi)$ in~\eqref{eq:sumone} sum up to one. If
$0<w_{P_g}(\Omega,\chi)<1$, then there must be some $h\ne g$ such that
$0<w_{P_h}(\Omega,\chi)<1$. Hence each vector $\mathbf{v}_\chi$ in the definition of
$V_g$ is also contained in $V_h$ for some $h\ne g$. Since $P_0=J/n$, for the trivial
character $1$ and any orbit $\Omega$ we have
$0<w_{P_0}(\Omega,1)=|\Omega|/n\le|A|/n<1$, and therefore $0\in\mathcal{I}$.

For later applications, we also need the following.

\begin{lemma}\label{lem:count}
For any $g\in\mathcal{I}$, there are at most $2^{\rho_g-1}$ characters $\chi$ of $G$
such that $\mathbf{v}_\chi\in V_g$.
\end{lemma}
\begin{proof}
The vectors in $V_g$ are uniquely determined by $\rho_g$ suitable coordinates, and we
may assume that the coordinate at $0\in T$ is one of them since it is not identically
zero on $V_g$. Let $\mathbf{v}_\chi\in V_g$, then this coordinate of $\mathbf{v}_\chi$
is one, while the other $\rho_g-1$ coordinates can only be $\pm1$. Therefore, there are
at
most $2^{\rho_g-1}$ such characters.
\end{proof}

Next we consider the space $\R^D$, in which the subspaces $\Lambda_g$ are obviously
mutually orthogonal. The orthogonal complement of $\bigoplus_{g=0}^b\Lambda_g$ in $\R^D$
is denoted as $Y$, and it can be decomposed according to the characters of $G$ as
follows. For each character $\chi$ of $G$, let $U_\chi$ be the subspace of $\R^A$ spanned
by the vectors $\mathbf{e}_{\Omega,\chi}$, where $\Omega$ runs over the orbits through
which $\chi$ factors. Clearly $\R^A$ is orthogonal direct sum of the spaces $U_\chi$,
and each $u\in G$ acts on $U_\chi$ as the scalar $\chi(u)$. Due
to~\eqref{eq:invariant}, each $P_g[A]$ commutes with the permutations in $G$, and hence
$P_g[A]U_\chi\subseteq U_\chi$. Define
\[
 Y_\chi=\sum_{g=0}^b P_g[D,A]U_\chi\subseteq\R^D.
\]
The following are some useful facts about these spaces.

\begin{proposition}\label{lem:lost}
Let $0\le g\le b$.
\begin{itemize}
\item[(1)] The spaces $Y_\chi$ are mutually orthogonal and their sum is $Y$.
\item[(2)] $P_g[D]Y_\chi\subseteq P_g[D,A]U_\chi\subseteq Y_\chi$ for each character
$\chi$ of $G$.
\item[(3)] $P_g[D]Y\subseteq Y$. Moreover, all the eigenvalues of $P_g[D]$ on $Y$ are in
$[0,1)$, and its trace on $Y$ is $mp_g-\ell_g$.
\item[(4)] $mp_g=\ell_g$ if and only if $P_g[D,A]=0$.
\end{itemize}
\end{proposition}
\begin{proof}
(1) Let $\chi\ne\psi$ be two characters of $G$. For all $\mathbf{x}\in U_\chi$,
$\mathbf{y}\in U_\psi$ and $0\le g,h\le b$, we have
\[
 \ip{P_g[D,A]\mathbf{x}}{P_h[D,A]\mathbf{y}}
 =\ip{P_g\mathbf{x}}{P_h\mathbf{y}}
  -\ip{P_g[A]\mathbf{x}}{P_h[A]\mathbf{y}},
\]
where the last term is zero since $P_g[A]\mathbf{x}\in U_\chi$ and $P_g[A]\mathbf{y}\in
U_\psi$. The first term on the right hand side is zero clearly if $g\ne h$, and it is
$\ip{\mathbf{x}}{P_g[A]\mathbf{y}}=0$ if $g=h$. Hence $Y_\chi$ and $Y_\psi$ are
orthogonal.

It remains to prove that $Y$ is the sum of the spaces $Y_\chi$, i.e.,
$Y=\sum_gP_g[D,A]\R^A$. A vector $\mathbf{z}\in\R^D$ is orthogonal to this sum if and
only if $P_g[A,D]\mathbf{z}=0$ for all $g$, that is, $P_g\mathbf{z}\in\Lambda_g$ for all
$g$, or equivalently $\mathbf{z}\in\bigoplus_g\Lambda_g$. This says exactly that the sum
is $Y$.

(2) The second inclusion is clear by definition. For the first one, note that
$P_h[A]\mathbf{x}\in U_\chi$ for all $\mathbf{x}\in U_\chi$ and $0\le h\le b$, hence \[
P_gP_h[D,A]\mathbf{x}=P_gP_h\mathbf{x}-P_gP_h[A]\mathbf{x}\in P_gU_\chi.
\]
Taking the components in $\R^D$, then we obtain $P_g[D]P_h[D,A]\mathbf{x}\in
P_g[D,A]U_\chi$.

(3) The first statement is a direct consequence of (1) and (2). By
Proposition~\ref{lem:principal}, the eigenvalues of $P_g[D]$ are in $[0,1]$, and the
eigenspace with respect to the eigenvalue one is $\Lambda_g$, which is orthogonal to
$Y$. Therefore the eigenvalues on $Y$ are in $[0,1)$, and the trace on $Y$ is $\tr
P_g[D]-\ell_g=mp_g-\ell_g$ since $P_g[D]$ is zero on $\Lambda_h$.

(4) Thanks to (3), $mp_g=\ell_g$ if and only if the eigenvalues of $P_g[D]$ on $Y$ are
all zero. This is equivalent to saying that each eigenvalue of $P_g[D]$ is zero or one,
i.e., $P_g[D]^2=P_g[D]$. By comparing the blocks on $D$ of the both sides of $P_g^2=P_g$,
one has
\[
 P_g[D]-P_g[D]^2=P_g[D,A]P_g[D,A]^\top,
\]
which is zero if and only if $P_g[D,A]=0$.
\end{proof}

In order to relate the spaces $Y_\chi$ to the spaces $V_g$, we define
\[
 V_D=\Span\{\mathbf{v}_\chi:Y_\chi\ne0\}\subseteq\R^T,
 \qquad \sigma_g=\dim(V_g\cap V_D).
\]
Note that
\begin{equation}\label{eq:VD}
 \mathbf{v}_\chi\in V_g\cap V_D\qquad\text{if }P_g[D,A]U_\chi\ne0.
\end{equation}
Indeed, in this case $Y_\chi\ne0$, and there exists an orbit $\Omega$ such that
$P_g\mathbf{e}_{\Omega,\chi}$ has a nonzero coordinate in $D$. This vector is neither
zero nor $\mathbf{e}_{\Omega,\chi}$, that is, $0<w_{P_g}(\Omega,\chi)<1$
by~\eqref{eq:weightdef}. Therefore, $V_D\subseteq\sum_{g\in\mathcal{I}}V_g$
by~\eqref{eq:VD}, and $\sigma_g\ge1$ if $P_g[D,A]\ne0$ since the spaces $U_\chi$ span
$\R^A$.

The following inequality plays an important role in the proof of Theorem~\ref{thm:main}.

\begin{lemma}\label{lem:repeat}
With the above notations, we have
\begin{equation}\label{eq:repeat}
 \sum_{g\in\mathcal{I}}\left(\delta_g-\frac{\rho_g+\sigma_g}{2}\right)
 >\dim Y-\dim V_D.
\end{equation}
\end{lemma}
\begin{proof}
Let $P=\sum_{g\in\mathcal{I}}P_g$ and $p=\rk(P)/n$. It is clear that $P$ is a nonzero
orthogonal projection in $\HH(F)$, and that $X_P=\sum_{g\in\mathcal{I}}X_g$ as each
$w_P(\Omega,\chi)$ is the sum of the nonnegative numbers $w_{P_g}(\Omega,\chi)$ with
$g\in\mathcal{I}$. Suppose $g\notin\mathcal{I}$, then $\sigma_g=0$, which implies that
$P_g[D,A]=0$ and $mp_g=\ell_g$ by item (4) of Proposition~\ref{lem:lost}. Since
$\sum_{g=0}^bp_g=1$ and $\dim Y=m-\sum_{g=0}^m\ell_g$, it follows by item (1) of
Lemma~\ref{lem:terminal} that
\begin{equation}\label{eq:lower}
 \dim\sum_{g\in\mathcal{I}}X_g\ge tp>mp
 =m-\sum_{g\notin\mathcal{I}}\ell_g=\dim Y+\sum_{g\in\mathcal{I}}\ell_g.
\end{equation}

Now take a basis of $V_D$ and extend it to a basis of $\sum_{g\in\mathcal{I}}V_g$ by
adding some of the vectors $\mathbf{v}_\chi$ in the definition of the spaces $V_g$. Note
that every added vector is contained in at least two of these spaces. On the other hand,
for each $g\in\mathcal{I}$ the added vectors in $V_g$ are linearly independent modulo
$V_D$, and thus there are at most $\rho_g-\sigma_g$ of them. Hence by simple counting we
have
\[
 2\Big(\dim\sum_{g\in\mathcal{I}}V_g-\dim V_D\Big)
 \le\sum_{g\in\mathcal{I}}(\rho_g-\sigma_g).
\]
Since $V_g\subseteq X_g$, this together with~\eqref{eq:kell} implies that
\[
 \dim\sum_{g\in\mathcal{I}}X_g
 \le\dim\sum_{g\in\mathcal{I}}V_g+\sum_{g\in\mathcal{I}}(k_g-\rho_g)
 \le\dim V_D
 +\sum_{g\in\mathcal{I}}\left(\ell_g+\delta_g-\frac{\rho_g+\sigma_g}2\right).
\]
Combined with~\eqref{eq:lower}, we obtain~\eqref{eq:repeat}.
\end{proof}

In order to apply this inequality, we need to consider the positive terms in its left
hand side. We will see that $\rho_g+\sigma_g\ge2$ for all $g\in\mathcal{I}$. Therefore,
a term can be positive only if $\delta_g=2$ and $\rho_g+\sigma_g\le3$, and we will study
the indices $g$ with $\delta_g=2$ in the next subsection.

\subsection{Eigenvalues in \texorpdfstring{$(0,1)$}{(0,1)} on an
orbit}\label{sec:trace}

In this subsection, let $g$ be an index with $\delta_g=2$, and write $Q=P_g$ and $p=p_g$
for brevity. Note that, $g>0$ as $\delta_0=1$, and that $p\le1-p_0<1$. By~\eqref{eq:kell}
and item (1) of Lemma~\ref{lem:terminal}, we have
\begin{equation}\label{eq:notall}
 k_g\le\ell_g+2\le mp+2<m+2=t.
\end{equation}
In particular, $Q[\Omega]$ is not positive definite for any orbit $\Omega$, since
otherwise the matrix in~\eqref{eq:columnGram} is also positive definite and so $k_g=t$.

Let $S$ be an orbit or a subgroup of an orbit. Recall from~\eqref{eq:invariant} that
$Q_{xy}=Q_{0,x+y}$ for all $x,y\in S$, here $0$ is the origin of the orbit. It is easy
to see that each character $\chi$ of $S$, viewed as the vector $(\chi(x))_{x\in S}$, is
an eigenvector of $Q[S]$, and we denote by $w_\chi$ the corresponding eigenvalue. As
$Q_{00}=p$, we have
\begin{equation}\label{eq:Fourier}
 Q_{0x}=\frac1{|S|}\sum_\chi w_\chi\chi(x)
       =p-\frac2{|S|}\sum_{\chi(x)=-1}w_\chi\quad(x\in S),\qquad
 |S|p=\sum_\chi w_\chi,
\end{equation}
where the sums are taken over the characters $\chi$ of $S$. The row of $Q$ indexed by
$0$ is called row~$0$. If $S$ is an orbit $\Omega$, then $w_\chi=w_Q(\Omega,\chi)$, and
we denote
\[
 \mathcal{F}(\Omega)=\{\chi:0<w_\chi<1\}.
\]

In the following, we consider the case when at most two of the $w_\chi$ are in $(0,1)$.

\begin{lemma}\label{lem:entries}
Let $S$ be an orbit or a subgroup of an orbit such that $|S|p$ is not an integer, and
suppose there are two (not necessarily distinct) characters $\eta$ and $\zeta$ of $S$
such that $0<w_\chi<1$ if and only if $\chi\in\{\eta,\zeta\}$. Let $H=\ker(\eta\zeta)$,
and let $Q'$ be the matrix with entries $Q'_{xy}=\eta(x+y)Q_{xy}$ for $x,y\in S$. Then
each off-diagonal entry $\gamma$ of $Q'[H]$ is nonzero. Moreover, if $Q'_{xy}=\pm\gamma$
for some $x,y\in S$, then $x+y\in H$ and $Q'_{xy}=\gamma$.
\end{lemma}
\begin{proof}
Let $q=|S|$. Obviously $Q'_{xy}=Q'_{0,x+y}$, and the eigenvalue of $Q'$ corresponding to
a character $\chi$ of $S$ is $w_{\eta\chi}$, which is zero or one if
$\chi\notin\{1,\eta\zeta\}$. Similar to~\eqref{eq:Fourier}, we have
\[
 Q'_{0x}=p-\frac2q\sum_{\chi(x)=-1}w_{\eta\chi}\in
 \begin{cases}
 p+(2/q)\Z&\text{if }x\in H,\\
 p-2w_\zeta/q+(2/q)\Z&\text{if }x\notin H.
 \end{cases}
\]
Note that $\gamma$ is in the first set, in which the sum of any two numbers are nonzero
since $qp$ is not an integer. Thus $\gamma\ne0$, and $Q'_{xy}\ne-\gamma$ if $x+y\in H$.
Now assume that $Q'_{xy}=\pm\gamma$ for some $x,y\in S$ with $x+y\notin H$. Then
$w_\zeta$ or $qp-w_\zeta$ is an integer by the above formula. In this case we have
$\eta\ne\zeta$, and so $qp-w_\zeta-w_\eta$ is also an integer by~\eqref{eq:Fourier}. This
is impossible since $w_\eta,w_\zeta\in(0,1)$.
\end{proof}

With a help of the well known fact that a strictly diagonally dominant real symmetric
matrix with positive diagonal entries is positive definite, we have the following lemma,
which is very important for our follow-up discussions.

\begin{lemma}\label{lem:single}
Keep the notations and assumptions of Lemma~\ref{lem:entries}, and suppose further that
$Q[S]$ has the eigenvalue one. Then
\begin{itemize}
\item[(1)] the matrix $Q'[H]$ is positive definite,
\item[(2)] $w_{\eta\chi}+w_{\zeta\chi}>2p$ for any character $\chi$ of $S$ other than
$1$ and $\eta\zeta$.
\end{itemize}
\end{lemma}
\begin{proof}
(1) First we show that any off-diagonal entry $\gamma$ of $Q'[H]$ is negative. Let $B$
be the second matrix associated to $\gamma$ in~\eqref{eq:test}, and let $B'$ be the
matrix with entries $B'_{xy}=\eta(x+y)B_{xy}$ for $x,y\in S$. According to
Lemma~\ref{lem:entries}, we have
\begin{equation}\label{eq:blockB}
 B'_{xy}=\frac{Q'_{xy}}{\gamma}\ind{|Q'_{xy}|=|\gamma|}
 =\ind{Q'_{xy}=\gamma}\qquad(x,y\in S),
\end{equation}
and $B'_{xy}=0$ if $x+y\notin H$. As $B'_{xy}=B'_{0,x+y}$, so the rows of $B'$ have the
same number $\bar d>0$ of nonzero entries. Hence the characters $1$ and $\eta\zeta$,
which are equal to $1$ on $H$, are eigenvectors of $B'$ with eigenvalue $\bar d$, or
equivalently, $\eta$ and $\zeta$ are eigenvectors of $B[S]$ with the same eigenvalue. We
also have $|\gamma|<p$ by item (2) of Proposition~\ref{prop:separate}. Applying
Lemma~\ref{lem:test} on the orthonormal basis of $\R^S$ consisting of the eigenvectors
$|S|^{-1/2}(\chi(x))_{x\in S}$ of $Q[S]$, we get $\gamma<0$.

Next we consider the eigenvalues of $Q'[H]$. For any character $\chi$ of $S$, the
eigenvalue corresponding to the restriction of $\chi$ to $H$ is
\begin{equation}\label{eq:restrict}
 \sum_{x\in H}Q'_{0x}\chi(x)
 =\sum_{x\in S}Q'_{0x}\chi(x)\,\frac{1+\eta(x)\zeta(x)}2
 =\frac{w_{\eta\chi}+w_{\zeta\chi}}2.
\end{equation}
When $\chi=1$, this says that each row sum of $Q'[H]$ is $(w_\eta+w_\zeta)/2>0$. Since
the diagonal entries are $p>0$ and the off-diagonal ones are negative, it follows that
$Q'[H]$ is strictly diagonally dominant, and hence positive definite.

(2) As $\chi\notin\{1,\eta\zeta\}$, each of $w_{\eta\chi}$ and $w_{\zeta\chi}$ is either
$0$ or $1$, and they are not both $0$ by (1) and~\eqref{eq:restrict}. These two numbers
are interchanged if we replace $\chi$ by $\eta\zeta\chi$, so we may assume without loss
of the generality that $w_{\eta\chi}=1$. For any off-diagonal entry $\gamma$ of $Q'[H]$,
let
$B$ and $B'$ be as above. By the same argument as the proof of Lemma~\ref{lem:test},
$\eta\chi$ is an eigenvector of $B[S]$ with the eigenvalue $\mu=d\gamma/p$
in~\eqref{eq:scalar}, or equivalently, $\chi$ is an eigenvector of $B'$ with the same
eigenvalue. By comparing the coordinates at $0$, one has
\[
 \gamma\sum_{x\in H,\,Q'_{0x}=\gamma}\chi(x)
 =\gamma\sum_{x\in S}B'_{0x}\chi(x)=\gamma\mu=\frac{d\gamma^2}p>0,
\]
where the first equality is due to~\eqref{eq:blockB}. Note that $H\ne\{0\}$ as $\chi$ is
not trivial on $H$. Taking the sum over the distinct off-diagonal entries $\gamma$ of
$Q'[H]$, we see that the left hand side of~\eqref{eq:restrict} is greater than
$Q'_{00}=p$. This completes the proof.
\end{proof}

With this lemma, now we are able to state the main result of this subsection.

\begin{proposition}\label{prop:two}
Let $\Omega$ be an orbit of order $q$ with $|\mathcal{F}(\Omega)|\le2$. Then $qp$ is an
integer. In particular, $|\mathcal{F}(\Omega)|\ne1$.
\end{proposition}
\begin{proof}
The second statement is a direct consequence of the first one by~\eqref{eq:Fourier}.
Suppose that $qp$ is not an integer. Then it is clear
$\mathcal{F}(\Omega)=\{\eta,\zeta\}$ for some characters $\eta$ and $\zeta$. According
to Lemma~\ref{lem:signrank}, at least three of the $w_\chi$ are positive as $t=m+2\ge3$,
so $Q[\Omega]$ has the eigenvalue one and Lemma~\ref{lem:single} can be applied to
$S=\Omega$. If $\eta=\zeta$, then $H=\Omega$ and $Q'[\Omega]$ is positive definite,
hence so is $Q[\Omega]$, which contradicts~\eqref{eq:notall}. Therefore $\eta\ne\zeta$,
and $H$ has index two in $\Omega$.

The $t$ elements $u(0)$ with $u\in T$ are distinct, and $H$ has only two cosets in
$\Omega$. Hence there exists a coset of $H$ which contains at least $t/2$ of these
elements. Let $T_0$ denote the set of the $u\in T$ such that $u(0)$ is in this coset. By
restricting~\eqref{eq:columnGram} to $T_0$, we get
\[
 \big(Q_{u(0),v(0)}\big)_{u,v\in T_0} =\frac1q\sum_\chi w_\chi
 (\mathbf{v}_\chi|_{T_0})(\mathbf{v}_\chi)^\top.
\]
Since $Q'[H]$ is positive definite and $Q_{xy}=\eta(x)\eta(y)Q'_{x+z,y+z}$ for all
$x,y,z\in\Omega$, the above matrix is also positive definite. It follows that the
vectors $\mathbf{v}_\chi|_{T_0}$ with $w_\chi>0$ span $\R^{T_0}$, and hence the
restriction map $X_g\to\R^{T_0}$ is surjective. However, this map is not injective. In
fact, $\eta\zeta$ is constant on the coset and so one of the vectors
$\mathbf{v}_\eta\pm\mathbf{v}_\zeta\in X_g$ is zero on $T_0$. While both of them are
nonzero as $\mathbf{v}_\eta$ and $\mathbf{v}_\zeta$ are distinct and their coordinates
at $0\in T$ are one. Now by~\eqref{eq:notall} we have
\[
 \frac t2+1\le|T_0|+1\le k_g\le mp+2,
\]
this implies that $mp\ge(t-2)/2=m/2$, i.e., $2p\ge1$. Then it follows by item (2) of
Lemma~\ref{lem:single} that $w_{\eta\chi}+w_{\zeta\chi}>1$ for all
$\chi\notin\{1,\eta\zeta\}$, and thus both terms must be positive. Consequently, all the
$w_\chi$ are positive, that is, $Q[\Omega]$ is positive definite, which
contradicts~\eqref{eq:notall} again.
\end{proof}

\subsection{The case \texorpdfstring{$P_g[D,A]=0$}{Pg[D,A]=0}}

Now we turn to the indices $g\in\mathcal{I}$ with $P_g[D,A]=0$. For such an index
$g$ we write $Q=P_g$ and $p=p_g$ as before, and note that $g>0$ since all the
entries of $P_0=J/n$ are nonzero. The notations $w_\chi$, $\mathcal{F}(\Omega)$ and
the formula~\eqref{eq:Fourier} of Subsection~\ref{sec:trace} do not depend on the
assumption $\delta_g=2$. In addition, we can compare the sets $\mathcal{F}(\Omega)$
for different orbits $\Omega$, since the characters of an orbit are viewed as
characters of $G$.

As $Q[D,A]=0$, the number $mp=\ell_g$ is an integer by item (4) of
Proposition~\ref{lem:lost}, and each row of $Q$ indexed by $D$ has at most $m$
nonzero entries. By item (1) of Proposition~\ref{prop:separate}, the same holds for all
the rest rows, and this imposes a very strong restriction on the sets
$\mathcal{F}(\Omega)$.

\begin{lemma}\label{lem:coupling}
Let $Q$ be as above and let $\Omega$ be an orbit of order $q$. Then for any
$x\in\Omega$ we have
\begin{equation}\label{eq:outside}
 \sum_{y\in\CC\setminus\Omega}Q_{xy}^2
 =\frac1q\sum_{\chi\in\mathcal{F}(\Omega)}w_\chi(1-w_\chi).
\end{equation}
Moreover, if $\Omega'\ne\Omega$ is an orbit of order $q'$, then for any $x\in\Omega$
and $y\in\Omega'$ we have
\begin{equation}\label{eq:coupling}
 Q_{xy}=\frac{1}{\sqrt{qq'}}
  \sum_{\chi\in\mathcal{F}(\Omega)\cap\mathcal{F}(\Omega')}
  a_\chi\,\chi(x)\chi(y),
\end{equation}
where $a_\chi=\ip{Q\mathbf{e}_{\Omega,\chi}}{\mathbf{e}_{\Omega',\chi}}$.
\end{lemma}
\begin{proof}
Since $Q^2=Q$, so the left hand side of~\eqref{eq:outside} is the diagonal entry of
$Q[\Omega]-Q[\Omega]^2$ at $x$. Note that the vectors $\mathbf{e}_{\Omega,\chi}$,
whose coordinates are all $\pm1/\sqrt q$, form an orthonormal eigenbasis of this
matrix with eigenvalues $w_\chi-w_\chi^2$, and hence~\eqref{eq:outside} follows.

For~\eqref{eq:coupling}, note that, $Q_{xy}=\ip{Q\mathbf{e}_x}{\mathbf{e}_y}$, where
$\mathbf{e}_x=\frac{1}{\sqrt q}\sum_\chi\chi(x)\mathbf{e}_{\Omega,\chi}$ and
similarly for $\mathbf{e}_y$. Thus it suffices to show that
$\ip{Q\mathbf{e}_{\Omega,\chi}}{\mathbf{e}_{\Omega',\psi}}=0$ unless
$\chi=\psi\in\mathcal{F}(\Omega)\cap\mathcal{F}(\Omega')$. This is obvious if
$\chi\ne\psi$, since $Q[A]U_\chi\subseteq U_\chi$. If
$\chi\notin\mathcal{F}(\Omega)$, then $Q\mathbf{e}_{\Omega,\chi}$ is either zero or
$\mathbf{e}_{\Omega,\chi}$ and hence orthogonal to $\R^{\Omega'}$, and the case
$\psi\notin\mathcal{F}(\Omega')$ is similar.
\end{proof}

In order to count the nonzero entries in a row of $Q$, we need the following lemma.

\begin{lemma}\label{lem:threeterms}
Let $K$ be a finite elementary abelian $2$-group, let $\chi_1,\chi_2,\chi_3$ be
distinct characters of $K$, and let $f=\frac12\sum_\chi\alpha_\chi\chi$, where the
sum is taken over the characters of $K$ and $\alpha_\chi\in\R$. Suppose that
$\alpha_\chi\in\Z$ for all $\chi\notin\{\chi_1,\chi_2,\chi_3\}$ and that not all the
$\alpha_\chi$ are integers. Then $f(x)\ne0$ for at least $|K|/2$ elements $x\in K$.
\end{lemma}
\begin{proof}
Without loss of generality, we may assume $\alpha_{\chi_1}\notin\Z$. Since the
character $\chi_1\chi_2$ is neither trivial nor equal to $\chi_2\chi_3$, it is not
trivial on $\ker(\chi_2\chi_3)$, and so there is a $y\in K$ such that
$\chi_2(y)=\chi_3(y)=-\chi_1(y)$. By direct computation, for all $x\in K$ we have
\[
 f(x)-\chi_2(y)f(x+y)
 =\frac12\sum_\chi\alpha_\chi\big(1-\chi_2(y)\chi(y)\big)\chi(x)
 \in\alpha_{\chi_1}\chi_1(x)+\Z,
\]
where the factor $1-\chi_2(y)\chi(x)$ is two if $\chi=\chi_1$, zero if
$\chi\in\{\chi_2,\chi_3\}$, and either zero or two otherwise. As
$\alpha_{\chi_1}\notin\Z$, the numbers $f(x)$ and $f(x+y)$ can not both be zero, and the
lemma follows.
\end{proof}

With this, we can give a lower bound for $|\mathcal{F}(\Omega)|$.

\begin{lemma}\label{lem:atleastfour}
Let $g\in\mathcal{I}$ with $P_g[D,A]=0$, then every nonempty $\mathcal{F}(\Omega)$
contains at least four characters.
\end{lemma}
\begin{proof}
Assume the contrary, i.e., $1\le|\mathcal{F}(\Omega)|\le3$ for some orbit $\Omega$
of order $q$. Recall that the order of any orbits is at least $t=m+2\ge3$. Due
to~\eqref{eq:Fourier}, we can apply Lemma~\ref{lem:threeterms} to the function
$x\mapsto\frac q2Q_{0x}$ on $\Omega$, and thus row $0$ of $Q$ has at least $q/2$
nonzero entries in $\Omega$. On the other hand, by~\eqref{eq:outside} there exists a
$y\notin\Omega$ with $Q_{0y}\ne0$, which is contained in another orbit $\Omega'$ of
order $q'$ as $Q[D,A]=0$. By~\eqref{eq:coupling}, row $0$ of $Q[\Omega,\Omega']$ is
a nonzero linear combination of at most three characters of $\Omega'$. Again by
applying Lemma~\ref{lem:threeterms} to suitable multiple of it, one can show that
this row has at least $q'/2$ nonzero entries. Therefore, row $0$ of $Q$ has at least
$q/2+q'/2\ge t>m$ nonzero entries, which is absurd.
\end{proof}

\begin{lemma}\label{lem:fourchars}
Let $g\in\mathcal{I}$ with $P_g[D,A]=0$. Then $\rho_g\ge3$. Moreover, if $\rho_g=3$,
then there exist four distinct characters of $G$ whose product is trivial such that
every nonempty $\mathcal{F}(\Omega)$ consists of them.
\end{lemma}
\begin{proof}
By the definition of $\mathcal{I}$, there exists an orbit $\Omega$ with
$\mathcal{F}(\Omega)\ne\varnothing$, and $\mathbf{v}_\chi\in V_g$ for all
$\chi\in\mathcal{F}(\Omega)$. Combining Lemmas~\ref{lem:atleastfour}
and~\ref{lem:count}, it is clear that $4\le|\mathcal{F}(\Omega)|\le2^{\rho_g-1}$, and
hence $\rho_g\ge3$.

If $\rho_g=3$, then again by Lemmas~\ref{lem:atleastfour} and~\ref{lem:count} there are
exactly four characters $\chi$ with $\mathbf{v}_\chi\in V_g$, and every nonempty
$\mathcal{F}(\Omega)$ consists of them. It remains to prove that their product is
trivial. As in the proof for Lemma~\ref{lem:count}, any vector in $V_g$ is uniquely
determined by its coordinates at $0$ and at two other elements $u,v\in T$, and so the
four pairs $(\chi(u),\chi(v))$ are distinct. Let $\chi_1,\chi_2,\chi_3$ be the
characters corresponding to the pairs $(1,1)$, $(1,-1)$, $(-1,1)$, $(-1,-1)$,
respectively. Then the vectors $\mathbf{v}_{\chi_1}+\mathbf{v}_{\chi_4}$ and
$\mathbf{v}_{\chi_2}+\mathbf{v}_{\chi_3}$ in $V_g$ are equal, since they have the same
coordinates at $0$, $u$ and $v$. As all the values are $\pm1$, then this implies that
$\chi_1\chi_2\chi_3\chi_4=1$ on $T$, and hence on the group $G$ generated by $T$.
\end{proof}

\subsection{The case \texorpdfstring{$\rho_g=3$}{rho g=3}}

The aim of this subsection is to show that the inequality $\rho_g\ge3$ in
Lemma~\ref{lem:fourchars} can be improved into $\rho_g\ge4$ when $\delta_g=2$, see
Proposition~\ref{prop:four}. For this, we assume in the following that
$g\in\mathcal{I}$ is an index with $\delta_g=2$, $P_g[D,A]=0$ and $\rho_g=3$, and we
will seek for a contradiction. As before, we write $Q=P_g$ and $p=p_g$.

Take an orbit $\Omega$ with $\mathcal{F}(\Omega)\ne\varnothing$ such that its order
$q$ is as small as possible. Let $H$ denote the subgroup of $\Omega$ on which the
four characters in $\mathcal{F}(\Omega)$ are equal, and fix an
$\eta\in\mathcal{F}(\Omega)$. According to Lemma~\ref{lem:fourchars}, the products
$\eta\chi$ with $\chi\in\mathcal{F}(\Omega)$ are the trivial character and three
distinct nontrivial characters whose product is trivial, and thus they make a group of
order four. It follows that $H$ has index four in $\Omega$ and that these
products are all the characters of $\Omega$ which are trivial on $H$. We denote
$h=|H|=q/4$ and $c_x=\frac q2Q_{0x}$ for $x\in\CC$, then $c_0=qp/2=2hp$, and
by~\eqref{eq:Fourier} and~\eqref{eq:outside} we have
\begin{equation}\label{eq:shifted}
 c_x=\frac12\sum_\chi w_\chi\chi(x)\quad(x\in\Omega),\qquad
 \sum_{x\in\CC\setminus\Omega}c_x^2
 =h\sum_{\chi\in\mathcal{F}(\Omega)}w_\chi(1-w_\chi).
\end{equation}
The following are some useful facts about these numbers.

\begin{lemma}\label{lem:cosets}
Keep the above assumptions and notations. Then
\begin{itemize}
\item[(1)] $t\le3h$, and each row of $Q$ has less than $3h$ nonzero entries,
\item[(2)] the number of colors $x\in\CC\setminus\Omega$ with $c_x\ne0$ is a
positive multiple of $h$, and if it is equal to $h$, then these $c_x$ have the same
absolute value.
\end{itemize}
\end{lemma}
\begin{proof}
(1) The matrix with entries $\chi(u)$ for $u\in T$ and $\chi\in\mathcal{F}(\Omega)$
has rank at most three as its columns are in $V_g$. If we multiply each
row $u$ by $\eta(u)$, then the rank remains unchanged and row $u$ consists of the values
of the four characters $\eta\chi$ at $u(0)$. These values depends only on the coset of
$H$ containing $u(0)$. Since the four characters of $\Omega/H$ are linearly independent,
the $t$ distinct elements $u(0)$ are contained in at most three cosets of $H$, and
hence $t\le3h$. The second statement follows as each row of $Q$ has at most $m<t$
nonzero entries.

(2) By~\eqref{eq:shifted}, there exists an $x\in\CC\setminus\Omega$ with $c_x\ne0$.
Any such $x$ is contained in another orbit $\Omega'$ as $Q[D,A]=0$, and we have
$\mathcal{F}(\Omega')=\mathcal{F}(\Omega)$ by~\eqref{eq:coupling} and
Lemma~\ref{lem:fourchars}. Let $H'$ be the subgroup of $\Omega'$ on which these four
characters are equal, and let $h'=|H|$. Then $h'$ is a multiple of $h$, since both
of them are powers of $2$ and $h\le h'$ by the choice of $\Omega$.
By~\eqref{eq:coupling}, the function $y\mapsto\eta(y)Q_{0y}$ on $\Omega'$ is a
linear combination of the characters of $\Omega'$ which are trivial on $H'$, and so
$|c_y|$ is constant on each coset of $H'$. Hence the number of elements
$y\in\Omega'$ with $c_y\ne0$ is a positive multiple of $h'$, and the first statement
follows by taking sum over all such orbits $\Omega'$. When the sum is $h$, then there is
only one such orbit $\Omega'$, and the elements $y\in\Omega'$ with
$c_y\ne0$ form a coset of $H'$, which proves the second statement.
\end{proof}

\begin{lemma}\label{lem:rational}
With the above notations, $Q[\Omega]$ has the eigenvalue one, and all the $c_z$ with
$z\in\CC$ are rational. Moreover, each nonzero $c_z$ equals to $\pm c_x$ for some
$x\in\Omega$.
\end{lemma}
\begin{proof}
As $c_0\ne0$, it follows by item (2) of Lemma~\ref{lem:cosets} that row $0$ of $Q$
has at least $h+1$ nonzero entries, and thus $h+1\le m=t-2\le3h-2$ by item (1) of
Lemma~\ref{lem:cosets}. So we have $h\ge2$ and $t\ge h+3\ge5$. By
Lemma~\ref{lem:signrank}, the vectors $\mathbf{v}_\chi$ with $w_\chi>0$ span a space of
dimension at least four, while $\dim V_g=3$, and therefore there exists a character
$\chi$ of $\Omega$ with $w_\chi=1$.

Now suppose $c_z\ne0$, and let $B$ be the second matrix associated to
$\gamma=Q_{0z}$ in~\eqref{eq:test}. Then
$B\mathbf{e}_{\Omega,\chi}=\mu\mathbf{e}_{\Omega,\chi}$ by~\eqref{eq:scalar} as
$Q\mathbf{e}_{\Omega,\chi}=\mathbf{e}_{\Omega,\chi}$, and by comparing the
coordinates at $0$ one has
\[
 \frac{d\gamma}{p}=\mu=\sum_{x\in\Omega}B_{0x}\chi(x).
\]
Note that $\mu$ is a nonzero integer and $p=\rk(Q)/n$ is rational, hence $\gamma$ and
$c_z$ are also rational. Moreover, $B_{0x}\ne0$ for some $x\in\Omega$
as $\mu\ne0$, that is, $Q_{0x}=\pm\gamma$.
\end{proof}

In the following we consider the numbers $c_x$ with $x\in\Omega$ and the four eigenvalues
$w_\chi$ in $(0,1)$.

\begin{lemma}\label{lem:alpha}
Keep the above notations.
\begin{itemize}
\item[(1)] If $c_x\notin\Z$ for some $x\in\Omega$, then there are exactly $h$ colors
$y\in\CC\setminus\Omega$ with $c_y\ne0$, and for any $z\in\Omega$ we have $c_z\in\Z$
if and only if $z\notin x+H$.
\item[(2)] There exists a real number $\alpha\in(0,1)$ such that
$w_\chi\in\{\alpha,1-\alpha\}$ for all $\chi\in\mathcal{F}(\Omega)$. Moreover, for
each $x\in\Omega$ at least one of the numbers $c_x$, $c_x+2\alpha$ and $c_x-2\alpha$
is an integer.
\end{itemize}
\end{lemma}
\begin{proof}
Let $x,z\in\Omega$ and $\varepsilon=\pm1$. Similar to the proof of
Lemma~\ref{lem:threeterms}, by~\eqref{eq:shifted} we have
\begin{equation}\label{eq:difference}
 c_x-\varepsilon c_z
 =\frac12\sum_\chi w_\chi\big(1-\varepsilon\chi(x+z)\big)\chi(x)
 \in\sum_{\chi\in\mathcal{F}(\Omega),\,\chi(x+z)=-\varepsilon}w_\chi\chi(x)+\Z.
\end{equation}

(1) If $z\in x+H$, then the last sum in~\eqref{eq:difference} is empty for
$\varepsilon=\eta(x+z)$, and thus $c_z\notin\Z$ as $c_x\notin\Z$. In particular,
$c_z\ne0$ for all the $h$ elements $z\in x+H$. According to Lemma~\ref{lem:cosets},
row $0$ of $Q$ has less than $3h$ nonzero entries, and at least $h$ of them are not
in $\Omega$. So there are less than $2h$ elements $z\in\Omega$ with $c_z\ne0$, and
hence $c_z\in\Z$ for all $z\in\Omega$ not in $x+H$, since otherwise by the
same argument all the $c_y$ with $y\in z+H$ are also nonzero, which is absurd. Similarly,
as $c_z\ne0$ for all $z\in x+H$, the number of colors $y\in\CC\setminus\Omega$ with
$c_y\ne0$ is less than $2h$, and it must be $h$ by item (2) of
Lemma~\ref{lem:cosets}.

(2) Let $\chi$ and $\chi'$ be distinct characters in $\mathcal{F}(\Omega)$, then
$\ker(\chi\chi')$ is the union of $H$ and another coset $H_1$. For any
$y\in H_1$ we have $\chi(y)=\chi'(y)$, while the other two characters take the value
$-\chi(y)$ at $y$, since the four characters are not all equal at $y$ and their
product is trivial. By (1), the $c_x$ are integers on at least three cosets of $H$,
and hence there exists $x,z\in\Omega$ such that $x+z\in H_1$ and $c_x,c_z\in\Z$.
By~\eqref{eq:difference} with $\varepsilon=-\chi(x+z)$, we obtain
$w_\chi\chi(x)+w_{\chi'}\chi'(x)\in\Z$. Since $w_\chi,w_{\chi'}\in(0,1)$, this forces
that $w_{\chi'}=w_\chi$ or $w_{\chi'}=1-w_\chi$, and the first statement follows
by taking $\alpha=w_\eta$.

For the second statement, suppose $c_x\notin\Z$. Then by (1) there exists a
$z\in\Omega$ such that $c_z\in\Z$ and $x+z\notin H$, and only two characters appear
in the last sum in~\eqref{eq:difference}. Each of the two terms is in $\alpha+\Z$ or
$-\alpha+\Z$, and hence $c_x$ is in $\Z$, $2\alpha+\Z$ or $-2\alpha+\Z$. As
$c_x\notin\Z$, one of the numbers $c_x\pm2\alpha$ must be an integer.
\end{proof}

\begin{lemma}\label{lem:halves}
With the above notations, we have
\begin{itemize}
\item[(1)] $w_\chi=1/2$ for all $\chi\in\mathcal{F}(\Omega)$,
\item[(2)] $c_x\in\Z$ for all $x\in\CC$, and there are exactly $h$ colors
$x\in\CC\setminus\Omega$ with $c_x\ne0$, for which $c_x=\pm1$.
\end{itemize}
\end{lemma}
\begin{proof}
Let $\alpha$ be as in Lemma~\ref{lem:alpha} and by~\eqref{eq:shifted} we have
\begin{equation}\label{eq:alphasum}
 \sum_{x\in\CC\setminus\Omega}c_x^2=4h\alpha(1-\alpha),
\end{equation}
where at least $h$ terms are nonzero by Lemma~\ref{lem:cosets}.

(1) We only need prove that $\alpha=1/2$. Otherwise, the sum
in~\eqref{eq:alphasum} is less than $h$, and thus there exists a
$z\in\CC\setminus\Omega$ such that $c=|c_z|$ is in $(0,1)$. By
Lemma~\ref{lem:rational}, $c$ is rational and $c=\pm c_x$ for some $x\in\Omega$. As
$c_x\notin\Z$, it follows by Lemmas~\ref{lem:alpha} and~\ref{lem:cosets} that
exactly $h$ terms in~\eqref{eq:alphasum} are nonzero and all of them are equal to
$c^2$. So we get
\[
 c^2=4\alpha(1-\alpha)=1-(1-2\alpha)^2.
\]
On the other hand, one of the numbers $c\pm2\alpha$ is an integer by item (2) of
Lemma~\ref{lem:alpha}, and this forces $|1-2\alpha|=c$ or $|1-2\alpha|=1-c$ since
$0<c\le1$ and $|1-2\alpha|<1$. Thus we have $2c^2=1$ or $c^2+(1-c)^2=1$, which is
impossible as $c$ is rational and $0<c<1$.

(2) By (1) we have $2\alpha=1$. Then Lemma~\ref{lem:alpha} implies that $c_x\in\Z$
for all $x\in\Omega$, and hence for all $x\in\CC$ by Lemma~\ref{lem:rational}. Now
the sum in~\eqref{eq:alphasum} is $h$ and at least $h$ terms of it are nonzero, so
exactly $h$ terms are nonzero and all of them are ones.
\end{proof}

Next we consider the parity of the integers $c_y$ with $y\in H$.

\begin{lemma}\label{lem:odd}
Keep the above notations. Then
\begin{itemize}
\item[(1)] $c_y\equiv c_0\pmod2$ for all $y\in H$,
\item[(2)] $c_0$ is odd.
\end{itemize}
\end{lemma}
\begin{proof}
(1) For any $x\in\Omega$ and $y\in H$, by direct computation we have
\[
 c_{x+y}-c_x-c_y+c_0
 =\frac12\sum_\chi w_\chi(1-\chi(x))(1-\chi(y))
 =2\sum_{\chi(x)=\chi(y)=-1}w_\chi.
\]
Note that the four characters in $\mathcal{F}(\Omega)$ are equal at $y$ and their
product is trivial. This implies that the number of those which appear in the last sum
is even, and thus this sum is an integer by Lemma~\ref{lem:halves}. It follows that the
left hand side is even. By
Lemma~\ref{lem:cosets}, there are less than $2h=q/2$ elements $x\in\Omega$ with
$c_x\ne0$. Hence we can find out $x\in\Omega$ such that $c_x=c_{x+y}=0$, which proves
(1).

(2) Assume the contrary, $c_0$ is even. Let $B$ be the second matrix
associated to $\gamma=2/q$ in~\eqref{eq:test}, and let $B'=\frac q2Q-B$. Then
$B\ne0$ by Lemma~\ref{lem:halves}, and hence $B'Q=(\frac q2-\mu)Q$
by~\eqref{eq:scalar}. It is obvious $B'_{0x}=0$ if $c_x\in\{0,\pm1\}$ and
$B'_{0x}=c_x$ otherwise. In particular, $B'_{0x}=0$ for all $x\in\CC\setminus\Omega$
by Lemma~\ref{lem:halves}, and $B'_{0x}=c_x$ for all $x\in H$ as these $c_x$ are
even by (1).

The vector $\mathbf{u}=\sum_{x\in H}\eta(x)\mathbf{e}_x\in\R^\Omega$ is a linear
combination of the vectors $\mathbf{e}_{\Omega,\chi}$ with
$\chi\in\mathcal{F}(\Omega)$, and thus $Q[\Omega]\mathbf{u}=\frac12\mathbf{u}$ by
Lemma~\ref{lem:halves}. Compare the coordinates at $0$ of both sides of
$B'Q\mathbf{u}=(\frac q2-\mu)Q\mathbf{u}$, one has
\[
 \Big(\frac q2-\mu\Big)(Q\mathbf{u})_0
 =\sum_{x\in\Omega}B'_{0x}(Q\mathbf{u})_x
 =\frac12\sum_{x\in H}c_x\eta(x)=\frac q4(Q\mathbf{u})_0.
\]
This yields that $\mu=q/4=h$ since $(Q\mathbf{u})_0=1/2$, and so each row of $B$
has $d=\mu p/\gamma=hc_0$ nonzero entries. Since $c_0>0$ is even and $d<3h$ by
Lemma~\ref{lem:cosets}, this forces $c_0=2$ and $d=2h$. Then $B_{00}=0$ while
$Q_{00}\ne0$. Hence row $0$ of $Q$ has more than $2h$ nonzero entries, and thus
$2h<m<3h$.
This contradicts to the fact that $mp=mc_0/(2h)=m/h$ is an integer.
\end{proof}

The main result of this subsection can be stated as follows.

\begin{proposition}\label{prop:four}
Let $g\in\mathcal{I}$ with $\delta_g=2$ and $P_g[D,A]=0$. Then $\rho_g\ge4$.
\end{proposition}
\begin{proof}
By Lemma~\ref{lem:fourchars}, it suffices to prove that $\rho_g\ne3$. Assume that
$\rho_g=3$ and keep the above notations. Recall that $mp=mc_0/(2h)$ is an integer,
where $c_0$ is odd by Lemma~\ref{lem:odd} and $2h$ is a power of $2$. It follows
that $2h$ divides $m$, and hence $m=2h$ since $0<m<3h$ by Lemma~\ref{lem:cosets}.

Again by Lemma~\ref{lem:odd}, all the $c_y$ with $y\in H$ are odd, and so row $0$ of
$Q$ has $h$ nonzero entries in $H$. In addition, it has $h$ nonzero entries in
$\CC\setminus\Omega$ by Lemma~\ref{lem:halves}. As each row of $Q$ has at most $m=2h$
nonzero entries, all the other entries of row $0$ are zero. Therefore, we have
$Q_{xy}=Q_{0,x+y}=0$ if $x,y\in\Omega$ are in different cosets of $H$, and hence
$Q[\Omega]$ is the direct sum of four copies of $Q[H]$. According to
Lemmas~\ref{lem:rational} and~\ref{lem:halves}, $Q[H]$ has the eigenvalue one, and its
only eigenvalue in $(0,1)$ is $1/2$ with multiplicity one, which is corresponding to the
restriction of $\eta$ to $H$. Note that $hp=c_0/2$ is not an integer, and so we may
apply Lemma~\ref{lem:single} to $S=H$ and $\zeta=\eta$. It follows that the matrix with
entries $\eta(x+y)Q_{xy}$ for $x,y\in H$ is positive definite, and so are $Q[H]$ and
$Q[\Omega]$, which contradicts with~\eqref{eq:notall}.
\end{proof}

\subsection{\texorpdfstring{A proof of Theorem~\ref{thm:main}}{A proof of the main
theorem}}

At last, we come back to the inequality~\eqref{eq:repeat} and consider the positive terms
on its left hand side.

\begin{lemma}\label{lem:positive}
Let $g\in\mathcal{I}$ be an index such that $\delta_g-(\rho_g+\sigma_g)/2$ is
positive. Then this number is $1/2$, and there exists a unique character $\chi$ of
$G$ such that $P_g[D,A]U_\chi\ne0$. Moreover, the trace of $P_g[D]$ on $Y_\chi$ is
at least one.
\end{lemma}
\begin{proof}
If $P_g[D,A]=0$, then $\rho_g\ge2\delta_g$ by Lemma~\ref{lem:fourchars} and
Proposition~\ref{prop:four}, which contradicts the assumption on $g$. Hence
$P_g[D,A]\ne0$ and we have $\rho_g\ge\sigma_g\ge1$ by~\eqref{eq:VD}, which implies
that $\delta_g=2$ and $\rho_g+\sigma_g\le3$. By Proposition~\ref{prop:two}, there
are at least two distinct vectors $\mathbf{v}_\chi$ in $V_g$ as $g\in\mathcal{I}$,
and any two of them are linearly independent since their coordinates at $0\in T$ are
one. So we have $\rho_g=2$ and $\sigma_g=1$, and the first statement is proved.

Apparently, there is a character $\chi$ such that $P_g[D,A]U_\chi\ne0$, since the
spaces $U_\chi$ span $\R^A$. Then $\mathbf{v}_\chi\in V_g\cap V_D$ by~\eqref{eq:VD},
and so $\chi$ is unique as $\sigma_g=1$.

For the last statement, note that there are at most two characters $\psi$ with
$\mathbf{v}_\chi\in V_g$ by Lemma~\ref{lem:count}, and so $|\Omega|p_g$ is an
integer for any orbit $\Omega$ by Proposition~\ref{prop:two}. Hence
$mp_g=\rk P_g-\sum_\Omega|\Omega|p_g$ is also an integer, and $mp_g-\ell_g$ is a
positive integer by items (3) and (4) of Proposition~\ref{lem:lost} as
$P_g[D,A]\ne0$. In addition, it follows by items (1), (2) and (3) of
Proposition~\ref{lem:lost} that $P_g[D]$ is zero on $Y_\psi$ for any $\psi\ne\chi$, and
hence its trace on $Y_\chi$ is equal to $mp_g-\ell_g\ge1$.
\end{proof}

Now we are ready to prove the main theorem.

\begin{proof}[Proof of Theorem~\ref{thm:main}]
By Lemma~\ref{lem:repeat}, it is enough to verify that the sum of the positive terms
on the left hand side of~\eqref{eq:repeat} is at most $\dim Y-\dim V_D$.

Let $\chi$ be a character of $G$ with $Y_\chi\ne0$, and let $N_\chi$ denote the
number of indices $g\in\mathcal{I}$ such that the corresponding term
in~\eqref{eq:repeat} is positive and $P_g[D,A]U_\chi\ne0$. Firstly we claim that
$N_\chi/2\le\dim Y_\chi-1$. This is clear if $N_\chi=0$. Suppose $N_\chi>0$. By
Proposition~\ref{lem:lost}, each $P_g[D]$ maps $Y_\chi$ into itself with eigenvalues
in $[0,1)$, while the sum of these matrices is identity matrix
by~\eqref{eq:decomposition}. According to Lemma~\ref{lem:positive}, there are at
least $N_\chi$ of them whose traces on $Y_\chi$ are greater than or equal to $1$. By
comparing the traces, we get $N_\chi\le\dim Y_\chi$, and $\dim Y_\chi\ge2$ as the
eigenvalues are less than one. Therefore $N_\chi/2\le\dim Y_\chi/2\le\dim Y_\chi-1$.

Again by Lemma~\ref{lem:positive}, each positive term in~\eqref{eq:repeat} is equal
to $1/2$, and for its index $g$ there is exactly one character $\chi$ such that
$P_g[D,A]U_\chi\ne0$. Hence the sum of these positive terms is
$\sum_{Y_\chi\ne0}N_\chi/2$. Since the vectors
$\mathbf{v}_\chi$ with $Y_\chi\ne0$ span $V_D$ and the sum of the $\dim Y_\chi$ is
$\dim Y$, we have
\[
 \sum_{g\in\mathcal{I}}\left(\delta_g-\frac{\rho_g+\sigma_g}{2}\right)
 \le\sum_{Y_\chi\ne0}\frac{N_\chi}2
 \le\sum_{Y_\chi\ne0}(\dim Y_\chi-1)
 \le\dim Y-\dim V_D,
\]
which contradicts~\eqref{eq:repeat}. Hence the matrix $M$ chosen in
Section~\ref{sec:critical} does not exist, that is, $f(r,s)\ge r\circ s$ for all
positive integers $r$ and $s$. Together with the inequality $f(r,s)\le r\circ s$ in
Subsection~\ref{sec:dyadic}, this completes the proof of Theorem~\ref{thm:main}.
\end{proof}

\section{An application to partial transposition}\label{sec:faces}

In this section, we apply Theorem~\ref{thm:decomp} to the real positive
semidefinite matrices which are invariant under partial transposition.

Let $r$ and $s$ be arbitrary positive integers, and let $A=(A_{ij,kl})$ be a real
or complex matrix of size $rs\times rs$ with rows indexed by the pairs $(i,j)$ and
columns by the pairs $(k,l)$, where $1\le i,k\le r$ and $1\le j,l\le s$. The
\textit{partial transpose} and the two \textit{partial traces} of $A$ are defined
by
\[
 (A^\Gamma)_{ij,kl}=A_{il,kj},\qquad
 (\Tr_2 A)_{ik}=\sum_{j=1}^s A_{ij,kj},\qquad
 (\Tr_1 A)_{jl}=\sum_{i=1}^r A_{ij,il}.
\]
The ranks of $\Tr_2 A$ and $\Tr_1 A$, in this order, are called the \textit{local
ranks} of $A$. By $\mathcal{P}_{r,s}$ we denote the cone of real positive semidefinite
matrices $A$ of size $rs\times rs$ satisfying $A^\Gamma=A$. Recall that
a nonzero element $A$ of a convex cone is said to generate an \textit{extreme ray} if
$A=A_1+A_2$ with $A_1$ and $A_2$ in the cone implies that both $A_1$ and $A_2$ are
multiples of $A$. The rank and the local ranks of an extreme ray of
$\mathcal{P}_{r,s}$ are understood as those of its generators.

Corresponding to the matrices in $\mathcal{P}_{r,s}$ there are associated flat
bilinear forms as follows. Let $A$ be a nonzero real positive semidefinite matrix
of size $rs\times rs$, viewed as an operator on $\R^r\otimes\R^s$ with respect to
the basis $\mathbf{e}_i\otimes\mathbf{e}_j$. One can write $A=G^\top G$ for some
surjective linear map $G\colon\R^r\otimes\R^s\to Z$, where $Z$ is a real inner
product space of dimension $\rk A$ and $G^\top$ is the adjoint of $G$. Consider the
bilinear form
\[
 C\colon\R^r\times\R^s\longrightarrow Z,\qquad
 C(\mathbf{x},\mathbf{y})=G(\mathbf{x}\otimes\mathbf{y}),
\]
whose values span $Z$. Obviously, $A$ is the Gram matrix of the vectors
$C(\mathbf{e}_i,\mathbf{e}_j)$, i.e.,
\begin{equation}\label{eq:gram}
 A_{ij,kl}=\ip{C(\mathbf{e}_i,\mathbf{e}_j)}{C(\mathbf{e}_k,\mathbf{e}_l)},
\end{equation}
and it is easy to see that $A^\Gamma=A$ if and only if~\eqref{eq:flat} holds for
the standard basis vectors, or equivalently, $C$ is flat. With~\eqref{eq:gram} we
also have
\[
 \mathbf{x}^\top(\Tr_2 A)\mathbf{x}
  =\sum_{j=1}^s\|C(\mathbf{x},\mathbf{e}_j)\|^2,\qquad
 \mathbf{y}^\top(\Tr_1 A)\mathbf{y} =\sum_{i=1}^r\|C(\mathbf{e}_i,\mathbf{y})\|
\]
for all $\mathbf{x}\in\R^r$ and $\mathbf{y}\in\R^s$. It follows that $\Tr_2 A$
(resp. $\Tr_1 A$) is positive semidefinite and has the same kernel as the linear
map $\mathbf{x}\mapsto C(\mathbf{x},-)$ (resp.
$\mathbf{y}\mapsto C(-,\mathbf{y})$), and thus we get
\begin{equation}\label{eq:localranks}
 R(C)=\rk(\Tr_2 A),\qquad S(C)=\rk(\Tr_1 A),\qquad \dim Z=\rk A.
\end{equation}

As an easy consequence of Theorem~\ref{thm:decomp}, we have the following.

\begin{corollary}\label{cor:rank}
Let $A$ be a nonzero matrix in $\mathcal{P}_{r,s}$.
\begin{itemize}
\item[(1)] There exist linearly independent matrices $A_1,\ldots,A_m$ in
$\mathcal{P}_{r,s}$ such that $A=A_1+\cdots+A_m$ and
\[
 \rk(\Tr_1 A)+\rk(\Tr_2 A)\le\rk A+2m.
\]
\item[(2)] If $A$ generates an extreme ray of $\mathcal{P}_{r,s}$, then
\[
 \rk A\ge\rk(\Tr_1 A)+\rk(\Tr_2 A)-2.
\]
\end{itemize}
\end{corollary}
\begin{proof}
(1) Let $C$, $G$ and $Z$ be as above and let $P_1,\ldots,P_m$ be the orthogonal
projections onto the summands of $Z$ in Theorem~\ref{thm:decomp}. For each $g$,
let $A_g=G^\top P_gG$, which is the Gram matrix of the vectors
$P_gC(\mathbf{e}_i,\mathbf{e}_j)$ and hence is in $\mathcal{P}_{r,s}$ by the
flatness of $P_gC$. Then clearly $A=A_1+\cdots+A_m$, and the matrices $A_g$ are
linearly independent since the projections $P_g$ are linearly independent and $G$
is surjective. As $C$ is the sum of the forms $P_gC$, by Theorem~\ref{thm:decomp} we
have
\[
 R(C)+S(C)\le\sum_{g=1}^m\big(R(P_gC)+S(P_gC)\big)
 \le\sum_{g=1}^m(\rk P_g+2)=\dim Z+2m,
\]
and the inequality follows by~\eqref{eq:localranks}.

(2) By assumption, the matrices $A_1,\ldots,A_m$ in (1) are multiples of $A$.
Since they are linearly independent, we have $m=1$ and the inequality is direct
consequence of (1).
\end{proof}

Item (2) is related to a conjecture on complex matrices in quantum information
theory. We denote by $\mathcal{Q}_{r,s}$ the cone of complex positive semidefinite
Hermitian matrices $A$ of size $rs\times rs$ such that $A^\Gamma$ is also positive
semidefinite. The matrices of trace one in $\mathcal{Q}_{r,s}$ are the so-called
states with \textit{positive partial transpose} (PPT states), and such a state is said
to be \textit{extreme}, if it generates an extreme ray of $\mathcal{Q}_{r,s}$. It
was conjectured by Leinaas, Myrheim and Sollid~\cite[Section~III.D]{LMS} that both
$\rk A$ and $\rk A^\Gamma$ are at least $a+b-2$ for any extreme PPT state $A$ with
local ranks $a,b\ge3$, see~\cite[Conjecture~2(ii), Theorem~9, Proposition~10 and
Theorem~43]{CD} for detail and the proof in the cases $\min\{a,b\}=3,4$.

\begin{remark}\label{rem:ppt}
Since $\mathcal{P}_{r,s}\subseteq\mathcal{Q}_{r,s}$, a matrix in
$\mathcal{P}_{r,s}$ which generates an extreme ray of $\mathcal{Q}_{r,s}$ also
generates an extreme ray of $\mathcal{P}_{r,s}$. Therefore,
Corollary~\ref{cor:rank} confirms a special case of the conjecture, namely the
case of extreme PPT states in $\mathcal{P}_{r,s}$.
\end{remark}

In the following we provide some examples to show that the bound in item (2) of
Corollary~\ref{cor:rank} is attained.

\begin{example}\label{ex:extreme}
Suppose $3\le a\le b$ and $b\ge4$. Chen and \DJ{}okovi\'c~\cite[Examples~55 and~56
and the proof of Theorem~57]{CD} constructed a real matrix $A=G^\top G$ of rank
$a+b-2$ such that $A^\Gamma=A$ and $A/\tr A$ is an extreme PPT state, so generates an
extreme ray of $\mathcal{P}_{a,b}$ by Remark~\ref{rem:ppt}. Let us verify that the local
ranks of $A$ is $a$ and $b$. Write
$G=[C_0\ \cdots\ C_{a-1}]$ as in~\cite{CD}, where each block has size
$(a+b-2)\times b$. According to~\eqref{eq:localranks}, it suffices to show that
the blocks are linearly independent and that the intersection of their kernels is
zero. The last columns of $C_1$ and $C_2$ are linearly independent and those of
the other blocks are zero, while the first columns of the other blocks are
linearly independent. This implies the first assertion. For the second one, note
that the kernel of $C_0$ is spanned by $\mathbf{e}_{b-1}$ and $\mathbf{e}_b$, and
their images under $C_1$ are linearly independent, so we have
$\ker C_0\cap\ker C_1=0$.
\end{example}

\begin{example}\label{ex:tiles}
For the case $a=b=3$, we recall the so-called Tiles
from~\cite[equation~(3)]{Bennett}. These are five mutually orthogonal nonzero vectors of
form $\mathbf{x}\otimes\mathbf{y}$ in $\R^3\otimes\R^3$ such that the
orthogonal complement of their span contains no nonzero vector of this form. This is
also true over $\C$. Let $A$ be the orthogonal projection onto this complement.
One has easily $\rk A=9-5=4$, and we have $A^\Gamma=A$ since the orthogonal projection
onto
the line spanned by a real vector $\mathbf{x}\otimes\mathbf{y}$ is invariant under
partial transposition.

We claim that both local ranks of $A$ are three. Otherwise, we may assume that
$(\Tr_2 A)\mathbf{x}=0$ for some nonzero vector $\mathbf{x}\in\R^3$, as the case
of $\Tr_1 A$ is similar. Then the associated form $C$ satisfies
$C(\mathbf{x},-)=0$, that is, $\mathbf{x}\otimes\R^3\subseteq\ker A$, and
consequently $\im A\subseteq\mathbf{x}^\perp\otimes\R^3$. Take a nonzero vector
$\mathbf{u}\in\mathbf{x}^\perp$. Note that $\im A$ and $\mathbf{u}\otimes\R^3$ are
both subspaces of $\mathbf{x}^\perp\otimes\R^3$, which has dimension six. By
comparing the dimensions, $\im A$ must contain a nonzero vector of the form
$\mathbf{u}\otimes\mathbf{y}$. This is absurd.

Now $A/4$ is a PPT state of rank four. As mentioned above, $\im A$ contains no
nonzero vector of the form $\mathbf{x}\otimes\mathbf{y}$ over $\C$. It follows that
this state is not a convex combination of orthogonal projections onto lines spanned
by such vectors, i.e., it is \textit{entangled}. So it is extreme
by~\cite[Theorem~11(i) and~(iii)(a)]{CD}, and similar to the previous example, $A$
generates an extreme ray of $\mathcal{P}_{3,3}$ by Remark~\ref{rem:ppt}.
\end{example}

\begin{remark}\label{rem:sharp}
By symmetry, Examples~\ref{ex:extreme} and~\ref{ex:tiles} show that the bound
$a+b-2$ is attained for all local ranks $a,b\ge3$. For flat bilinear form $C$ associated
to the matrix $A$ in each of these examples, the proof of
Corollary~\ref{cor:rank} shows that there is only one summand of $Z$ in
Theorem~\ref{thm:decomp}, and we have $R(C)+S(C)=\dim Z+2$
by~\eqref{eq:localranks}. Therefore, the constant two in Theorem~\ref{thm:decomp}
is optimal.
\end{remark}

We conclude the paper by some remarks.

\begin{remark}
The cone $\mathcal{P}_{r,s}$ is also related to sums of squares. Let $\varphi$ be
a linear function on the space of forms of degree two in
$\mathbf{x}=(x_1,\ldots,x_r)$ and of degree two in $\mathbf{y}=(y_1,\ldots,y_r)$.
Then the matrix $A$ with entries
\[
 A_{ij,kl}=\varphi(x_iy_jx_ky_l)
\]
is symmetric and satisfies $A^\Gamma=A$, and it is not hard to see that every such
matrix comes from a unique linear function $\varphi$. Moreover, $A$ is positive
semidefinite if and only if $\varphi(f^2)\ge0$ for all bilinear form $f$ in
$\mathbf{x}$ and $\mathbf{y}$. Such functions were studied by Blekherman, Sinn and
Velasco~\cite[Definition~1]{BSV} in a more general setting.
\end{remark}

\begin{remark}
It was showed by Blekherman, Dunbar and Zhou~\cite[Corollary~5.5]{BDZ} that, for
$r,s\ge3$, the rank of an extreme ray of $\mathcal{P}_{r,s}$ is either one or at
least four, and there do exist extreme rays of rank four. Now let $3\le a\le r$ and
$3\le b\le s$. If a matrix generates an extreme ray of $\mathcal{P}_{a,b}$, then it
is clear that its trivial extension by zero generates an extreme ray of
$\mathcal{P}_{r,s}$. Hence by Corollary~\ref{cor:rank} and Remark~\ref{rem:sharp},
the least rank of the extreme rays of $\mathcal{P}_{r,s}$ with local ranks $a$ and
$b$ is $a+b-2$. In particular, for any integer $4\le k\le r+s-2$ there exists an
extreme ray of $\mathcal{P}_{r,s}$ of rank $k$. This was already obtained by
computation in~\cite[Theorem~1.4]{BDZ} when $r=3$ and $3\le s\le61$.
\end{remark}

\section*{Acknowledgments}

The first author got to know this problem when he just began his Ph.D. study. Before he
passed away, the mathematician Samuel Gitler entrusted this problem to his old friend
K.Y. Lam, and K.Y. Lam has obtained results in several cases~\cite{Lam}. While K.Y. Lam was
visiting Huaqiao University, and also during a conference in Baltimore, the first author had
long-term and effective discussions with him, and he expresses his sincere gratitude to
K.Y. Lam. The first author is also very grateful to his supervisor Hua-Lin Huang, Ya-Qing Hu, Yu Ye for useful discussions
on this problem, and to Daniel B. Shapiro. The second author joined this project in 2023 as a
research training when he was an undergraduate student at Northeastern University, and he
thanks the first author for kindly letting him join. Both of us thanks Yanan Tan, Jiaming
Wang and Jiacheng Sun for their helpful discussions.


\begin{thebibliography}{99}
\setlength{\itemsep}{2.5pt plus 1pt minus 1pt}

\bibitem{Bennett}
C.H.~Bennett, D.P.~DiVincenzo, T.~Mor, P.W.~Shor, J.A.~Smolin, and B.M.~Terhal,
\textit{Unextendible product bases and bound entanglement},
Phys. Rev. Lett. \textbf{82} (1999), 5385--5388.

\bibitem{BDZ}
G.~Blekherman, A.~Dunbar, and K.~Zhou,
\textit{Pythagoras numbers of biquadratic forms},
\href{https://arxiv.org/abs/2612.06574}{arXiv:2612.06574} (2026).

\bibitem{BSV}
G.~Blekherman, R.~Sinn, and M.~Velasco,
\textit{Do sums of squares dream of free resolutions?}
SIAM J. Appl. Algebra Geom. \textbf{1} (2017), 175--199.

\bibitem{BM}
P.~Borwein and W.O.J.~Moser,
\textit{A survey of Sylvester's problem and its generalizations},
Aequationes Math. \textbf{40} (1990), 111--135.

\bibitem{BNW}
P.~Bradshaw, S.~Norin, and D.B.~West,
\textit{Strong parity edge-colorings of graphs},
European J. Combin. \textbf{134} (2026), Article 104343, 14~pp.

\bibitem{BMWW}
D.P.~Bunde, K.~Milans, D.B.~West, and H.~Wu,
\textit{Optimal strong parity edge-coloring of complete graphs},
Combinatorica \textbf{28} (2008), 625--632.

\bibitem{CGM}
G.~Calvillo, I.~Gitler, and J.~Mart\'{\i}nez-Bernal,
\textit{Intercalate matrices: I. Recognition of dyadic type},
Bol. Soc. Mat. Mex. (3) \textbf{3} (1997), 57--67.

\bibitem{Cartan}
\'E.~Cartan,
\textit{Sur les vari\'et\'es de courbure constante d'un espace euclidien ou
non-euclidien},
Bull. Soc. Math. France \textbf{47} (1919), 125--160.

\bibitem{CGZ}
R.A.~Castro Campos, R.A.~Gonz\'alez Y\'a\~nez, and F.J.~Zaragoza Mart\'{\i}nez,
\textit{A computational approach to Yuzvinsky's conjecture on intercalate matrices},
Exp. Math. (2026), 1--29.

\bibitem{CD}
L.~Chen and D.\v{Z}.~\DJ{}okovi\'c,
\textit{Properties and construction of extreme bipartite states having positive partial
transpose},
Comm. Math. Phys. \textbf{323} (2013), 241--284.

\bibitem{DJ}
M.~Dajczer and M.~Ibieta Jimenez,
\textit{Genuine infinitesimal bendings of submanifolds},
Pacific J. Math. \textbf{317} (2022), 119--141.

\bibitem{DT}
M.~Dajczer and R.~Tojeiro,
\textit{Submanifold Theory: Beyond an Introduction},
Universitext, Springer, New York, 2019.

\bibitem{EK}
S.~Eliahou and M.~Kervaire,
\textit{Sumsets in vector spaces over finite fields},
J. Number Theory \textbf{71} (1998), 12--39.

\bibitem{EKP}
S.~Eliahou, M.~Kervaire, and A.~Plagne,
\textit{Optimally small sumsets in finite abelian groups},
J. Number Theory \textbf{101} (2003), 338--348.

\bibitem{GRZ}
I.~Gitler, E.~Reyes, and F.J.~Zaragoza Mart\'{\i}nez,
\textit{A step towards Yuzvinsky's conjecture},
Electron. J. Combin. \textbf{24} (2017), no.~4, Paper No.~4.28, 20~pp.

\bibitem{Harrison}
D.K.~Harrison,
\textit{A Grothendieck ring of higher degree forms},
J. Algebra \textbf{35} (1975), 123--138.

\bibitem{Hopf}
H.~Hopf,
\textit{Ein topologischer Beitrag zur reellen Algebra},
Comment. Math. Helv. \textbf{13} (1940/41), 219--239.

\bibitem{HLYZ}
H.-L.~Huang, H.~Lu, Y.~Ye, and C.~Zhang,
\textit{On centers and direct sum decompositions of higher degree forms},
Linear Multilinear Algebra,
\href{https://doi.org/10.1080/03081087.2021.1985057}{doi:10.1080/03081087.2021.1985057}.

\bibitem{Hurwitz}
A.~Hurwitz,
\textit{\"Uber die Komposition der quadratischen Formen von beliebig vielen Variablen},
Nachr. Ges. Wiss. G\"ottingen Math.-Phys. Kl. (1898), 309--316.

\bibitem{Hurwitz23}
A.~Hurwitz,
\textit{\"Uber die Komposition der quadratischen Formen},
Math. Ann. \textbf{88} (1923), 1--25.

\bibitem{Kato}
T.~Kato,
\textit{Perturbation Theory for Linear Operators},
Classics in Mathematics, Springer-Verlag, Berlin, 1995.

\bibitem{Lam}
K.Y.~Lam,
\textit{Intercalate coloring of matrices and the Yuzvinsky conjecture},
Bol. Soc. Mat. Mex. (3) \textbf{23} (2017), 79--86.

\bibitem{LY87}
K.Y.~Lam and P.Y.H.~Yiu,
\textit{Sums of squares formulae near the Hurwitz--Radon range},
in The Lefschetz Centennial Conference, Part II, Contemp. Math. \textbf{58},
Amer. Math. Soc., Providence, RI, 1987, 51--56.

\bibitem{LY}
K.Y.~Lam and P.Y.H.~Yiu,
\textit{Geometry of normed bilinear maps and the 16-square problem},
Math. Ann. \textbf{284} (1989), 437--447.

\bibitem{LMS}
J.M.~Leinaas, J.~Myrheim, and P.\O.~Sollid,
\textit{Numerical studies of entangled positive-partial-transpose states in composite
quantum systems},
Phys. Rev. A \textbf{81} (2010), 062329.

\bibitem{Moore}
J.D.~Moore,
\textit{Submanifolds of constant positive curvature I},
Duke Math. J. \textbf{44} (1977), 449--484.

\bibitem{Plagne}
A.~Plagne,
\textit{Additive number theory sheds extra light on the Hopf--Stiefel $\circ$ function},
Enseign. Math. (2) \textbf{49} (2003), 109--116.

\bibitem{Radon}
J.~Radon,
\textit{Lineare Scharen orthogonaler Matrizen},
Abh. Math. Sem. Univ. Hamburg \textbf{1} (1922), 1--14.

\bibitem{Shapiro}
D.B.~Shapiro,
\textit{Compositions of Quadratic Forms},
de Gruyter Expositions in Mathematics \textbf{33}, Walter de Gruyter, Berlin, 2000.

\bibitem{SY}
T.L.~Smith and P.~Yiu,
\textit{Constructions of sums of squares formulae with integer coefficients},
Bol. Soc. Mat. Mex. (2) \textbf{37} (1992), 479--495.

\bibitem{Stiefel}
E.~Stiefel,
\textit{\"Uber Richtungsfelder in den projektiven R\"aumen und einen Satz aus der
reellen Algebra},
Comment. Math. Helv. \textbf{13} (1940/41), 201--218.

\bibitem{Yiu87}
P.Y.H.~Yiu,
\textit{Sums of squares formulae with integer coefficients},
Canad. Math. Bull. \textbf{30} (1987), 318--324.

\bibitem{Yiu90}
P.Y.H.~Yiu,
\textit{On the product of two sums of 16 squares as a sum of squares of integral
bilinear forms},
Quart. J. Math. Oxford Ser. (2) \textbf{41} (1990), 463--500.

\bibitem{Yuzvinsky}
S.~Yuzvinsky,
\textit{Orthogonal pairings of Euclidean spaces},
Michigan Math. J. \textbf{28} (1981), 131--145.

\bibitem{Zaragoza}
F.J.~Zaragoza Mart\'{\i}nez,
\textit{Intercalate matrices and algebraic varieties},
Morfismos \textbf{2} (1998), no.~1, 67--81.

\bibitem{Zhang}
C.~Zhang,
\textit{Some Results of Researching Hurwitz Problem on Composition of Sums of Squares
by Twisted Group Algebras on $\Z_2^n$},
Ph.D. thesis, Shandong University, Jinan, 2019 (in Chinese).

\bibitem{ZH}
C.~Zhang and H.-L.~Huang,
\textit{A generalization of the doubling construction for sums of squares identities},
SIGMA \textbf{13} (2017), 064, 6~pp.

\bibitem{ZZ}
C.~Zhang and H.~Zhu,
\textit{The Hurwitz sum-of-squares problem depends on the base field},
\href{https://arxiv.org/abs/2605.00590}{arXiv:2605.00590} (2026).

\end{thebibliography}
\end{document}